\def\nonotes{}
\documentclass[11pt]{article}
\usepackage[margin=1in]{geometry}
\usepackage[T1]{fontenc}
\usepackage{amsmath,amsthm,mathtools}
\usepackage{XCharter}                  %
\usepackage[xcharter,vvarbb]{newtxmath} %
\DeclareMathAlphabet{\mathsf}{T1}{lmss}{m}{n}  %
\usepackage{microtype}
\usepackage{graphicx,xcolor,booktabs,tikz}
\usepackage[colorlinks=true,linkcolor=blue!55!black,citecolor=green!40!black,urlcolor=blue!55!black]{hyperref}  %
\usepackage[capitalise,nameinlink]{cleveref}
\usepackage{enumitem}

\newtheorem{theorem}{Theorem}[section]
\newtheorem{lemma}[theorem]{Lemma}
\newtheorem{proposition}[theorem]{Proposition}
\newtheorem{corollary}[theorem]{Corollary}
\newtheorem{conjecture}[theorem]{Conjecture}
\theoremstyle{definition}
\newtheorem{definition}[theorem]{Definition}

\newtheorem{assumption}[theorem]{Assumption}
\theoremstyle{remark}
\newtheorem{remark}[theorem]{Remark}
\crefname{assumption}{Assumption}{Assumptions}
\crefname{conjecture}{Conjecture}{Conjectures}

\newcommand{\NdistLadMax}{3.4\%}
\newcommand{\NdistLadMin}{1.0\%}
\newcommand{\NdistRatioMax}{274}
\newcommand{\NdistRatioMin}{3}
\newcommand{\NguarFacMax}{8.8}
\newcommand{\NguarFacMin}{3.5}

\newcommand{\NkapLadMax}{0.62}
\newcommand{\NkapLadMin}{0.47}

\newcommand{\NkapOrbPal}{0.01--0.02}
\newcommand{\NkapOrbPrun}{0.55--1.00}
\newcommand{\NkapPalMax}{0.28}
\newcommand{\NkapPalMin}{0.002}

\newcommand{\NlevelMax}{0.060}
\newcommand{\NlevelMin}{0.000}
\newcommand{\NlevelSmallMax}{0.065}
\newcommand{\NlevelSmallMin}{0.005}

\newcommand{\NlocFarLadFin}{0.6}

\newcommand{\NlocNearLadFin}{1.2}

\newcommand{\NlocNearPalRep}{0.05}

\newcommand{\NnAll}{18}
\newcommand{\NnHone}{21{,}524}
\newcommand{\NnResolved}{13}

\newcommand{\NnetFacMax}{119}
\newcommand{\NnetFacMin}{17}

\newcommand{\NorbHistHalfA}{0.41}
\newcommand{\NorbHistHalfB}{0.38}

\newcommand{\NorbLadOneFull}{0.04--0.65}

\newcommand{\NorbPalFull}{0.08--0.39}

\newcommand{\NorbPimgHalfA}{0.16}
\newcommand{\NorbPimgHalfB}{0.19}
\newcommand{\NorbPrunFull}{0.28--1.00}

\newcommand{\NorbPrunHalfA}{0.73}
\newcommand{\NorbPrunHalfB}{0.53}

\newcommand{\NovlLadMax}{2.2}

\newcommand{\NpimgLevelMax}{0.025}
\newcommand{\NpimgLevelMin}{0.010}
\newcommand{\NpowHistLC}{0.84}
\newcommand{\NpowHistOm}{0.61}
\newcommand{\NpowHistSe}{1.00}

\newcommand{\NpowLadOneLC}{0.52}
\newcommand{\NpowLadOneOm}{0.22}
\newcommand{\NpowLadOneSe}{0.97}

\newcommand{\NpowPalLC}{0.28}
\newcommand{\NpowPalOm}{0.03}
\newcommand{\NpowPalSe}{0.78}
\newcommand{\NpowPimgLC}{0.37}
\newcommand{\NpowPimgOm}{0.27}
\newcommand{\NpowPimgSe}{0.77}

\newcommand{\NpowPrunOm}{0.09}

\newcommand{\NpowPyrLC}{0.59}
\newcommand{\NpowPyrOm}{0.20}
\newcommand{\NpowPyrSe}{0.99}
\newcommand{\NquadHistLC}{0.78}
\newcommand{\NquadHistOm}{0.69}
\newcommand{\NquadHistSe}{1.00}

\newcommand{\NquadLevelMax}{0.085}
\newcommand{\NquadLevelMin}{0.015}
\newcommand{\NquadOrbPrunHalfA}{0.25}
\newcommand{\NquadPimgLC}{0.54}
\newcommand{\NquadPimgOm}{0.88}
\newcommand{\NquadPimgSe}{1.00}
\newcommand{\NquadPyrBigLC}{0.80}
\newcommand{\NquadPyrBigOm}{0.54}
\newcommand{\NquadPyrBigSe}{1.00}

\newcommand{\NthetaMin}{0.70}
\newcommand{\NxiLC}{3--11\%}

\newcommand{\NxiOrb}{6--23\%}
\newcommand{\NxiSe}{7--24\%}

\newcommand{\NorbQuadHalfNullMax}{0.10}
\newcommand{\NphatBandHit}{8}
\newcommand{\NphatBandN}{8}
\newcommand{\NphatNullHaloBandMax}{0.07}
\newcommand{\NphatNullHaloBandMin}{0.01}
\newcommand{\NphatNullHaloQuadMax}{0.07}
\newcommand{\NphatNullHaloQuadMin}{0.01}
\newcommand{\NphatNullOrbitBandMax}{0.06}
\newcommand{\NphatNullOrbitBandMin}{0.01}
\newcommand{\NphatNullOrbitQuadMax}{0.09}
\newcommand{\NphatNullOrbitQuadMin}{0.04}

\newcommand{\NphatPrunAQuadHat}{0.86}
\newcommand{\NphatPrunAQuadOne}{0.25}

\newcommand{\NphatPrunOmBandHat}{0.41}
\newcommand{\NphatPrunOmBandOne}{0.09}

\newcommand{\NphatQuadHit}{4}
\newcommand{\NphatQuadN}{6}

\newcommand{\NcpxAccComplex}{91.6}
\newcommand{\NcpxAccTempleOne}{89.9}
\newcommand{\NcpxAccTemplePhat}{88.4}

\newcommand{\NcpxRecipeBandA}{0.49}
\newcommand{\NcpxRecipeBandB}{0.49}

\newcommand{\NcpxTOneBandA}{0.49}
\newcommand{\NcpxTOneBandB}{0.30}

\newcommand{\NmixHistA}{0.40}

\newcommand{\NmixHistB}{0.30}

\newcommand{\NmixLandBQuad}{0.66}

\newcommand{\NmixLandCQuad}{0.71}
\newcommand{\NmixLandLC}{0.18}
\newcommand{\NmixLandLCQuad}{0.22}

\newcommand{\NmixLwLC}{0.77}

\newcommand{\NmixLwOm}{0.77}

\newcommand{\NmixLwsG}{0.99}

\newcommand{\NmixPrunA}{0.31}

\newcommand{\NmixPrunB}{0.36}

\newcommand{\NmixPyroLCQuad}{0.71}

\newcommand{\NpermNullMax}{0.085}
\newcommand{\NpermNullMin}{0.020}

\newcommand{\NpurePyrA}{0.56}

\newcommand{\NpurePyrB}{0.46}

\newcommand{\NpurePyrC}{0.27}

\newcommand{\NlocFalseMin}{0.026}
\newcommand{\NlocFalseMax}{0.066}

\newcommand{\R}{\mathbb{R}}
\newcommand{\E}{\mathbb{E}}
\newcommand{\OT}{\mathrm{OT}_1}
\newcommand{\Pers}{\mathrm{Pers}}
\newcommand{\dB}{d_B}
\newcommand{\eps}{\varepsilon}
\newcommand{\fnl}{f_{\rm NL}}
\newcommand{\nxi}{\|\xi\|_\delta}
\newcommand{\diag}{\partial_\delta T}
\newcommand{\OTp}{\mathrm{OT}_p}
\newcommand{\cH}{\mathcal H}
\newcommand{\SW}{\mathrm{SW}}

\newcommand{\proofsfor}[2]{\section{\texorpdfstring{Proofs for Section~\ref{#1}: #2}{Proofs: #2}}}
\newcommand{\apppart}[1]{\addtocontents{toc}{\protect\medskip\protect\noindent\protect\textbf{#1}\protect\par}}

\ifdefined\nonotes
\newcommand{\ajm}[1]{}\newcommand{\ajmS}[1]{}\newcommand{\ajmG}[1]{}\newcommand{\sm}[1]{}\newcommand{\gs}[1]{}
\else
\newcommand{\ajm}[1]{\textcolor{red}{[ajm: #1]}}
\definecolor{garygreen}{RGB}{0,125,60}
\newcommand{\ajmS}[1]{\textcolor{blue}{[ajm: for Sush: #1]}}
\newcommand{\ajmG}[1]{\textcolor{garygreen}{[ajm: for Gary: #1]}}
\newcommand{\sm}[1]{\textcolor{violet}{[sm: #1]}}
\newcommand{\gs}[1]{\textcolor{blue}{[GS: #1]}}
\fi

\title{TEMPLE: Coarse and Uniform Local Linear Embeddings of Persistence Measures,\\
and Which Windows Detect a Difference}
\author{Pramita Bagchi\thanks{Department of Biostatistics and Bioinformatics, Milken Institute School of Public
Health, George Washington University, Washington, DC 20052, USA; \texttt{pramita.bagchi@gwu.edu}}
\and Sushovan Majhi\thanks{Data Science Program, George Washington University, Washington, DC 20052, USA;
\texttt{s.majhi@gwu.edu}}
\and Atish Mitra\thanks{Department of Mathematical Sciences, Montana Technological University, Butte, MT 59701,
USA; \texttt{amitra@mtech.edu}}
\and Gary Shiu\thanks{Department of Physics, University of Wisconsin--Madison, Madison, WI 53706, USA;
\texttt{shiu@physics.wisc.edu}}
\and \v{Z}iga Virk\thanks{Faculty of Computer and Information Science, University of Ljubljana, Ljubljana,
Slovenia; \texttt{ziga.virk@fri.uni-lj.si}}}
\date{}

\begin{document}
\maketitle

\begin{abstract}
When two populations of persistence diagrams differ, where do they differ? In cosmological halo catalogs much of
the difference lies in the collective behavior of thousands of short-lived features. Populations are compared
through their mean measures, so we want coordinates that are linear, hence commute with averaging, and local: each
reads a bounded window of the birth--death plane. We study linear embeddings of persistence measures that read the
plane through windows; their upper gauge is the Lipschitz constant on point masses and their lower gauge the cost of
synthesizing optimal transport potentials from windows near the scale of the difference. Global half-planes give the
sliced Wasserstein distance, for which we add the sharp upper constant $4\sqrt2/\pi$. Local capped hats of every
dyadic radius on a Whitney-type cover give TEMPLE, a coarse and uniform embedding for every $p$-Wasserstein distance:
on diagrams with at most $n$ points its lower gauge is $t/\mathrm{polylog}(t,n)$ and its upper gauge of order
$n^{1-1/p}$, forced for additive maps, and it has a lower gauge on mean measures; the key is an amplitude lemma
bounding optimal potentials by the distance. Disks of Whitney size remove the logarithm on diagrams but admit no
near-linear gauge on mean measures. We give the local power of permutation tests built on these embeddings, in which
the coherence of a difference inside a window decides between local and global windows, closed-form rules that
choose the windows from pilot data, and placement algorithms for finite truncations (a linear-time constant-factor
approximation and a PTAS). On halo catalogs and on orbits of a dynamical system the tests behave as the theory
predicts; for detection alone, histograms of births and deaths often do as well, while the windows also locate the
differences in the plane.
\end{abstract}

\tableofcontents

\section{Introduction}\label{sec:intro}

When two populations of persistence diagrams differ, where is the difference, and can a vector of
numbers see it? In cosmology the question is concrete. Halos, the clumps of dark matter that host
galaxies, trace the large-scale structure of the Universe; the persistence diagram of a simulated
halo catalog has thousands to tens of thousands of points, and cosmological parameters such as the
amplitude $\fnl$ of primordial non-Gaussianity are constrained through how such diagrams depend on
cosmology~\cite{BiagettiColeShiu2021,YipEtAl2024}. Averaged over many catalogs, a shift of $\fnl$ changes
the mean persistence measure~\cite{ChazalDivol2018,DivolLacombe2021} by gains and losses that add up to
\NxiLC{} of the total persistence. The total changes $\NnetFacMin$ to $\NnetFacMax$ times less
(\cref{sec:measured}): persistence is redistributed, mostly among features of moderate persistence,
below the most persistent ones.
This runs counter to the conventional view of persistent homology, in which long-lived features are robust
structure and short-lived ones noise; downweighting features near the diagonal can obscure precisely the
differences one seeks to detect.
Earlier work also finds the signal of $\fnl$ away from the most persistent features, in the cosmic
microwave background~\cite{cole2018ph} and in halo catalogs~\cite{calles2025inference,calles2026fast};
where the redistribution lies, and whether linear coordinates see it, is our subject.

\paragraph*{Diagrams as measures.}\label{sec:prelim}
Let $T=\{(b,d)\in\R^2:d>b\ge0\}$ with the diagonal $\diag=\overline T\setminus T$, the norm $\|x-y\|_\infty$, and
$\delta(x)=(d-b)/2$, the distance of $x$ to $\diag$; with $m=(b+d)/2$,
$\|x-x'\|_\infty=|m-m'|+|\delta-\delta'|$, so balls are diamonds in the coordinates $(m,\delta)$. A diagram is a
counting measure on $T$. Following~\cite[Def.~2.1, eqs.~(3)--(4)]{DivolLacombe2021}, a \emph{persistence
measure} is a Radon measure $\mu$ on $T$ with $\Pers(\mu):=\int\delta\,d\mu<\infty$. A \emph{plan} is a
nonnegative Radon measure $\pi$ on $\overline T\times\overline T$ whose marginals, restricted to $T$, are $\mu$
and $\nu$. $\OT(\mu,\nu)$ is the infimum of $\int\|x-y\|_\infty\,d\pi$ over plans; mass may leave or enter at
the nearest diagonal point, at cost $\delta$ per unit, so $\OT(\mu,0)=\Pers(\mu)$, and on diagrams $\OT$ is $W_1$ for the
ground metric $\|\cdot\|_\infty$~\cite[Prop.~3.2]{DivolLacombe2021}; the results of~\cite{DivolLacombe2021}, stated on the open
half-plane, hold on $T$. Two facts carry the
paper. \textbf{(F1)} If $f\colon\overline T\to\R$ is $1$-Lipschitz and vanishes on $\diag$, then $|f|\le\delta$ and
$|\int f\,d\mu-\int f\,d\nu|\le\OT(\mu,\nu)$~\cite[Prop.~5.2]{DivolLacombe2021}; $\OT(\mu,\nu)$ is the
supremum of the left side over such $f$~\cite[Rem.~5.1]{DivolLacombe2021}, \cite[Thm.~7.6]{BubenikElchesen2024}.
\textbf{(F2)} A random diagram $D$ with $\E\,\Pers(D)<\infty$ has a \emph{mean measure} $\E D$, the persistence
measure with $(\E D)(K)=\E\,D(K)$ for compact $K$, and $\int f\,d(\E D)=\E\int f\,dD$ for $f$ as in
(F1)~\cite[Sec.~5.3, eq.~(30), App.~D]{DivolLacombe2021}. Two catalogs of one population are far apart as
diagrams and share the mean measure we compare.

\paragraph*{Faithful vectors and coarse geometry.}
A statistical pipeline needs a vector, and the vector helps when it is faithful:
diagrams that differ must stay apart in the distance the application uses, be it the bottleneck distance
of stability theorems, $W_2$ of Fr\'echet means, or $W_1$ when, as here, a difference is a sum of many small
changes. Most vectorizations, landscapes and their
silhouettes~\cite{Bubenik15,Chazal2014}, persistence images~\cite{Adams2017} and kernel
embeddings~\cite{Reininghaus2015} among them, guarantee the converse, a Lipschitz upper bound.
The sliced Wasserstein distance is the exception: Carri\`ere, Cuturi and Oudot bound it above and below by
$d_1$ on diagrams with at most $n$ points, with constants $2\sqrt2$ and $1/(2M)$,
$M=1+2n(2n-1)$~\cite[Thm.~3.3, 3.4]{Carriere2017}, so that it is bi-Lipschitz with distortion $O(n^2)$, and
its square root embeds such diagrams coarsely into Hilbert
space~\cite{Weighill2023,Pegoraro2026,Dym2026,Carriere2019-nx}. Faithfulness at large distances is coarse geometry, at small ones uniform
geometry: a \emph{coarse embedding} of a metric space $(X,d)$ into a normed space is a map $f$ with
$\rho_-(d(x,y))\le\|f(x)-f(y)\|\le\rho_+(d(x,y))$ for nondecreasing gauges with $\rho_-\to\infty$, and it is
\emph{uniform} if also $\rho_+(t)\to0$ as $t\to0$ and $\rho_->0$ on $(0,\infty)$. Diagrams with at most $n$ points
have finite asymptotic dimension, so embed coarsely~\cite{Mitra2021,MitraVirk2024corrigendum,Roe2003}.
Mitra and Virk gave explicit nonlinear embeddings, coarse and uniform at once~\cite[Thm.~4.3]{Mitra2024}, and
Bate and Garc\'ia Pulido a nonlinear bi-Lipschitz one into Hilbert space for every $W_p$, with distortion
polynomial in $n$~\cite{BateGarciaPulido2024}.
Majhi, Mitra and Virk extended them to multiparameter modules, with constants better by a factor
$e^{\Theta(n)}$~\cite{MajhiMitraVirk-coarse}. Without a bound on $n$ none exists for the bottleneck
distance~\cite{BubenikWagner2020},~\cite[Thm.~4.3]{Mitra2021} or $W_p$ for $p>2$~\cite{Wagner2021}; for $1\le p\le2$ it is open, as for the Wasserstein space of the
plane~\cite{PritchardWeighill2025}.

\paragraph*{Two kinds of landmarks.}
The explicit embeddings use \emph{landmarks}, and the word covers two constructions. In the coarse
embeddings of~\cite{Mitra2024,MajhiMitraVirk-coarse} a landmark is a whole diagram $L$ with $n$
points, and a coordinate is the tent $\max\{r-\dB(L,A),0\}$, with $\dB$ the bottleneck distance, the largest
displacement in an optimal matching; the lower gauge is unconditional. A cover by such tents has multiplicity exponential in $n$, so the
construction is out of computational reach for $n=10^4$ points that change by small amounts. In PLACE and
PALACE~\cite{PaperI,PaperII} a landmark is a point of the open half-plane $\{d>b\}$. A \emph{configuration}
$\{(p_k,r_k,w_k)\}_{k=1}^K$ fixes landmarks with radii and weights, $\sum_kw_k^2=1$, and embeds a
persistence measure as $\Phi(\mu)=(w_k\int\varphi_k\,d\mu)_{k=1}^K$, with the hat
$\varphi_k(x)=\max\{r_k-\|x-p_k\|_\infty,0\}$: coordinate $k$ reads the \emph{window} $B(p_k,r_k)$, and on a
diagram it sums the hat over the points. PALACE \emph{caps} $r_k\le\delta(p_k)$, so that no window
crosses the diagonal; then $0\le\varphi_k\le\delta$, as $\delta$ is $1$-Lipschitz, and each hat is a test
function of (F1). These coordinates are linear, cheap and indifferent to the number of points; COMPLEX~\cite{Majhi2026-complex} stacks them over the
slices of a multiparameter module. The price of the sum is cancellation: when the two
diagrams have different points in the same window, their contributions can offset, and
the coordinate need not change. PALACE's certificate is two-sided in $\dB$. Above, the coordinates move by at most $N\dB$ for diagrams with at
most $N$ points~\cite[eq.~(2.8)]{PaperII}. Below, for a \emph{coherent} pair with $\dB\ge\tau$ and a cover
\emph{admissible} at scale $\tau$, they move by at least $\tau/(4\sqrt K)$, and some window of radius at least
$\tau/4$ moves that much~\cite[Def.~2.2, 2.3, Thm.~2.1]{PaperII}. Farthest-point sampling gives such a cover for every $\tau$ below twice the least
half-persistence, with $O((D/\tau)^2)$ landmarks for data of diameter $D$~\cite[Cor.~2.1]{PaperII}.

\begin{figure}[t]
\centering
\includegraphics[width=\textwidth]{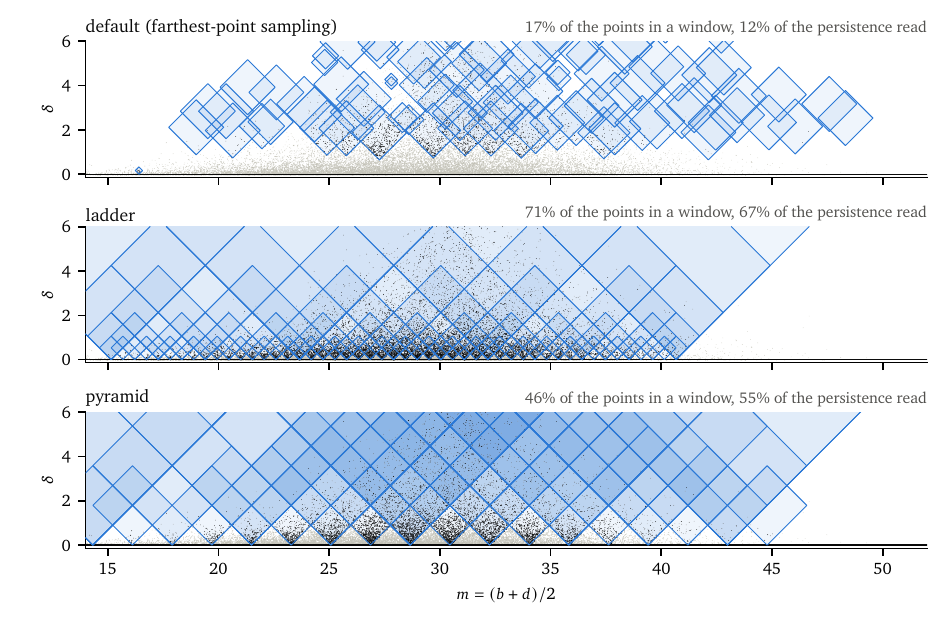}
\caption{One halo diagram (degree $1$, $21{,}706$ points, one simulated catalog) in the coordinates
$m=(b+d)/2$ and $\delta=(d-b)/2$: the diagonal is the horizontal axis and the windows, balls of
$\|\cdot\|_\infty$, are diamonds; $98$ windows each. The default spends them on the few persistent
points; the ladder sits on the diagonal, its windows doubling from rung to rung; the pyramid, at
this budget, keeps occupied windows of a few coarse scales. Dark points lie in some window; the
shares are of the points, and of the total persistence that the deepest windows read.}\label{fig:windows}
\end{figure}

PALACE's guarantees are for pairs of diagrams and reach class means when the class supports are
$\tau$-separated in $\dB$ and cross-class pairs coherent: then the means are at least $\tau/(4\sqrt K)-2\bar D$ apart,
$\bar D$ the spread within a class~\cite[Prop.~3.1]{PaperII}. For halos the bound is negative (\cref{sec:audit}): catalogs of two cosmologies overlap,
and two of one cosmology lie as far apart as two of different ones. \Cref{thm:measures,cor:ot} bound the means directly, without separated supports. Admissibility is
costly: half-persistences go down to $10^{-4}$, and a cover of one radius needs some
$10^{12}$ landmarks, against $O(1/h_0)$ for radius scaling with height down to a lowest
height $h_0$. At the default $\tau$,
a third to three fifths of the points lie below $\tau/2$, and farthest-point sampling at $K\approx99$ leaves
up to $99\%$ unread (\cref{fig:windows}). The share of the persistence a placement reads, estimated from one
unlabeled population, is a diagnostic of whether it covers the bulk of the diagram (\cref{sec:audit}).

\paragraph*{Windows.}
Sliced Wasserstein, the hats of PLACE and PALACE and the landmark tents share one form, which organizes
this paper. A \emph{windowed embedding} (\cref{def:windowed}) reads a persistence measure through window
functions $\psi_\omega$, indexed by a measure space $(\Omega,\nu)$:
$\Psi(\mu)=(\int\psi_\omega\,d\mu)_{\omega\in\Omega}\in L_1(\nu)$. It is linear, so $\Psi(\E D)=\E\,\Psi(D)$ by
(F2), and its distance is the largest difference of the potentials $\int a\,\psi\,d\nu$ that the windows
synthesize with coefficients $|a|\le1$ (\cref{lem:duality}), an integral probability metric of the kind used
for kernel mean embeddings. That identity is standard and carries no gauge by itself. The content is in
two questions. \emph{Geometry}: is $\Psi$ faithful? Its upper gauge is the Lipschitz constant of the windows
on point masses (\cref{prop:winupper}); its lower gauge is the cost of synthesizing the optimal transport
potentials from windows near the scale of the difference (\cref{thm:synthesis}). \emph{Statistics}: which
windows detect a given difference between two populations, from finitely many diagrams? Three choices of
windows answer the first question in different ways. \emph{Global half-planes} give sliced Wasserstein:
faithful on diagrams, with a lower bound that counts points, and coordinates that cannot say where two
populations differ. \emph{Local capped hats} near the diagonal read where, and we ask which countable
family of them, weighted how, is coarse and uniform for every $W_p$. \emph{Whitney disks} sit in between.

Three facts shape the gauges of local windows. (a) $K<2n$ continuous coordinates are
not injective on $\mathcal D_n$, the diagrams with at most $n$ points, and hats that are all affine on a ball
fail to separate some pair inside it (\cref{prop:forced}). So one needs infinitely many coordinates, with ridges
in every ball, and radii of every size: with one radius $r$, a point moved by $t\gg r$ changes each coordinate
by at most $r$, a distortion of order $t/r$. (b) Finitely many coordinates have a resolution: by (a) some pair
at a distance $t_0>0$ is not separated, so $\rho_-=0$ on $(0,t_0]$. PALACE's certificate is of this kind,
$\rho_-=0$ below $\tau$, and so is the additive error of \cref{thm:pyramid}, $\rho_-(t)=(t-8n\rho_0)_+/21$ on $\mathcal D_n$. Gauges
$\rho_-(t)\ge ct$, $\rho_+(t)\le Ct$ with $C/c$ free of $n$ are impossible, as planar transport has no
bi-Lipschitz embedding into $L_1$~\cite{NaorSchechtman2007}. (c) For an additive map $\rho_+$ grows at least like
$n^{1-1/p}t$ for $p>1$ (\cref{prop:forced}), so the upper gauge depends on $n$ unless $p=1$.

\subsection{This paper}\label{sec:contrib}
TEMPLE (Tiered Embedding by Multiscale Placement of Landmarks near the Edge) combines PLACE's
multiscale lattice of summed hats~\cite{PaperI} with PALACE's cap~\cite{PaperII}, and puts them at
every dyadic scale, in tiers along the diagonal $\diag$ (the Edge): a
Whitney-type cover of $T$ and all its refinements, weighted by radius and read
in the $\ell_1$ norm (\cref{def:temple}, \cref{tab:landscape}).

\begin{table}[t]
\centering\footnotesize\setlength{\tabcolsep}{2.5pt}
\begin{tabular}{lllll}
\toprule
 & window & distance & upper & lower \\
\midrule
coarse~\cite{Mitra2024,MajhiMitraVirk-coarse} & $n$-point diagram & $\dB$, $W_p$ & $\rho_+$ & $\rho_-$, exp.\ small in $n$ \\
bi-Lipschitz~\cite{BateGarciaPulido2024} & none, nonlinear & $W_p$ & \multicolumn{2}{l}{distortion polynomial in $n$} \\
sliced $W_1$~\cite{Carriere2017} & half-plane, global & $W_1$ & $4\sqrt2/\pi$ (\cref{prop:swupper}) & $1/(2M)$, $M\approx4n^2$ \\
quadtree~\cite{ChenWang2021} & grid cell & $W_1$ & $\log$, expected & $1$ \\
PLACE, PALACE~\cite{PaperI,PaperII} & capped hat & $\dB$ & $N$ & coherent pairs \\
COMPLEX~\cite{Majhi2026-complex} & capped hat, per slice & sliced $\dB$ & $N$ per slice & a coherent slice \\
any capped placement & capped hat & $\OT$ & $\ell$ & $\theta o\kappa$, above $h_0$ \\
pyramid (truncation) & capped hat, every tier & $\OT$ & $4(I+1)$ & $\frac1{21}$, up to resolution \\
TEMPLE & capped hat, all tiers & $W_p$ & $4(2n)^{1-1/p}$ & $t/\mathrm{polylog}(t,n)$ \\
Whitney disks & disk of radius $\delta$ & $W_1$ & $2\sqrt2\pi$ & $n=1$, splits; conj.\ $1/\mathrm{poly}(n)$ \\
\bottomrule
\end{tabular}
\caption{Embeddings of persistence diagrams by windows, in the
$\ell_1$ norm of the coordinates ($\ell_2$ for PALACE); $N$ and $n$ are numbers of points, $I+1$ the number of
dyadic levels, $\ell$ the largest number of windows containing a point, $\theta$, $o$, $\kappa$ the coherence,
overlap and relative depth of \cref{def:hyp}.
The capped rows hold between persistence measures, TEMPLE's also between mean measures of bounded mass and
height (\cref{thm:measures}); the lower bounds of the finite ones carry a resolution term, TEMPLE's is a gauge.
Upper constants of the last three rows are for $W_1$; for $W_p$ they gain the forced factor $(2n)^{1-1/p}$.}\label{tab:landscape}
\end{table}

\begin{enumerate}\itemsep2pt
\item[\emph{(i)}] \emph{Windowed embeddings} (\cref{sec:windowed}). For a windowed embedding the best upper
  constant is the Lipschitz constant of the windows on point masses, necessarily and sufficiently
  (\cref{prop:winupper}), and lower gauges follow from a synthesis of transport potentials by windows near the
  scale of the difference, with coefficients determined by the potential alone (\cref{thm:synthesis}).
  A linear classifier on the windows with bounded coefficients is a synthesized potential, hence Lipschitz
  for $\OT$ (\cref{rem:classifier}).
\item[\emph{(ii)}] \emph{TEMPLE, a coarse and uniform linear embedding with local windows}
  (\cref{sec:uniform}). For diagrams with at most $n$ points TEMPLE, with weights $c/(1+i^2)$ at radius $2^i$, is coarse and uniform
  for every $W_p$, the bottleneck distance included, with lower gauge $t/\mathrm{polylog}(t,n)$ and upper gauge $4(2n)^{1-1/p}t$,
  whose order is forced for additive maps; for mean measures of bounded mass and height it is uniform
  (\cref{thm:uniform,thm:measures,prop:forced}). The proof is a synthesis in the sense of (i), localized by an
  amplitude lemma: by integrality an optimal potential is bounded by the distance (\cref{rem:templesynth}).
\item[\emph{(iii)}] \emph{Global windows} (\cref{sec:sw}). Sliced Wasserstein is the windowed embedding by
  half-planes; we add the sharp upper constant $\SW\le\frac{4\sqrt2}{\pi}\OT$ for all persistence measures,
  improving $2\sqrt2$ (\cref{prop:swupper}). The bi-Lipschitz embeddings, sliced and~\cite{BateGarciaPulido2024}, are already coarse and uniform on
  $\mathcal D_n$; what TEMPLE adds is coordinates that each read a bounded window, a gauge ratio of order
  $\log^2t+\log^2n$ for $p=1$, unbounded in $t$, against the sliced distortion $O(n^2)$ at every scale, and
  lower bounds on mean measures.
\item[\emph{(iv)}] \emph{Whitney disks} (\cref{sec:disks}). Indicators of disks of radius $\delta$, a local sliced
  Wasserstein, are bi-Lipschitz on one-point diagrams and on every split $\{x,x\}$ against $\{x+e,x-e\}$, at
  every scale and height, where TEMPLE loses $\log(\delta/|e|)$ (\cref{thm:disk-one,cor:disk-split}); we
  conjecture a lower bound polynomial in $n$ on $\mathcal D_n$ (\cref{conj:disk-Dn}). On mean measures they
  admit no near-linear lower gauge (\cref{prop:disk-measures}).
\item[\emph{(v)}] \emph{What a finite configuration reads} (\cref{sec:theory}). For any capped configuration
  the $\ell_1$ change of coordinates is the persistence of the difference its windows read, discounted by
  a coherence $\theta\le1$ measuring cancellation in windows and scaled by an overlap $o\ge1$;
  a relative depth $\kappa$ turns it into a lower bound (\cref{thm:two,cor:ot}). Sign conditions bound
  $\theta$ below, a displaced block above; refinement restores it (\cref{prop:coh,prop:refine}).
\item[\emph{(vi)}] \emph{Truncations and placement} (\cref{sec:place}). The ladder (one Whitney layer) and the
  dyadic pyramid are truncations; the pyramid is within $4(I+1)$ of $\OT$ above and
  $\frac1{21}$ below, up to a resolution term that scales like the move for a translated density
  (\cref{thm:pyramid,prop:displace}). Placing the fewest landmarks that give given points a prescribed
  depth is interval stabbing when window sizes are free; with windows at most twice the height they
  read, the pruned ladder approximates within a constant factor in expected linear time, and local
  search gives a PTAS (\cref{prop:stab,thm:pruned,thm:ptas}).
\item[\emph{(vii)}] \emph{Which windows detect a difference} (\cref{sec:detection}). Faithfulness and power are
  different questions. We give the local power of the permutation tests built on windowed embeddings
  through a signal-to-noise functional of the windows, in which the coherence of (v) decides between local
  and global windows, and closed-form rules that choose the windows and the exponent $p$ from pilot data,
  with exact level.
\item[\emph{(viii)}] \emph{On data} (\cref{sec:exp}), with permutation-calibrated tests: a truncation of TEMPLE with all radii
  locates three planted differences near the nominal rate of false windows, a $4\%$ rise of persistence
  in the short-lived bulk in every draw, which the PALACE placement misses. As tests, the three windows agree
  within Monte Carlo error on the halo contrasts, whose differences change sign along the birth axis; on
  orbits, where the difference is a coherent shift of persistent structure, the half-planes lead, the disks
  gain about $0.2$ in power over TEMPLE, and TEMPLE trails (\cref{tab:instances}). On real contrasts the
  windows give a sign pattern along the birth axis, shared by $\fnl$ and $\sigma_8$.
\end{enumerate}

\subsection{Related work}\label{sec:related}

Stability of linear representations in $W_1$ is due to Divol and Lacombe~\cite{DivolLacombe2021},
with the partial transport of~\cite{FigalliGigli2010}; their quantization of expected diagrams already
uses dyadic cells in bands of geometrically decreasing distance to the diagonal~\cite[Lemma~4]{DivolLacombe2021quant},
the tiers of our pyramid with cells in place of hats; the pyramid is also the multiscale uniform grid
of~\cite{PaperI} with the cap of~\cite{PaperII}. Multiscale $\ell_1$ embeddings of planar
transport, by shifted grids, trees and wavelets~\cite{IndykThaper2003,Charikar2002,ShirdhonkarJacobs2008},
on diagrams~\cite{ChenWang2021,Le2019tree}, and dually the hierarchical Schauder bases of Lipschitz-free
spaces~\cite{GodefroyKalton2003,HajekPernecka2014}, give logarithmic distortion; \cref{thm:pyramid} adapts
them to capped hats near the diagonal; for sparse sets, embeddings of planar transport can have distortion or
dimension governed by the number of points~\cite{Backurs2014}; Shirdhonkar and Jacobs read transport through wavelet coefficients by the
same duality, and their loss of a logarithm between Lipschitz and Zygmund classes mirrors ours. Sliced
Wasserstein distances go back to~\cite{Rabin2011}, generalized slices to~\cite{Kolouri2019}; on diagrams,
the Gaussian sliced Wasserstein kernel~\cite{Carriere2017} maps into the unit sphere, so it is uniform and
not coarse, while the distance itself embeds diagrams with at most $n$ points bi-Lipschitzly into $L_1$ and its
square root coarsely into Hilbert space~\cite{Weighill2023,Pegoraro2026,Dym2026}; Pegoraro's persistence
spheres are a linear representation of the same augmented measure with a H\"older inverse~\cite{Pegoraro2026}.
Distances of linear embeddings are integral probability metrics~\cite{Muller1997,Sriperumbudur2012}, as in
kernel mean embeddings and their two-sample tests~\cite{Gretton2012}, whose aggregated versions choose among
kernels at a logarithmic price~\cite{Fromont2013,Schrab2023}; \cref{sec:detection} chooses windows by a closed
form from pilot data instead. The transport norm $\OT$ is the norm of a Lipschitz-free space~\cite{ArensEells1956,Weaver2018,BubenikElchesen2022},
whose Schauder bases by dyadic interpolation~\cite{HajekPernecka2014,LancienPernecka2013} are the bounded
syntheses of \cref{thm:synthesis}. Expected diagrams go back
to~\cite{ChazalDivol2018}. Bi-Lipschitz embeddings into Hilbert space fail for the usual diagram
metrics~\cite{BubenikWagner2020,Carriere2019-nx,Wagner2021} and exist with constants depending on the
number of points~\cite{BateGarciaPulido2024}. Sums of hats are the template functions
of~\cite{PereaMunchKhasawneh2023}, placed from data in~\cite{PolancoPerea2019}; ATOL~\cite{Royer2021}
quantizes the mean measure, and PersLay~\cite{Carriere2020perslay} learns weights and pooling; these give stability and leave lower bounds unaddressed. Halo catalogs constrain cosmology through summaries
such as histograms of births and deaths, by Fisher forecasts and neural
inference~\cite{BiagettiColeShiu2021,YipEtAl2024,calles2025inference,calles2026fast}; these summaries read
births and deaths separately; the windows of TEMPLE read where in the plane two populations differ. Features of low persistence carry signal in other data as well~\cite{Bendich2016Brain}.

\section{Windowed linear embeddings}\label{sec:windowed}

Every embedding in this paper reads a persistence measure through windows: a family of functions on the
half-plane, each integrated against the measure, and a measure on the family that weights them. This section
fixes the common form, records the standard duality that describes its distance, and isolates what a lower
gauge requires. The instances follow: local capped hats of every dyadic radius (TEMPLE, \cref{sec:uniform}),
global half-planes (the sliced Wasserstein distance, \cref{sec:sw}) and disks of Whitney size
(\cref{sec:disks}). Let $\mathcal M_\delta$ be the space of signed Radon measures $\xi$ on $T$ with
$\nxi=\int\delta\,d|\xi|<\infty$; persistence measures form a cone in it, and differences $\mu-\mu'$ of
persistence measures lie in it.

\begin{definition}[Windowed embedding]\label[definition]{def:windowed}
Let $(\Omega,\Sigma,\nu)$ be a $\sigma$-finite measure space and $\psi\colon\Omega\times\overline T\to\R$ a
$\Sigma\otimes\mathcal B(\overline T)$-measurable function, the \emph{windows} $\psi_\omega=\psi(\omega,\cdot)$,
with the \emph{mass condition}
\[\int_\Omega|\psi(\omega,x)|\,d\nu(\omega)\le c\,\delta(x)\qquad\text{for all }x\in\overline T.\]
The windowed embedding of $\xi\in\mathcal M_\delta$ is $\Psi\xi\in L_1(\nu)$, $(\Psi\xi)(\omega)=\int\psi_\omega\,d\xi$.
\end{definition}
By Tonelli, $\int\!\!\int|\psi|\,d|\xi|\,d\nu\le c\nxi$, so $\Psi\xi$ is defined $\nu$-almost everywhere, lies in
$L_1(\nu)$ with $\|\Psi\xi\|\le c\nxi$, and $\Psi$ is linear on $\mathcal M_\delta$, additive and positively
homogeneous on persistence measures. The mass condition forces $\psi(\cdot,z)=0$ $\nu$-almost everywhere for
$z\in\diag$, so windows vanish on the diagonal. For $a\in L_\infty(\nu)$ let
$g_a(x)=\int_\Omega a(\omega)\psi(\omega,x)\,d\nu(\omega)$, the potential that the windows synthesize with
coefficients $a$; it is defined at every $x$, vanishes on $\diag$, and $|g_a|\le c\|a\|_\infty\delta$. Let
$\mathcal F_\psi=\{g_a:\|a\|_\infty\le1\}$.

\begin{lemma}[Duality]\label[lemma]{lem:duality}
For every $\xi\in\mathcal M_\delta$,
$\|\Psi\xi\|_{L_1(\nu)}=\max_{g\in\mathcal F_\psi}\int g\,d\xi$, attained at $g=g_a$ with $a=\operatorname{sgn}\Psi\xi$.
\end{lemma}
So the distance of a windowed embedding is the integral probability metric~\cite{Muller1997,Sriperumbudur2012}
over the potentials its windows synthesize; the kernel mean embeddings of~\cite{Gretton2012} are the
$L_2$ analogue. The lemma is standard and its proof is two lines (\cref{app:windowed}); we state it because
both gauges are read off from it. On the other side, (F1) says that $\OT$ is the same supremum over all
$1$-Lipschitz functions vanishing on $\diag$, the norm of the Lipschitz-free space over $\overline T$ with
$\diag$ collapsed to a point~\cite{ArensEells1956,Weaver2018,GodefroyKalton2003,BubenikElchesen2022}.

\begin{proposition}[Upper gauge]\label[proposition]{prop:winupper}
Let $C^*=\sup\{\|\psi(\cdot,x)-\psi(\cdot,y)\|_{L_1(\nu)}/\|x-y\|_\infty:x\ne y\in\overline T\}$, with
$\psi(\cdot,z)=0$ for $z\in\diag$. Then $\|\Psi\mu-\Psi\mu'\|\le C^*\,\OT(\mu,\mu')$ for all persistence
measures $\mu,\mu'$, and $C^*$ is the least constant with this property; it is the least such constant already
on diagrams with one point. On diagrams with at most $n$ points,
$\|\Psi A-\Psi B\|\le C^*(2n)^{1-1/p}W_p(A,B)$ for $1\le p\le\infty$.
\end{proposition}
This is the linearization property of the Lipschitz-free space: $\Psi$ is the linear extension of the
Lipschitz map $x\mapsto\psi(\cdot,x)$ into $L_1(\nu)$, with the same norm. For TEMPLE, $C^*\le4$
(\cref{sec:uniform}); for the sliced Wasserstein distance $C^*=4\sqrt2/\pi$ (\cref{prop:swupper}).

Lower gauges are where the content is. By \cref{lem:duality}, $\|\Psi\xi\|$ bounds $\OT(\mu,\mu')$ from below as
soon as an optimal potential of the pair can be synthesized from the windows with bounded coefficients, up to
a small remainder. For a single pair this is empty: $a=(\OT/\|\Psi\xi\|)\operatorname{sgn}\Psi\xi$ synthesizes
some function with the right integral. The statement has content when the synthesis is chosen from the
potential alone, uniformly over a class of potentials, with a pointwise remainder.

\begin{theorem}[Lower gauges from bounded synthesis]\label{thm:synthesis}
Let $\Psi$ be a windowed embedding.
\begin{enumerate}[label=(\alph*),leftmargin=*,itemsep=1pt]
\item Let $A>0$, $\kappa\ge0$ and $\rho\colon T\to[0,\infty)$ measurable. Suppose every $1$-Lipschitz
$f\colon\overline T\to\R$ with $f=0$ on $\diag$ and $|f|\le A$ has some $a=a(f)\in L_\infty(\nu)$ with
$\|a\|_\infty\le\kappa$ and $|f-g_a|\le\rho$ on $T$. If persistence measures $\mu,\mu'$, $\xi=\mu-\mu'$, have such
an $f$ with $\int f\,d\xi\ge\OT(\mu,\mu')-\eps'$, then
\[\OT(\mu,\mu')\le\kappa\,\|\Psi\xi\|+\int\rho\,d|\xi|+\eps'.\]
\item Let $\mathcal P$ be a set of pairs of persistence measures. Suppose that for every $s>0$ there are
$A(s)$, $\kappa(s)>0$ and $\rho_s$ satisfying the hypothesis of (a), such that every pair in $\mathcal P$
with $\OT(\mu,\mu')=s$ has, for every $\eps'>0$, an $\eps'$-optimal potential with $|f|\le A(s)$, and
$\int\rho_s\,d|\mu-\mu'|\le s/2$. Then $\|\Psi\mu-\Psi\mu'\|\ge\rho_-(\OT(\mu,\mu'))$ on $\mathcal P$, with the
nondecreasing gauge $\rho_-(t)=\inf_{s\ge t}s/(2\kappa(s))$.
\end{enumerate}
\end{theorem}
Since $W_p\le W_1=\OT$ on diagrams and $\rho_-$ is nondecreasing, a gauge from (b) on diagrams with at most $n$
points is a lower gauge for every $W_p$, the bottleneck distance included. The two hypotheses of (b) pull in
different directions. The amplitude $A(s)$ decides which windows are needed: a potential with $|f|\le A$ is
determined, up to a remainder, by windows of radius at most about $A$, so a small amplitude lets the synthesis
stop at the scale of the difference. The remainder condition decides the finest windows: on diagrams with at
most $n$ points $|\xi|(T)\le2n$, so a remainder of order $\min\{\delta,r\}$ costs $O(nr)$ and windows down to
radius $s/\mathrm{poly}(n)$ suffice. A lower gauge is then the cost of synthesizing, from windows with radii
in $[s/\mathrm{poly}(n),A(s)]$, the potentials of amplitude $A(s)$.

\begin{remark}[TEMPLE as a synthesis]\label[remark]{rem:templesynth}
TEMPLE is the windowed embedding with $\Omega=\bigsqcup_i\cH_i$, $\nu(\{\varphi\})=w_i$ for $\varphi\in\cH_i$, and
$\psi_\varphi=\varphi$; a point lies in at most four hats of a level, each at most $\delta$, so $c=4$. The proof of
\cref{thm:uniform} is \cref{thm:synthesis}(b) with explicit ingredients. \Cref{lem:amplitude} gives an exact
optimal potential of amplitude at most the distance, $A(s)=s$, using that diagrams have integer masses.
The proof of \cref{lem:local} writes such a potential, by hierarchical interpolation stopped at the level
$2^b\approx s$, as a combination of the hats of levels $a$ to $b$ with coefficients at most $21$ plus a remainder
$|R|\le2\min\{\delta,2^{a+1}\}$, the coefficients depending on $f$ alone; so $\kappa(s)=21/\min\{w_i:a\le i\le b\}$,
and $2^{a+3}n\le s/2$ makes the remainder cost at most $s/2$. This gives
$\rho_-(t)=\inf_{s\ge t}\frac s{42}\min\{w_i:s/(32n)<2^i\le2s\}$. For measures of height at most $H$ every potential
has amplitude at most $H$, which is how \cref{thm:measures} trades integrality for height.
\end{remark}

On linear subspaces bounded synthesis is also necessary.
\begin{remark}[Converse]\label[remark]{rem:converse}
On a linear subspace $V\subset\mathcal M_\delta$, with $\|\xi\|_{\mathrm{OT}}=\sup_f\int f\,d\xi$ as in (F1), the
inequality $\|\xi\|_{\mathrm{OT}}\le\kappa\|\Psi\xi\|$ on $V$ holds if and only if every $1$-Lipschitz $f$
vanishing on $\diag$ agrees on $V$ with some $g_a$, $\|a\|_\infty\le\kappa$: the functional $\Psi\xi\mapsto\int f\,d\xi$
on $\Psi V$ has norm at most $\kappa$, extends to $L_1(\nu)$ by Hahn--Banach, and is represented by some
$a\in L_\infty(\nu)=L_1(\nu)^*$, which uses that $\nu$ is $\sigma$-finite. So on subspaces bounded synthesis is
exactly a bi-Lipschitz lower bound. The space of diagrams with at most $n$ points is not a subspace, and there
\cref{thm:synthesis} is a method rather than a characterization: the sliced Wasserstein lower bound of
\cref{sec:sw} is proved by counting matchings, not by synthesis.
\end{remark}

\paragraph*{Where the content lies, and precedents.}
The duality and the upper gauge are standard. The gauges of the instances come from the hypotheses of
\cref{thm:synthesis}: which windows synthesize which potentials, at what coefficient cost, and with what
remainder. This is the mechanism of multiscale embeddings of transport: the wavelet earth mover's distance of
Shirdhonkar and Jacobs~\cite{ShirdhonkarJacobs2008} rests on the duality and on the characterization of
H\"older functions by wavelet coefficients; hierarchical bases~\cite{Yserentant1986} and the Schauder bases and
decompositions of Lipschitz-free spaces~\cite{HajekPernecka2014,LancienPernecka2013} are bounded syntheses;
the free space of a tree metric is an $L_1$ space~\cite{Godard2010}, the structure behind tree and quadtree
embeddings~\cite{Charikar2002,IndykThaper2003}; and planar transport admits no embedding into $L_1$ with
distortion bounded independently of the size of the support~\cite{NaorSchechtman2007}. Generalized sliced Wasserstein distances~\cite{Kolouri2019}
replace half-planes by other level sets, still global. What is particular to persistence measures is the
diagonal: windows must vanish there (the cap), deletion costs $\delta$, and an optimal potential of a pair of
diagrams has amplitude at most their distance (\cref{lem:amplitude}). Together these make the synthesis local
and scale-graded at every height, which is what TEMPLE's gauges need and what global windows do not provide.

\paragraph*{Linear readouts.} A \emph{readout} of a windowed embedding is an affine functional
$A\mapsto\int a\,\Psi(A)\,d\nu+b$ with $a\in L_\infty(\nu)$; by \cref{lem:duality} it equals $\int g_a\,dA+b$, a
potential synthesized by the windows. Three facts let classifiers built on these embeddings inherit the
guarantees of this section. Computed embeddings read finitely many windows, and a catalog of data is often
several diagrams at once (degrees, thresholds); readouts of truncations and of concatenations keep the upper
gauge, and their complexity is a closed form in the data.

\begin{remark}[Linear classifiers]\label[remark]{rem:classifier}
A readout with $\|a\|_\infty\le L$ is $LC^*$-Lipschitz for $\OT$ (\cref{prop:winupper}), and its coefficients say
which windows carry the decision.
\end{remark}

Truncating, concatenating and comparing readouts keep the upper gauge, and the margin of a classifier becomes a radius:
\begin{corollary}[Truncations, several diagrams, certified readouts]\label[corollary]{cor:readout}
Let $\Psi_1,\dots,\Psi_m$ be windowed embeddings on $(\Omega_j,\nu_j)$ with upper constants $C^*_j$, let
$\Omega'_j\subseteq\Omega_j$ be measurable, and let $\Psi'_j$ be $\Psi_j$ restricted to $\Omega'_j$ (a
\emph{truncation}). For tuples $A=(A_1,\dots,A_m)$ of persistence measures,
\[\textstyle\sum_j\|\Psi'_j(A_j)-\Psi'_j(A'_j)\|_{L_1(\nu_j)}\ \le\ \sum_jC^*_j\,\OT(A_j,A'_j).\]
Let readouts $s_k(A)=\sum_j\int_{\Omega'_j}a_{kj}\Psi_j(A_j)\,d\nu_j+b_k$, $k=1,\dots,K$, classify $A$ to
$k=\arg\max_ls_l(A)$. Then every $A'$ with
\[\textstyle\sum_jC^*_j\,\OT(A_j,A'_j)\ <\ r(A):=\min_{l\ne k}\frac{s_k(A)-s_l(A)}{\max_j\|a_{kj}-a_{lj}\|_{L_\infty(\nu_j)}}\]
is classified to $k$ as well.
\end{corollary}

For TEMPLE every $C^*_j=4$ (\cref{thm:uniform}), so $r(A)$ is a radius in the sum over the diagrams of $\OT$,
for every truncation, in particular the finite families that are computed.

\begin{proposition}[Complexity of readouts]\label[proposition]{prop:rademacher}
Let $A^1,\dots,A^N$ be persistence measures (or tuples, with $\Psi$ the concatenation of \cref{cor:readout}) and
$\mathcal F_L=\{A\mapsto\int a\,\Psi(A)\,d\nu:\|a\|_\infty\le L\}$. Its empirical Rademacher complexity is
\[\hat{\mathfrak R}_N(\mathcal F_L)=\E_\sigma\sup_{f\in\mathcal F_L}\frac1N\sum_{i=1}^N\sigma_if(A^i)
=\frac LN\,\E_\sigma\Bigl\|\sum_{i=1}^N\sigma_i\Psi(A^i)\Bigr\|_{L_1(\nu)},\]
$\sigma_i$ independent signs, and
\[\frac L{\sqrt2\,N}\int\Bigl(\sum_i\Psi_\omega(A^i)^2\Bigr)^{1/2}d\nu(\omega)\ \le\ \hat{\mathfrak R}_N(\mathcal F_L)\ \le\
\frac LN\int\Bigl(\sum_i\Psi_\omega(A^i)^2\Bigr)^{1/2}d\nu(\omega).\]
For $A^i$ i.i.d.\ copies of a random $A$, $\E\hat{\mathfrak R}_N(\mathcal F_L)\le\frac L{\sqrt N}\int(\E\Psi_\omega(A)^2)^{1/2}d\nu(\omega)$,
finite for every truncation to finitely many windows with $\E\Pers(A)^2<\infty$, and for the full embedding when $\int(\E\Psi_\omega(A)^2)^{1/2}d\nu<\infty$, the condition for a central limit theorem in $L_1$ (\cref{sec:detection}).
\end{proposition}

The complexity is thus a closed form in the embedded data, up to the factor $\sqrt2$, and it enters the standard
margin bounds directly~\cite{BartlettMendelson2002,Mohri2018}:

\begin{corollary}[Margin bound]\label[corollary]{cor:margin}
Let $(A^i,y^i)$, $y^i\in\{\pm1\}$, be i.i.d., and fix $L,B,\gamma>0$. With probability at least $1-\eta$, every
readout $s=f+b$ with $f\in\mathcal F_L$ and $|b|\le B$ satisfies
\[\Pr\{ys(A)\le0\}\ \le\ \frac1N\#\{i:y^is(A^i)<\gamma\}+\frac2\gamma\Bigl(\hat{\mathfrak R}_N(\mathcal F_L)+\frac B{\sqrt N}\Bigr)
+3\sqrt{\frac{\log(2/\eta)}{2N}}.\]
\end{corollary}
A union bound over a geometric grid of $L$ and $\gamma$ makes it uniform at the cost of $\log\log$ terms; for $K$
classes the multiclass margin bound of~\cite[Thm.~9.2]{Mohri2018} applies with the same complexity and a factor depending on $K$.

\section{TEMPLE: a coarse and uniform linear embedding}\label{sec:uniform}

For $i\in\mathbb Z$ let $\cH_i$ be the set of hats of radius $2^i$ centered at the points $p\in2^i\mathbb Z^2$ of
the coordinates $(b,d)$ with $\delta(p)\ge2^i$; every such hat satisfies the cap. TEMPLE stacks all levels into one linear map.

\begin{definition}[TEMPLE]\label[definition]{def:temple}
For weights $w_i>0$ with $\sum_{i\in\mathbb Z}w_i=1$, by default $w_i=c/(1+i^2)$ with $c=\tanh(\pi)/\pi$, TEMPLE maps a persistence measure to
\[\Psi_w(\mu)=\Bigl(w_i\int\varphi\,d\mu\Bigr)_{i\in\mathbb Z,\ \varphi\in\cH_i}.\]
With $L_i(\xi)=\sum_{\varphi\in\cH_i}\bigl|\int\varphi\,d\xi\bigr|$, $\|\Psi_w(\nu)-\Psi_w(\mu)\|_1=\sum_iw_iL_i(\nu-\mu)$.
\end{definition}
A point lies in at most four windows of a level, so $\|\Psi_w(\mu)\|_1\le4\Pers(\mu)$. This is a summed analogue
of~\cite[Thm.~4.3]{Mitra2024}, stated for the bottleneck distance into $\ell_2$: points replace landmark
diagrams, and the radii $2^i$ the scales $R_k$, increasing in part~(1) and decreasing to $0$ in part~(2). The hats with $\delta(p)=2^i$ form a Whitney decomposition of
$T$, the ladder of \cref{sec:ladder}; those with $\delta(p)\ge2^{i+j}$ refine it $j$ times.
Weights go by radius, so small moves far from the diagonal are read. Each level is $4$-Lipschitz for $\OT$; the lower side needs two lemmas (\cref{app:uniform}).

\begin{lemma}[Localized hierarchical bound]\label[lemma]{lem:local}
Let $f\colon\overline T\to\R$ be $1$-Lipschitz with $f=0$ on $\diag$ and $|f|\le A$, and let $a<b$ be
integers with $2^b\ge A$. For every signed measure $\xi$ with $\nxi<\infty$,
$\int f\,d\xi\le21\sum_{i=a}^bL_i(\xi)+2\int\min\{\delta,2^{a+1}\}\,d|\xi|$.
\end{lemma}
To use a window of levels around the distance, the potential must be no larger than the distance.
\begin{lemma}[Amplitude]\label[lemma]{lem:amplitude}
For finite diagrams $\mu,\nu$ with $t=\OT(\mu,\nu)$ there is a $1$-Lipschitz $f$ with $f=0$ on $\diag$,
$|f|\le t$ and $\int f\,d(\nu-\mu)=t$.
\end{lemma}
The first is the hierarchical-basis argument of \cref{thm:pyramid}, stopped at the amplitude of the
potential. The second uses integrality: deleting a unit of mass anywhere
at cost $t$ leaves the optimal cost unchanged, and the dual is a potential bounded by $t$. Together they read a difference at scale $t$ from the
$O(\log n)$ levels around $t$, at any height.

\begin{theorem}[Coarse and uniform]\label{thm:uniform}
Let $n\ge1$, $1\le p\le\infty$ and $\rho_-(t)=\inf_{s\ge t}\frac s{42}\min\{w_i:\ s/(32n)<2^i\le2s\}$. For all
$A,B\in\mathcal D_n$,
\[\rho_-\bigl(W_p(A,B)\bigr)\ \le\ \|\Psi_w(B)-\Psi_w(A)\|_1\ \le\ 4\,(2n)^{1-1/p}\,W_p(A,B).\]
For $w_i=c/(1+i^2)$, $\rho_-(t)\ge c\,t/\bigl(42\,(1+(|\log_2t|+\log_2(32n)+1)^2)\bigr)$, so $\Psi_w$ is a coarse and
uniform embedding of $(\mathcal D_n,W_p)$ into $\ell_1$ for every $p$, the bottleneck distance included.
\end{theorem}
The cases $p>1$ follow from $p=1$, as $W_p\le W_1\le(2n)^{1-1/p}W_p$ on $\mathcal D_n$. Slowly decaying weights are needed: if
$\sum_{i\ge0}w_i2^i<\infty$, then $\|\Psi_w(\{x\})\|_1$ stays bounded as $\delta(x)\to\infty$, and $\Psi_w$ is not coarse.
The polynomial factor in the upper gauge, infinitely many coordinates, and in every ball a hat not affine on it are forced:
\begin{proposition}[What is forced]\label[proposition]{prop:forced}
(a) Let $\Gamma$ be an additive map from finite diagrams to a normed space, $p>1$, and $C(n)$ the least
constant with $\|\Gamma(A)-\Gamma(B)\|\le C(n)\,W_p(A,B)$ on $\mathcal D_n$. Then $C(n)\ge L\,n^{1-1/p}$, where
$L=\sup_{x\ne y}\|\Gamma(\{x\})-\Gamma(\{y\})\|/\|x-y\|_\infty$, every upper gauge on $\mathcal D_n$ has
$\rho_+(t)\ge n\sup\{\|\Gamma(\{x\})-\Gamma(\{y\})\|:\|x-y\|_\infty\le tn^{-1/p}\}$, and $L=0$ implies $\Gamma=0$ unless
$C(1)=\infty$; if $\Gamma$ is uniformly continuous for $W_p$ on all finite diagrams, $\Gamma=0$.
(b) A linear map with $K$ continuous coordinates is not injective on $\mathcal D_n$ if $2n>K$.
(c) If every hat of a set of capped hats is affine on an open ball $U\subset T$, the set does not
separate $\{x,x\}$ from $\{x+e,x-e\}$ when $x\pm e\in U$.
\end{proposition}
So $n^{1-1/p}$ is the price of additivity. The $1$-Lipschitz map of~\cite{Mitra2024} has the factor
$2^{-n}$ in its lower gauge, and the linear sliced Wasserstein embedding a distortion $O(n^2)$ at every
scale~\cite{Carriere2017}. For mean measures, mass and height take the place of the number of points.

\begin{theorem}[Mean measures]\label{thm:measures}
Let $\mu,\nu$ be persistence measures of mass at most $M$ supported in $\{\delta\le H\}$, and
$\rho^{M,H}_-(t)=\frac t{42}\min\{w_i:\ t/(32M)<2^i<2H\}$. Then
$\rho^{M,H}_-(\OT(\mu,\nu))\le\|\Psi_w(\nu)-\Psi_w(\mu)\|_1\le4\,\OT(\mu,\nu)$, and for $1<p<\infty$ the same
holds with $\OTp^p/(2H)^{p-1}$ in the lower gauge and $4(2M)^{1-1/p}\OTp$ on the right.
\end{theorem}
For measures the height bounds the amplitude. A restriction of this kind is needed: mass-zero measures on planar grids have no uniform or coarse embedding into Hilbert
space with moduli uniform in the grid~\cite[Thm.~3.7]{NaorSchechtman2007}. As $(\ell_1,\|x-y\|_1^{1/2})$ embeds
isometrically into Hilbert space, \cref{thm:uniform} also gives an embedding there, with gauges $\rho_\pm^{1/2}$.
Computed embeddings are truncations (\cref{sec:place}).\label{sec:wpmain} Weights $r^{p-1}$, pooling, powers
$\int\varphi^\beta$ and slice stacks of multiparameter modules are in \cref{sec:wp,sec:slices}.

\section{Global windows: the sliced Wasserstein distance}\label{sec:sw}

The sliced Wasserstein distance~\cite{Rabin2011}, in the form of Carri\`ere, Cuturi and
Oudot~\cite{Carriere2017} for persistence diagrams, averages over directions $\theta\in S^1$ the
one-dimensional $1$-Wasserstein distance between the projections of $A$ together with the diagonal
projections of $B$, and of $B$ together with those of $A$:
$\SW(A,B)=\frac1{2\pi}\int_{S^1}W\bigl(\langle A,\theta\rangle+\langle\pi_\Delta B,\theta\rangle,\
\langle B,\theta\rangle+\langle\pi_\Delta A,\theta\rangle\bigr)\,d\theta$, where $\pi_\Delta(b,d)=(\frac{b+d}2,\frac{b+d}2)$,
the projections are counting measures on $\R$, and $\langle\cdot,\cdot\rangle$ is the Euclidean inner product in
$(b,d)$. In this section it is the windowed embedding whose windows are half-planes.

\begin{proposition}[Sliced Wasserstein as a windowed embedding]\label[proposition]{prop:swl1}
Let $\Omega=S^1\times\R$, $d\nu=d\theta\,dx/(2\pi)$ with $d\theta$ the arc length, and
$\psi_{\theta,x}(p)=\mathbf 1[\langle p,\theta\rangle\le x]-\mathbf 1[\langle\pi_\Delta p,\theta\rangle\le x]$.
\begin{enumerate}[label=(\alph*),leftmargin=*,itemsep=1pt]
\item $\SW(A,B)=\|\Psi A-\Psi B\|_{L_1(\nu)}$ for all finite diagrams $A,B$, with $\Psi$ additive over points.
\item The mass condition holds with $c=2\sqrt2/\pi$, and $\|\Psi\mu\|=\frac{2\sqrt2}\pi\Pers(\mu)$ for every persistence
measure $\mu$.
\item $\mathcal F_\psi$ consists of the potentials
$g(p)=\frac1{2\pi}\int_{S^1}\bigl(h_\theta(\langle p,\theta\rangle)-h_\theta(\langle\pi_\Delta p,\theta\rangle)\bigr)\,d\theta$ with
$(\theta,s)\mapsto h_\theta(s)$ jointly measurable and each $h_\theta$ $1$-Lipschitz: integrals of ridge functions,
corrected at the diagonal.
\end{enumerate}
\end{proposition}
The quantile form of the one-dimensional distance, used in~\cite[Prop.~2.1]{Carriere2017}, is not additive in
the diagram; the form with distribution functions is. We write $\SW(\mu,\mu')=\|\Psi\mu-\Psi\mu'\|$ for persistence
measures as well. A coordinate $(\theta,x)$ counts the points beyond a line, net of their diagonal projections:
its window is a half-plane, the same for points at every height.

\begin{proposition}[Sharp upper constant]\label[proposition]{prop:swupper}
For all persistence measures $\mu,\mu'$,
\[\SW(\mu,\mu')\le\frac{4\sqrt2}\pi\,\OT(\mu,\mu'),\]
and $4\sqrt2/\pi$ is the least such constant; it is approached by a point mass at $x$ against one at
$x+\eps(1,1)$ as $\eps\to0$, a small move parallel to the diagonal. On diagrams with at most $n$ points,
$\SW(A,B)\le\frac{4\sqrt2}\pi(2n)^{1-1/p}W_p(A,B)$ for $1\le p\le\infty$.
\end{proposition}
The constant $4\sqrt2/\pi\approx1.80$ improves the $2\sqrt2\approx2.83$ of~\cite[Thm.~3.3]{Carriere2017}, which
bounds $|\langle v,\theta\rangle|$ by $|v|$ for each direction instead of averaging over directions, and holds for all
persistence measures. A small move perpendicular to the diagonal changes only $\delta$ and costs
$2\sqrt2/\pi$ per unit, the mass constant.

\paragraph*{Lower bound: what is known.}
On diagrams with at most $n$ points Carri\`ere, Cuturi and Oudot proved
$d_1(A,B)/(2M)\le\SW(A,B)$ with $M=1+2n(2n-1)$~\cite[Thm.~3.4]{Carriere2017}, where $d_1=W_1$ for the ground metric
$\|\cdot\|_\infty$.\footnote{The sorted matching between the two augmented projections depends only on the order of
the projections within each augmented diagram, $A\cup\pi_\Delta B$ and $B\cup\pi_\Delta A$, so the directions
that cut $S^1$ into intervals of constant matching are those at which two points of the same augmented diagram
project to the same value; their number is the one counted in~\cite{Carriere2017}. \texttt{code/verify\_sw.py}
finds the matching constant on all $1{,}053$ intervals of $50$ random pairs.} With \cref{prop:swupper} and
$W_p\le W_1$, for $1\le p\le\infty$,
\[\frac{W_p(A,B)}{2M}\le\SW(A,B)\le\frac{4\sqrt2}\pi(2n)^{1-1/p}W_p(A,B),\]
so the sliced Wasserstein distance is a linear bi-Lipschitz, hence coarse and uniform, embedding of diagrams
with at most $n$ points into $L_1$, with distortion $O(n^2)$ for $W_1$. Since $(L_1(\nu),\|f-g\|_1^{1/2})$ embeds
isometrically into a Hilbert space (\cref{lem:subgraph}), $\SW^{1/2}$ is a coarse and uniform embedding into
Hilbert space with gauges $(t/2M)^{1/2}$ and $(\frac{4\sqrt2}\pi(2n)^{1-1/p}t)^{1/2}$. These consequences of
Carri\`ere, Cuturi and Oudot's bounds are known: Weighill notes that their construction induces a coarse
embedding of diagrams with at most $n$ points into Hilbert space and gives the planar bound from their
proof~\cite[Sec.~1 and Remark~1]{Weighill2023}; Pegoraro records that the sliced Wasserstein distance is
bi-Lipschitz equivalent to partial optimal transport for a bounded number of points~\cite{Pegoraro2026};
Dym et al.\ cite the distortion $O(n^2)$ in the plane and prove bounds for sorting-based embeddings in every
dimension~\cite{Dym2026}; and Carri\`ere and Bauer ask whether a lower bound independent of the number of
points exists~\cite{Carriere2019-nx}. What the windowed form adds is \cref{prop:swupper}, valid for all
persistence measures, and the comparison with local windows below.

The counting proof does not extend to mean measures, which have no number of points. For probability
measures on a ball, the plain $1$-Wasserstein distance is bounded by a H\"older power of the sliced
one~\cite[Thm.~3, Cor.~1]{Nadjahi2020}; whether the sliced distance between persistence measures
of bounded mass and height has a near-linear lower gauge we do not know.

\paragraph*{Global against local windows.}
The windows of the sliced Wasserstein distance are half-planes: a coordinate that changes says on which side
of a line the populations differ, not where in the plane. Its lower bound is proved by counting matchings, not
by synthesis, and pays $n^2$ at every scale. TEMPLE's windows are capped hats of bounded radius: a coordinate that
changes says where (\cref{prop:where}); its lower gauge is a local, scale-graded synthesis
(\cref{rem:templesynth}) that pays $\log^2(tn)$ instead, and it covers mean measures of bounded mass and height
(\cref{thm:measures}). Disks of Whitney size (\cref{sec:disks}) sit between the two. Which windows detect a given
difference between populations is a different question, taken up in \cref{sec:detection}.

\begin{remark}[Numerical checks]\label[remark]{rem:swchecks}
\texttt{code/verify\_sw.py} (deterministic; $20{,}000$ directions, exact one-dimensional matchings) gives
$|\SW(\{p\},\emptyset)/\delta(p)-2\sqrt2/\pi|\le4\times10^{-9}$ over $200$ points; $\SW/\eps$ for a move by $\eps(1,1)$
equal to $1.7556$, $1.7961$, $1.8002$, $1.8006$ for $\eps=10^{-1},\dots,10^{-4}$, against $4\sqrt2/\pi=1.80063$, and
$0.90032$ for moves perpendicular to the diagonal; $\max\SW/d_1=1.740$ over $2{,}000$ random pairs with at most four
points; and $\min\SW/d_1$ between $0.62$ and $0.67$ for $n=1,\dots,4$, far above $1/(2M)$, with $0.80$ to $0.82$ on
pairs whose axis projections agree, at heights up to $10^3$ and scales down to $10^{-3}$.
\end{remark}

\section{Whitney disks: a local sliced Wasserstein}\label{sec:disks}

TEMPLE loses a factor $\log^2t$ at fixed $n$ because its hats are Lipschitz. A split
$\{x,x\}\to\{x+e,x-e\}$ at height $H$ is read only by hats with a kink within $|e|$ of $x$, and summing the
weights over all refinement depths down to $|e|$ costs $\log(H/|e|)$. The sliced Wasserstein distance
(\cref{sec:sw}) pays no such factor because its windows are indicators of half-planes, whose jumps see a split at
every scale with the same weight. This section studies the local version of that mechanism: indicators of disks
whose radius is the distance to the diagonal. Throughout, $|\cdot|$ is the Euclidean norm in the coordinates $(b,d)$,
$\mathcal D_n$ is the set of diagrams with at most $n$ points, and on diagrams $\OT=W_1$ for the ground metric
$\|\cdot\|_\infty$.

\begin{definition}[Whitney disks]\label[definition]{def:disks}
For $p\in T$ let $D_p$ be the closed Euclidean disk of radius $\delta(p)$ centered at $p$; it lies in $T$, since the
Euclidean distance of $p$ to the diagonal is $\sqrt2\,\delta(p)$. The \emph{Whitney disk embedding} $\Lambda$ is the
windowed embedding (\cref{sec:windowed}) with index space $\Omega=T$, measure $d\nu(p)=dp/\delta(p)^2$ and windows
$\psi_p=\delta(p)\,1_{D_p}$:
\[
\Lambda(\mu)(p)=\delta(p)\,\mu(D_p),\qquad \|\Lambda(\mu)-\Lambda(\mu')\|=\int_T\bigl|(\mu-\mu')(D_p)\bigr|\,\frac{dp}{\delta(p)} .
\]
For $x\in T$ let $E_x=\{p\in T:\ x\in D_p\}$, so that $\Lambda(\delta_x)=\delta\,1_{E_x}$; for $x\in\diag$ put $E_x=\emptyset$.
\end{definition}

We use the orthonormal frame $\mathsf n=(-1,1)/\sqrt2$, pointing away from the diagonal, and $\tau=(1,1)/\sqrt2$,
the directions $\omega(\psi)=\cos\psi\,\mathsf n+\sin\psi\,\tau$, and $k(\psi)=1-\cos\psi/\sqrt2\in[1-\frac1{\sqrt2},1+\frac1{\sqrt2}]$.
Then $\nabla\delta=\mathsf n/\sqrt2$ and $\|e\|_\infty=(|\langle e,\mathsf n\rangle|+|\langle e,\tau\rangle|)/\sqrt2$.

\begin{lemma}[Geometry and mass]\label[lemma]{lem:disk-mass}
In polar coordinates $p=x+\rho\,\omega(\psi)$ about $x\in T$, $E_x=\{\rho\le\delta(x)/k(\psi)\}$: an ellipse with focus $x$,
directrix the diagonal and eccentricity $1/\sqrt2$, on whose boundary $\delta(p)=\rho$. If $p\in E_x$ then
$(1-\frac1{\sqrt2})\delta(p)\le\delta(x)\le(1+\frac1{\sqrt2})\delta(p)$. Moreover
\[
\int\psi_p(x)\,d\nu(p)=\int_{E_x}\frac{dp}{\delta(p)}=c_0\,\delta(x),\qquad c_0=4\pi(\sqrt2-1)\approx5.205,
\]
so $\|\Lambda(\mu)\|=c_0\Pers(\mu)$ for $\mu\ge0$, and $\Lambda(\xi)$ is defined with $\|\Lambda(\xi)\|\le c_0\Pers(|\xi|)$ for every signed
$\xi$ with $\Pers(|\xi|)<\infty$.
\end{lemma}

So $\Lambda$ satisfies the mass condition of a windowed embedding with constant $c_0$. It is local: the coordinate
at $p$ reads only $D_p$, of radius $\delta(p)$, and only points of height between $(1-\frac1{\sqrt2})\delta(p)$ and
$(1+\frac1{\sqrt2})\delta(p)$. It is capped up to a constant: one point $x$ contributes $\delta(p)\le(2+\sqrt2)\delta(x)$ to a
coordinate, and $\Lambda(\delta_x)\to0$ as $x\to\diag$. It is invariant under dilations and under translations along
the diagonal, since $dp/\delta$ is homogeneous of degree $1$ and so is $\OT$; any lower gauge of $\Lambda$ on $\mathcal D_n$ can
therefore be taken linear. And it is injective on finitely supported signed measures: $p\mapsto\xi(D_p)$ jumps by the
mass of $x$ across $\partial E_x$, away from the finitely many points where two of these ellipses meet.

\subsection{Upper bound and the level-line identity}

By \cref{sec:windowed} the best upper constant of a windowed embedding is the Lipschitz constant of $x\mapsto\Lambda(\delta_x)$
on point masses. It is computed exactly.

\begin{theorem}[Upper bound, sharp]\label{thm:disk-upper}
For $x,y\in\overline T$, $\|\Lambda(\delta_x)-\Lambda(\delta_y)\|=\nu'(E_x\triangle E_y)\le2\sqrt2\,\pi\,\|x-y\|_\infty$, where
$d\nu'=dp/\delta(p)$. Consequently, for all persistence measures $\mu,\mu'$,
\[\|\Lambda(\mu)-\Lambda(\mu')\|\le2\sqrt2\,\pi\,\OT(\mu,\mu'),\]
and on $\mathcal D_n$, $\|\Lambda(A)-\Lambda(B)\|\le2\sqrt2\,\pi\,(2n)^{1-1/p}\,W_p(A,B)$ for $1\le p\le\infty$. The constant
$2\sqrt2\,\pi\approx8.886$ is attained in the limit of small moves perpendicular to the diagonal.
\end{theorem}

For the lower side, $\Lambda$ is computed level by level.
\begin{proposition}[Slicing by height]\label[proposition]{prop:disk-slice}
For a finite signed measure $\xi=\sum_xm_x\delta_x$ on $T$, let $u_x=(b_x+d_x)/\sqrt2$ and
$\ell_x(r)=\sqrt{(2\delta(x)^2-(r-2\delta(x))^2)_+}$. Then
\[
\|\Lambda(\xi)\|=\sqrt2\int_0^\infty\frac{dr}{r}\int_\R\Bigl|\sum_xm_x\,1\bigl[|u-u_x|\le\ell_x(r)\bigr]\Bigr|\,du
=\sqrt2\int_0^\infty W_1(\alpha_r,\beta_r)\,\frac{dr}{r},
\]
where, if $\xi=A-B$ with $A,B$ diagrams, $\alpha_r$ puts a unit mass at $u_x-\ell_x(r)$ for $x\in A$ and at $u_y+\ell_y(r)$ for
$y\in B$, and $\beta_r$ at $u_x+\ell_x(r)$ for $x\in A$ and at $u_y-\ell_y(r)$ for $y\in B$, omitting points with $\ell=0$.
\end{proposition}

So $\Lambda$ is a sliced Wasserstein distance in which the slicing parameter is the height $r$ of the window, not a
direction, and each point is replaced by the two ends of its chord on the level line $\delta=r$. The analogue of the
angles at which the matching of Carri\`ere, Cuturi and Oudot changes is the following.

\begin{lemma}[Crossings]\label[lemma]{lem:disk-cross}
If $\mathrm{supp}\,\xi$ has $m$ points, the order of the $2m$ chord ends $u_x\pm\ell_x(r)$ is constant on each of at most
$4m(m-1)+2m+1$ intervals of $r$.
\end{lemma}

\subsection{Lower bounds}

The lower gauge starts with single points, where it is a constant.
\begin{theorem}[One point]\label{thm:disk-one}
For $x,y\in T$ with $z=y-x$,
\[\|\Lambda(\delta_x)-\Lambda(\delta_y)\|\ge c_1\bigl(\min\{|z|,\delta(x)\}+\min\{|z|,\delta(y)\}\bigr)\ge c_1\,\OT(\delta_x,\delta_y),\]
with $c_1=2\sqrt2\,\pi/(3(5\sqrt2+6))\approx0.227$.
With $\|\Lambda(\delta_x)\|=c_0\delta(x)$, $\Lambda$ is bi-Lipschitz on $\mathcal D_1$, with constants $c_1$ and $2\sqrt2\,\pi$.
\end{theorem}

The same constant survives a point that splits in two.
\begin{corollary}[Splits]\label[corollary]{cor:disk-split}
If $x\pm e\in T$, then $\|\Lambda(\{x,x\})-\Lambda(\{x+e,x-e\})\|\ge\frac{c_1}4\,\OT(\{x,x\},\{x+e,x-e\})$, for every $|e|$ and every height:
there is no factor $\log(\delta(x)/|e|)$.
\end{corollary}

The proof uses integrality: $2\cdot1_{E_x}-1_{E_{x+e}}-1_{E_{x-e}}$ is an integer, so it is at least $1$ in absolute value
wherever it is nonzero. Diagrams have this and mean measures do not (\cref{prop:disk-measures}).

For clusters small against their height, $\Lambda$ becomes a weighted sliced Wasserstein distance without a diagonal.
Let $W_{1,\infty}(A',B')$ denote the matching cost of two multisets of the same size in $\R^2$ for $\|\cdot\|_\infty$.

\begin{proposition}[Local regime]\label[proposition]{prop:disk-local}
Let $x_0\in T$, let $A',B'\subset\R^2$ be multisets with $|A'|=|B'|=n$, and put $A_s=x_0+sA'$, $B_s=x_0+sB'$. Then
\[\lim_{s\to0}\frac{\|\Lambda(A_s)-\Lambda(B_s)\|}s=\int_0^{2\pi}W_1\bigl(\langle A',\omega(\psi)\rangle,\langle B',\omega(\psi)\rangle\bigr)\frac{d\psi}{k(\psi)},\]
\[\lim_{s\to0}\frac{\OT(A_s,B_s)}s=W_{1,\infty}(A',B'),\]
the first a sliced Wasserstein distance with direction weights $1/k\in[2-\sqrt2,2+\sqrt2]$. Consequently
\[\liminf_{s\to0}\frac{\|\Lambda(A_s)-\Lambda(B_s)\|}{\OT(A_s,B_s)}\ge\frac{(2-\sqrt2)\,\pi}{1+n(n-1)} .\]
\end{proposition}

The count $1+n(n-1)$ is that of Carri\`ere, Cuturi and Oudot~\cite[Thm.~3.4]{Carriere2017} without a diagonal: the sorted
matching of the projections changes only where two points of $A'$, or two of $B'$, project to the same point.

\begin{conjecture}\label[conjecture]{conj:disk-Dn}
There is $c(n)\ge1/\mathrm{poly}(n)$, we expect of order $1/n^2$, with $\|\Lambda(A)-\Lambda(B)\|\ge c(n)\,\OT(A,B)$ for all
$A,B\in\mathcal D_n$. Then $\Lambda$ is bi-Lipschitz on $(\mathcal D_n,W_p)$ for every $p\in[1,\infty]$, with distortion polynomial in $n$
and independent of scale and height.
\end{conjecture}

The conjecture holds for $n=1$ (\cref{thm:disk-one}), for splits (\cref{cor:disk-split}), for clusters small against
their height (\cref{prop:disk-local}), for $\xi\ge0$ (\cref{lem:disk-mass}) and for configurations whose clusters are far
apart, by additivity. What is missing is the gluing of these regimes: a configuration can carry clusters at many scales
and heights with cancellations between them. The route through \cref{prop:disk-slice,lem:disk-cross} needs two steps.
\begin{enumerate}[label=(\roman*)]
\item A lower bound for $\int_J\bigl|c+s_a\ell_a(r)-s_b\ell_b(r)\bigr|\,dr/r$ on an interval $J$ on which the order of the chord ends is
constant, the analogue of $\int_J|\cos|\ge|J|^2/(2\pi)$; the chord functions $\ell$ are flat near $r=2\delta$ and singular at the
ends of their support.
\item Assembling the 1D matchings of the levels, which pair chord ends into cycles through the points, into one planar
transport plan for $\xi$ whose cost their integral controls. Pairs matched across different heights, and deletions, enter
here.
\end{enumerate}
A non-explicit $c(n)>0$ might follow from a compactness argument: normalize, and pass to the limit along degenerating
sequences, which are either local configurations as in \cref{prop:disk-local} or have fewer clusters. We have not
carried this out. Numerically (\texttt{code/verify\_disks.py}; exact up to a one-dimensional quadrature by
\cref{prop:disk-slice}) the ratio $\|\Lambda(A)-\Lambda(B)\|/\OT(A,B)$ stays in $[3.6,8.8]$ on random diagrams with $n\le4$ and heights
over three decades, in $[3.39,4.58]$ on the X-ray-ambiguous pairs $\{(0,0),(1,1)\}$ against $\{(0,1),(1,0)\}$ placed high above
the diagonal at scales $10^{-1}$ to $10^{-3}$, and in $[5.52,8.89]$ on splits with $|e|/\delta$ from $0.3$ to $10^{-4}$; an adversarial
hill-climbing search finds no ratio below $2.67$ for $n\le4$.

\subsection{Mean measures and truncations}

Without integrality the lower gauge cannot be linear.
\begin{proposition}[No near-linear gauge on mean measures]\label[proposition]{prop:disk-measures}
Fix $M,H>0$. There are persistence measures $\mu_\eps,\mu'_\eps\ge0$ of mass at most $M$, supported in $\{\delta\le H\}$, with
$t_\eps=\OT(\mu_\eps,\mu'_\eps)\to0$ and
\[\|\Lambda(\mu_\eps)-\Lambda(\mu'_\eps)\|\le C\,t_\eps^{3/2}/\sqrt{MH},\]
$C$ an absolute constant. So no lower gauge of $\Lambda$ on these measures is linear in $t$, or linear up to a
polylogarithm.
\end{proposition}

The proof rests on a standard oscillatory-integral estimate~\cite[Ch.~VIII]{SteinHA1993}, which we use without
reproving. The mechanism is the one that helps on diagrams: a disk is large, and it averages a fine oscillation
away. TEMPLE keeps hats of every small radius at every height and reads the oscillation; its lower gauge on such
measures is near-linear (\cref{thm:measures}).

\begin{remark}[Finite truncations]\label[remark]{rem:disk-trunc}
A computed version reads $K$ disks, $\Lambda_K(A)=(\delta(p_j)A(D_{p_j}))_{j\le K}$. Moving one point inside a cell of the arrangement
of the $K$ circles changes nothing, so $\Lambda_K$ is not injective on $\mathcal D_1$ for any $K$, and its lower gauge vanishes below the
cell size: a resolution floor, as for PALACE. \Cref{prop:forced}(b) assumes continuous coordinates and does not apply;
the conclusion here is stronger. An importance-sampled statistic $\sum_j\omega_j\bigl|\overline{A(D_{p_j})}-\overline{B(D_{p_j})}\bigr|$,
with centers $p_j$ drawn from a density $q$ and $\omega_j=1/(K\delta(p_j)^2q(p_j))$, is an unbiased estimate of
$\|\Lambda(\bar A-\bar B)\|$ for each fixed pair, not a uniform guarantee, as for the sliced Wasserstein distance with finitely
many directions.
\end{remark}

\begin{table}[t]
\centering\small\setlength{\tabcolsep}{3pt}
\begin{tabular}{p{3.5cm}p{3.6cm}p{3.6cm}p{4.4cm}}
\toprule
& TEMPLE $\Psi_w$ (\cref{sec:uniform}) & sliced Wasserstein (\cref{sec:sw}) & Whitney disks $\Lambda$ \\
\midrule
windows & capped hats, local & half-planes, global & disks of radius $\delta$, local \\
upper gauge on $(\mathcal D_n,W_p)$ & $4(2n)^{1-1/p}t$ & $\frac{4\sqrt2}\pi(2n)^{1-1/p}t$ & $2\sqrt2\,\pi\,(2n)^{1-1/p}t$ \\
lower gauge on $\mathcal D_n$ & $t/\mathrm{polylog}(t,n)$ & $t/(2M)$, $M=1+2n(2n-1)$~\cite{Carriere2017} & $c(n)\,t$: \cref{conj:disk-Dn}; proved for $n=1$, splits, local regime \\
mean measures, mass $\le M$, height $\le H$ & near-linear (\cref{thm:measures}) & H\"older; $t^2$ in our example & at most $Ct^{3/2}$ (\cref{prop:disk-measures}) \\
finite truncations & resolution floor & finitely many directions & not injective on $\mathcal D_1$ \\
\bottomrule
\end{tabular}
\caption{Three windowed embeddings. The order $n^{1-1/p}$ of the upper gauge is forced for every additive map
(\cref{prop:forced}(a)), so all three share it.}\label{tab:disk-compare}
\end{table}

\paragraph*{In the experiments.} Used as a test (\cref{sec:exp}), the importance-sampled truncation of $\Lambda$ matches
the sliced Wasserstein test on the halo contrasts and improves on TEMPLE's test on the orbit contrasts, where both
local embeddings trail the sliced Wasserstein test (\cref{tab:instances}): within $0.03$ of it on the halos,
$+0.18$ $[0.11,0.26]$ and $+0.20$ $[0.12,0.28]$ over TEMPLE on the orbit contrasts $4.1$ and $4.3$, and $0.10$ to
$0.17$ below the half-planes there, whatever the number of centers, their placement or the disk radius.

\section{What a finite configuration reads}\label{sec:theory}

Throughout, $\mu,\nu$ are persistence measures, in the application the mean measures of two
populations, and $\xi=\nu-\mu$ with total variation $|\xi|$ and $\nxi:=\int\delta\,d|\xi|<\infty$.
We write $\Delta_k=\int\varphi_k\,d\xi$, so that $\Phi_k(\nu)-\Phi_k(\mu)=w_k\Delta_k$. The bounds
hold for any placement, with proofs in \cref{app:theory}; configurations are capped throughout. The upper side costs nothing.

\begin{proposition}[Upper bounds]\label[proposition]{prop:upper}
For every configuration, $\|\Phi(\nu)-\Phi(\mu)\|_2\le\OT(\mu,\nu)\le\nxi$.
\end{proposition}
The first inequality is (F1) for each hat; the second, the plan that sends the negative part of $\xi$
to the diagonal and brings the positive part from it. A coordinate that changes says where.

\begin{proposition}[Localization]\label[proposition]{prop:where}
If $\Phi_k(\nu)\ne\Phi_k(\mu)$ then $\xi$ is not zero on $B(p_k,r_k)$. If $\xi$ has one sign on
$B(p_k,r_k)$ then $|\Delta_k|=\int\varphi_k\,d|\xi|\ge\tfrac12r_k\,|\xi|(B(p_k,r_k/2))$.
\end{proposition}
With a band that controls the familywise error at level $\alpha$ (\cref{sec:exp}), with probability at
least $1-\alpha$ every reported window is then one on which the mean measures differ. The
lower side needs deep windows at the difference and no cancellation inside them.

\begin{definition}\label[definition]{def:hyp}
Let $h_0>0$. For a configuration and $\xi$ as above, with $\varphi^*=\max_k\varphi_k$ and every
denominator positive:
\begin{itemize}
\item the \emph{tail} is $T_\xi(h_0)=\int_{\delta<h_0}\delta\,d|\xi|$;
\item the \emph{relative depth} above $h_0$ is
  $\kappa=\int_{\delta\ge h_0}\varphi^*\,d|\xi|\,\big/\int_{\delta\ge h_0}\delta\,d|\xi|\in[0,1]$;
\item the \emph{overlap} is $o=\sum_k\int\varphi_k\,d|\xi|\,\big/\int \varphi^*\,d|\xi|\ \ge1$;
\item the \emph{coherence} is $\theta=\sum_k|\Delta_k|\,\big/\sum_k\int\varphi_k\,d|\xi|\in[0,1]$;
\item the \emph{participation} is $\zeta=\|\Delta\|_1/(\sqrt K\|\Delta\|_2)\in[K^{-1/2},1]$.
\end{itemize}
\end{definition}
The relative depth $\kappa$ is the share of the persistence of the difference above $h_0$ that the deepest
window at each point reads; under the cap no window is deeper than $\delta(x)$ at $x$, so $\kappa$
replaces the absolute depth $\tau/4$ of admissibility, impossible near the diagonal.
The coherence $\theta$ is $1$ when $\xi$ has one sign on each window and small when its signs cancel in them.
In these terms the embedded distance decomposes exactly.

\begin{proposition}[Decomposition, bookkeeping]\label[proposition]{thm:two}
Let the configuration have equal weights $w_k=K^{-1/2}$. With the quantities of \cref{def:hyp},
\[\|\Phi(\nu)-\Phi(\mu)\|_2\;=\;\frac{\theta\,o}{\zeta K}\int \varphi^*\,d|\xi|
\;\ge\;\frac{\theta\,o\,\kappa}{\zeta K}\bigl(\nxi-T_\xi(h_0)\bigr)
\;\ge\;\frac{\theta\kappa}{K}\bigl(\nxi-T_\xi(h_0)\bigr),\]
and, with \cref{prop:upper},
$\ \frac{\theta\kappa}{K}\bigl(\OT(\mu,\nu)-T_\xi(h_0)\bigr)\le\|\Phi(\nu)-\Phi(\mu)\|_2\le\OT(\mu,\nu)\le\nxi$.
\end{proposition}
The identity is bookkeeping: $\theta$ is the loss to cancellation, $o/\zeta\ge1$ what overlap and participation
give back, and $1/K$ the cost of equal weights in $\ell_2$, which disappears in $\ell_1$. Its content is in $\kappa$,
which a placement controls (\cref{lem:ladder}), and in $\theta$. Bounded overlap turns it into a lower bound on transport.

\begin{corollary}\label[corollary]{cor:ot}
If every point of $T$ lies in at most $\ell$ balls of the configuration then
$\OT(\mu,\nu)\ge\tfrac1\ell\|\Delta\|_1\ge\tfrac{\theta o\kappa}{\ell}\bigl(\nxi-T_\xi(h_0)\bigr)$.
\end{corollary}
When is $\theta$ bounded below? A sign condition on $\xi$ suffices, and a displacement
limits it.

\begin{proposition}[Coherence from the signs of the difference]\label[proposition]{prop:coh}
Let $S^\pm$ be the supports of $\xi^\pm$ and, for $x\in S^\pm$, $s(x)=\inf_{y\in S^\mp}\|x-y\|_\infty$. Then
\[\theta\ \ge\ 1-\chi,\qquad \chi=\sum_k\int_{\{s<2r_k\}}\varphi_k\,d|\xi|\Big/\sum_k\int\varphi_k\,d|\xi|.\]
If $\nu=g_\#\mu$ on $T$, $g:T\to\overline T$, $\|g(x)-x\|_\infty\le\eps$, then $\sum_k|\Delta_k|\le\eps\sum_k\mu\bigl(B(p_k,r_k+\eps)\bigr)$.
\end{proposition}
So $\theta\ge1-\chi$ is a condition on $\xi$ and the windows alone, conservative since it counts
as canceled all mass within $2r_k$ of the other sign, even in windows that read one sign. The second bound is a limit: a block of
width $2\sigma$ moved by $\eps\le\sigma$ inside a centered window of radius $r>2\sigma$ has
$\theta\le\sigma/(r-2\sigma)$ whatever $\eps$, so for a displacement $\theta$ is a matter of resolution. A ladder window at height
$\delta$ has radius $\delta$, so it can lose a displaced block of width $2\sigma\ll\delta$ to cancellation;
the pyramid keeps radius $\rho_0$ at every height and needs resolution alone (\cref{sec:pyramid}).
Refinement restores coherence: for $J\ge1$ let $\mathcal W_J$ be the hats of $\Psi_w$ centered between $2^J$ and
$2^{J+3}$ radii above the diagonal, and $\theta_J$ their coherence.

\begin{proposition}[Refinement restores coherence]\label[proposition]{prop:refine}
For every non-zero signed measure $\xi$ on $T$ with $\nxi<\infty$, $\theta_J(\xi)\to1$ as $J\to\infty$.
\end{proposition}
The convergence is pointwise in $\xi$, without a rate (\cref{app:uniform}): for a fixed $J$, a difference
that oscillates at scales below $2^{-J}\delta$ still cancels.

The bounds compare mean measures, the tests sample means; $|\Phi_k(D)|\le w_k\Pers(D)$
gives the coordinates the moments of $\Pers(D)$ for any point count (\cref{prop:clt}).

\section{Placing the landmarks}\label{sec:place}

Computing $\Psi_w$ means truncating it. We study two fixed truncations, a sparse one (the ladder, one
Whitney layer, \cref{sec:ladder}) and a dense one (the pyramid, a range of radii with equal weights,
\cref{sec:pyramid}), and then the optimal placement for given points (\cref{sec:placement}).

\subsection{A sparse placement: the ladder}\label{sec:ladder}

The sparsest truncation keeps one layer of hats touching the diagonal, one rung per dyadic height.
\begin{definition}\label[definition]{def:ladder}
The \emph{ladder} with lowest height $h_0$, spacing $s$ and extent $[m_0,m_1]$ has, for
$j=0,1,\dots,J$, landmarks at height $h_j=h_02^j$ above the diagonal, at
$m\in\{m_0,m_0+sh_j,m_0+2sh_j,\dots\}$ up to the first value at or beyond $m_1$, with radius
$r=h_j$ and equal weights.
\end{definition}
The cap holds with equality: every ball touches the diagonal. In the coordinates $(m,\delta)$ a
ball of rung $j$ is the diamond $|m-m_k|+|\delta-h_j|<h_j$, so each coordinate is a sum over the points
below $2h_j$ in a window of the diagonal, weighting a short-lived point by about its
half-persistence. The number of landmarks is about $2(m_1-m_0)/(sh_0)$, dominated by the lowest
rung; we fix a budget $K$ and take the smallest $h_0$ that fits it.

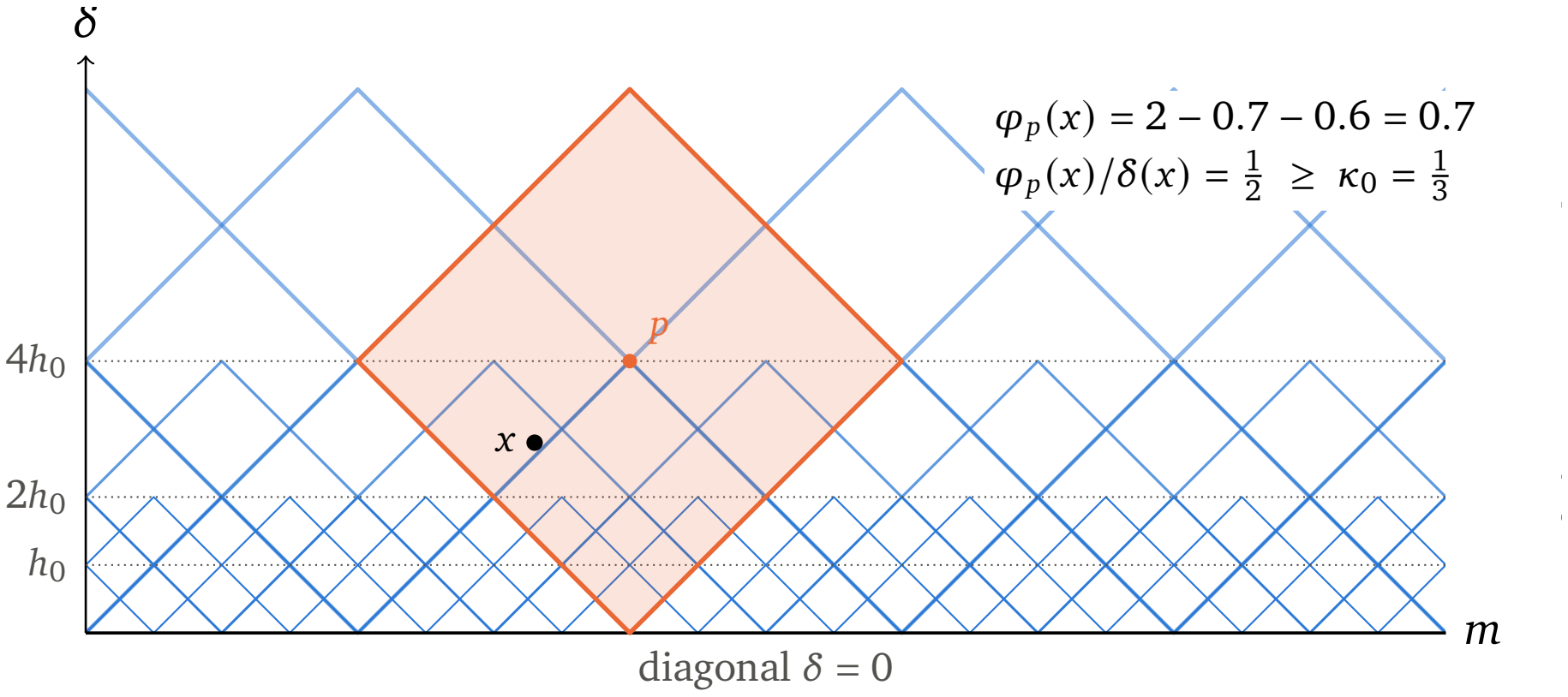
\begin{figure}[t]
\centering
\begin{tikzpicture}[x=1.05cm,y=1.05cm,line join=round]
  \definecolor{lblue}{HTML}{2a78d6}
  \definecolor{lorange}{HTML}{eb6834}
  \definecolor{lmuted}{HTML}{52514e}
  \clip (-1.05,-0.55) rectangle (10.85,4.6);
  \foreach \c in {0,2,4,6,8,10} {\draw[lblue,line width=0.9pt,opacity=0.55] (\c-2,2)--(\c,4)--(\c+2,2)--(\c,0)--cycle;}
  \foreach \c in {0,...,10} {\draw[lblue,line width=0.6pt,opacity=0.75] (\c-1,1)--(\c,2)--(\c+1,1)--(\c,0)--cycle;}
  \foreach \c in {0,0.5,...,10} {\draw[lblue,line width=0.4pt] (\c-0.5,0.5)--(\c,1)--(\c+0.5,0.5)--(\c,0)--cycle;}
  \fill[white] (-1.05,-0.55) rectangle (0,4.6);
  \fill[white] (10,-0.55) rectangle (10.85,4.6);
  \draw[line width=0.7pt] (0,0)--(10,0) node[right] {$m$};
  \draw[line width=0.5pt,->] (0,0)--(0,4.25) node[above] {$\delta$};
  \foreach \h/\l in {0.5/h_0,1/2h_0,2/4h_0} {\draw[lmuted,densely dotted] (0,\h)--(10,\h); \node[left,lmuted] at (0,\h) {\footnotesize$\l$};}
  \node[below,lmuted] at (5,0) {\footnotesize diagonal $\delta=0$};
  \fill[lorange,opacity=0.18] (4-2,2)--(4,4)--(4+2,2)--(4,0)--cycle;
  \draw[lorange,line width=1.0pt] (4-2,2)--(4,4)--(4+2,2)--(4,0)--cycle;
  \fill[lorange] (4,2) circle (1.6pt);
  \node[above right,lorange] at (4,2) {\footnotesize $p$};
  \fill (3.3,1.4) circle (1.8pt);
  \node[left] at (3.3,1.4) {\footnotesize $x$};
  \node[right,align=left,fill=white,inner sep=2pt] at (6.6,3.55) {\footnotesize $\varphi_p(x)=2-0.7-0.6=0.7$\\[-1pt]\footnotesize $\varphi_p(x)/\delta(x)=\tfrac12\ \ge\ \kappa_0=\tfrac13$};
\end{tikzpicture}
\caption{The ladder with spacing $s=1$ in the coordinates $(m,\delta)$: rungs at heights $h_0$,
$2h_0$, $4h_0$, every window touching the diagonal, the landmarks of each rung every second
landmark of the rung below. A point $x$ between two rungs lies deep in a window of the upper one;
the relative depth $\varphi_p(x)/\delta(x)$ is at least $\kappa_0=\frac13$ everywhere in the extent
(\cref{lem:ladder}), here $\frac12$.}\label{fig:ladder}
\end{figure}

Nested rungs make this sparse family deep enough for \cref{thm:two}.
\begin{lemma}\label[lemma]{lem:ladder}
Let $s<2$ and $m_0\ge h_J$, so that every landmark lies in $T$. Every $x$ with
$m_0\le m\le m_1$ and $h_0\le\delta<h_J$ satisfies $\max_k\varphi_k(x)\ge\kappa_0\,\delta(x)$ with
$\kappa_0=(1-\tfrac s2)/(1+\tfrac s2)$: $\kappa_0=\tfrac13$ for $s=1$ and $\tfrac17$ for $s=1.5$. A
point lies in at most $\lceil2/s\rceil$ balls of each rung.
\end{lemma}
The proof (\cref{app:ladder}, \cref{fig:ladder}) compares, for a point between rungs $j$ and $j+1$, the hat of rung
$j+1$ above it with the nearest hat of rung $j$; it uses the nesting of the rungs, the landmarks of
rung $j+1$ being every second landmark of rung $j$. So $\kappa\ge\kappa_0$ in \cref{thm:two} when the
difference lies in the extent between $h_0$ and $h_J$, as on the halo diagrams (\cref{app:ladder}). The ladder's
sparsity is paid for by the condition on $\theta$.

\subsection{A dense placement: the pyramid}\label{sec:pyramid}

The ladder needs $\theta$ because its resolution at height $\delta$ is $\delta$: a difference that
changes sign inside a window is lost. The pyramid, the truncation of $\Psi_w$ to the radii from $\rho_0$
to about $H$ with equal weights, adds windows of radius $\rho_0$ at every height, and needs resolution alone: by (F1), $\OT$ is the supremum of $\int f\,d\xi$ over
$1$-Lipschitz $f$ vanishing on the diagonal, and up to resolution each such $f$ is a combination of the pyramid's hats with coefficients at most $21$, so $\OT\le21\sum_\varphi|\int\varphi\,d\xi|$ plus a
remainder.

\begin{definition}\label[definition]{def:pyramid}
Let $\rho_0>0$, $H\ge\rho_0$, $\rho_i=\rho_02^i$ and $I=\lceil\log_2(H/\rho_0)\rceil$. The \emph{dyadic
pyramid} $\mathcal P=\mathcal P(\rho_0,H)$ is the set of hats of radius $\rho_i$ centered at the lattice
points $p\in\rho_i\mathbb Z^2$ of the coordinates $(b,d)$ with $\delta(p)\ge\rho_i$, for $i=0,\dots,I$. Every such hat satisfies
the cap. We write $\|\Delta\|_{\mathcal P}=\sum_{\varphi\in\mathcal P}\bigl|\int\varphi\,d\xi\bigr|$.
\end{definition}
Read in full, the pyramid is faithful to transport with no condition on the difference.
\begin{theorem}[Two-sided bound without coherence]\label{thm:pyramid}
Let $\mu,\nu$ be persistence measures supported in $\{\delta\le H\}$ and $\xi=\nu-\mu$. Then
\[\tfrac1{21}\Bigl(\OT(\mu,\nu)-2\!\int\!\min\{\delta,2\rho_0\}\,d|\xi|\Bigr)\ \le\ \|\Delta\|_{\mathcal P}
\ \le\ 4\,(I+1)\,\OT(\mu,\nu).\]
\end{theorem}

In the $\ell_2$ distance with equal weights the distortion grows by at most $\sqrt K$. The upper bound
holds level by level; the lower bound is the hierarchical-basis decomposition of finite
elements~\cite{Yserentant1986}, truncated at the diagonal (\cref{app:pyramid}): every potential in (F1) is
a sum of hats with bounded coefficients, up to a remainder at most $\min\{2\delta,3\rho_0\}$.

The logarithm cannot be replaced by a constant: far from the diagonal, on a grid of spacing at least
$16\rho_0$ at heights above its diameter, the pyramid embeds planar transport into $\ell_1$ with distortion
$O(\log n)$ on an $n\times n$ grid, and every such embedding has distortion
$\Omega(\sqrt{\log n})$~\cite{NaorSchechtman2007}; a recent preprint claims
$\Omega(\log n)$~\cite{GartlandOstrovskii2026}. \Cref{thm:pyramid} adapts the multiscale embeddings of
\cref{sec:related} and the dyadic bands of~\cite[Lemma~4]{DivolLacombe2021quant}; what it adds is the form:
every coordinate is a capped hat, the tent template function of~\cite{PereaMunchKhasawneh2023}, that
reads one window and is $1$-Lipschitz for $\OT$, with explicit constants and the diagonal built in.
The remainder is what a move leaves below resolution; for a translated density the variation controls it.

\begin{proposition}[Translations]\label[proposition]{prop:displace}
In the coordinates $(b,d)$ let $\mu$ have a density $u$ whose extension $\bar u$ by zero to $\mathbb R^2$ has
bounded variation, $V(u)=|D_b\bar u|(\mathbb R^2)+|D_d\bar u|(\mathbb R^2)$ (jumps at the edge of the support
included), and let $\nu$, its translate by $e$ with $\|e\|_\infty=\eps$, also be supported in $T\cap\{\delta\le H\}$. (a) $|\xi|(T)\le\eps V(u)$, so the remainder of \cref{thm:pyramid}
is at most $4\rho_0\eps V(u)$. (b) If the support of $u$ has $\ell_\infty$-radius at most $\sigma$ and lies in
$\{\delta\ge\sigma+2\eps\}$, then $\OT(\mu,\nu)=\eps M$, $M=\mu(T)$, and
$\|\Delta\|_{\mathcal P}\ge\frac{\eps M}{21}\bigl(1-4\rho_0V(u)/M\bigr)$.
\end{proposition}
Both sides are linear in $\eps$, so the bound is informative as soon as $\rho_0<M/(4V(u))$, a scale of the
density, at every size of the move: a tent-shaped bump of $\ell_\infty$-radius $\sigma$ has $M/V(u)=\sigma/3$,
so $\rho_0<\sigma/12$ suffices (proof in \cref{app:pyramid}).
The price is size: about $\tfrac43A/\rho_0^2$ landmarks for a support of area $A$ in $(b,d)$, too many for
inference from a few hundred catalogs. Strips of the pyramid along the diagonal trade landmarks for
accuracy, and on long bands their number of coordinates is optimal up to a constant factor among linear embeddings with an error bound of that form.
A ladder provably needs some condition on the difference, $\theta$ in our case (\cref{prop:band,thm:lower},
\cref{app:strips}). Both placements are fixed in advance; it remains to place landmarks for given data.

\subsection{Optimal placement for given data}\label{sec:placement}

Given the points to be read, we take landmarks with the largest capped radius, $r=\delta(p)$, which
increases a hat pointwise; such a landmark is a point $p=(m_p,\delta_p)$, whose birth may be negative, with
$\varphi_p(x)=(\delta_p-|m_x-m_p|-|\delta_x-\delta_p|)_+$.

\begin{definition}\label[definition]{def:serve}
A landmark $p$ \emph{serves} $x$ at depth $\kappa\in(0,1)$ and scale ratio $\lambda\ge1$ if
$\varphi_p(x)\ge\kappa\,\delta_x$ and $\delta_p\le\lambda\,\delta_x$; $\mathrm{opt}_{\kappa,\lambda}(X)$ is the least number of
landmarks serving every point of a finite $X\subset\{\delta\ge h_0\}$.
\end{definition}
Depth is the pointwise form of $\kappa$: a served point $y$ has depth at least $\kappa$, and a point at
distance $r$ from it at least $(\kappa\delta_y-r)/(\delta_y+r)$, $\varphi$ and $\delta$ being $1$-Lipschitz. The
scale ratio bounds a window relative to the height it reads; without it the problem is one-dimensional.

\begin{proposition}[Unbounded window sizes]\label[proposition]{prop:stab}
$\mathrm{opt}_{\kappa,\infty}(X)$ is the least number of points of the line that stab the intervals
$[m_x-(1-\kappa)\delta_x,\ m_x+(1-\kappa)\delta_x]$, $x\in X$, and an optimal placement is found by
the greedy sweep in $O(n\log n)$ time.
\end{proposition}
With bounded windows the problem is two-dimensional; pruning the ladder to the points approximates it fast.
\begin{theorem}[Pruned ladder]\label{thm:pruned}
Fix $s<2$ and $h>0$. For each $x\in X$ let $j=\lfloor\log_2(\delta_x/h)\rfloor$ and pick, among the
nearest landmark to $x$ on the rung of height $h2^j$ and the nearest on the rung of height $h2^{j+1}$
(landmarks at $m\in s\,h2^j\mathbb Z$, respectively $s\,h2^{j+1}\mathbb Z$), the one with the larger hat
at $x$. The set $\Lambda_s(X)$ of picked landmarks is computed in $O(n)$ expected arithmetic operations (with floor, $\log_2$ and hashing) and
(a) serves every point of $X$ at depth $\kappa_0=(1-\tfrac s2)/(1+\tfrac s2)$ and scale ratio $2$;
(b) for every $\kappa^*\in(0,1)$ and $\lambda^*\ge1$,
\[|\Lambda_s(X)|\ \le\ \Bigl(\bigl\lfloor\log_2\tfrac{8\lambda^*}{1+\kappa^*}\bigr\rfloor+1\Bigr)
\Bigl\lfloor2+\tfrac{4(1-\kappa^*)}{s}\Bigr\rfloor\ \mathrm{opt}_{\kappa^*,\lambda^*}(X).\]
\end{theorem}
The proof (\cref{app:placement}) is a charging argument. For $s=1$, $\kappa^*=\tfrac13$, $\lambda^*=2$ the factor is $16$;
it is a constant-factor approximation at $\kappa^*=\kappa_0$, $\lambda^*=2$, bicriteria otherwise. A $(1+\eps)$-approximation costs more time.

\begin{theorem}[Approximation scheme]\label{thm:ptas}
For every $\kappa\in(0,1)$, $\lambda\ge1$ and $\eps>0$ there is an algorithm that, given a finite
$X\subset T$ with $n$ points, computes at most $(1+\eps)\,\mathrm{opt}_{\kappa,\lambda}(X)$ landmarks that
serve every point of $X$ at depth $\kappa$ and scale ratio $\lambda$, in time $n^{O(1/\eps^2)}$. The
constant in the exponent depends on neither $\kappa$ nor $\lambda$.
\end{theorem}
The landmarks that serve $x$ form $(m_x,0)+\delta_xS_0$ for one pentagon $S_0$, pseudo-disks in general position,
and local search for hitting pseudo-disks~\cite{MustafaRay2010} gives $1+\eps$ (\cref{app:placement}; also~\cite{Chan2003piercing}).

\section{Which windows detect a difference}\label{sec:detection}

The gauges of \cref{sec:windowed,sec:uniform,sec:sw,sec:disks} say whether a difference of mean measures
appears in the embedding; a test sees it through sampling noise, and the instance that is most faithful need
not be the one that detects best. This section gives the power of the permutation tests of \cref{sec:exp} on a
windowed embedding, a principle that decides between local and global windows, and rules that choose the
windows and the exponent from pilot data in closed form.

\paragraph*{Model.} Two groups of $m$ and $n$ independent diagrams, $D_1,\dots,D_m\sim P_A$ and
$D'_1,\dots,D'_n\sim P_B$, with mean measures $\mu_A,\mu_B$ and $\xi=\mu_B-\mu_A$; write $N=mn/(m+n)$. A
windowed embedding (\cref{def:windowed}), in practice a truncation to $K$ windows with weights
$w_\omega>0$, gives the coordinates $X(\omega)=\int\psi_\omega\,dD$ of a diagram, with means $\int\psi_\omega\,d\mu$
(Fubini, \cref{sec:prelim}), so the mean difference is the embedding of $\xi$,
\[\Delta(\omega)=\E X'(\omega)-\E X(\omega)=(\Psi\xi)(\omega),\]
and $\Sigma(\omega,\omega')=\mathrm{Cov}(X(\omega),X(\omega'))$. If $D$ is a Poisson process with intensity $\mu$,
Campbell's formula gives $\Sigma(\omega,\omega')=\int\psi_\omega\psi_{\omega'}\,d\mu$ exactly~\cite{Kingman1993}; in
general the second factorial moment measure adds a term, and the plug-in rules below use pilot covariances,
not this formula. The three statistics of \cref{sec:exp} are functionals of $D=\bar X'-\bar X$:
\[\tau_{\ell_1}(D)=\textstyle\sum_\omega w_\omega|D(\omega)|,\qquad
\tau_{\max}(D)=\max_\omega|D(\omega)|/s_\omega,\qquad \tau_2(D)=\textstyle\sum_{\omega\in\mathcal A}D(\omega)^2,\]
with $s_\omega$ the pooled standard deviation and $\mathcal A$ the active coordinates; $\tau_{\ell_1}(D)$ is
$\|\Psi(\hat\mu_B)-\Psi(\hat\mu_A)\|_{L_1}$ for the empirical mean measures, the embedding distance itself, and the
sliced Wasserstein test is $\tau_{\ell_1}$ for half-plane windows with Riemann weights (\cref{sec:sw}). Each is
calibrated by permuting the group labels, which gives exact level under exchangeability whatever $m,n$ and
the coordinates.

\begin{assumption}[Moments and local alternatives]\label[assumption]{ass:local}
The number $K$ of coordinates is fixed; $m,n\to\infty$ with $m/(m+n)\to\lambda\in(0,1)$; $\E X(\omega)^2<\infty$
under $P_A$ and $\sup_N\E|X'(\omega)|^{2+\epsilon}<\infty$ under $P_B=P_B^{(N)}$ for some $\epsilon>0$ and every $\omega$; and
$\sqrt N\,\Delta_N\to\eta$, $\mathrm{Cov}_{P_B^{(N)}}X'\to\Sigma$, the covariance under $P_A$.
\end{assumption}
For windows with $|\psi_\omega|\le c\,\delta$ the moment conditions follow from those of $\Pers(D)$, for every point
count (\cref{prop:clt}); for indicator windows (half-planes, disks, cells) they need moments of the number of points. In the experiments $P_B$ is the
mixture with prevalence $q$ of a shifted and a fiducial population, so $\Delta=q\Delta_1$, and the local
regime is $q\Delta_1$ of order $N^{-1/2}$.

\begin{theorem}[Local asymptotic power]\label{thm:lap}
Under \cref{ass:local}, let $G\sim\mathcal N(0,\Sigma)$ and let $\tau$ be $\tau_{\ell_1}$, $\tau_{\max}$ with $s_\omega$
replaced by $\Sigma(\omega,\omega)^{1/2}$, or $\tau_2$. The permutation test that rejects for large $\tau(\sqrt ND)$
has level at most $\alpha$ for every $N$, and power converging to
\[\beta_\tau(\eta)=\Pr\bigl(\tau(G+\eta)>c_{1-\alpha}\bigr),\qquad c_{1-\alpha}\ \text{the $(1-\alpha)$-quantile of }\tau(G).\]
\end{theorem}
The limit is the Gaussian test with known covariance; it is a statement for a fixed truncation, as in the
experiments, and for the full embedding it needs a central limit theorem in $L_1(\nu)$, which holds when
$\int\Sigma(\omega,\omega)^{1/2}\,d\nu<\infty$~\cite[Ch.~10]{LedouxTalagrand1991}, and its permutation counterpart, which we do
not prove. For the $\ell_1$ statistic the first two moments of the limit are explicit. Let
$\sigma_\omega=\Sigma(\omega,\omega)^{1/2}$, $\rho$ the correlations, and
\[e(z)=\E|Z+z|-\E|Z|=z\bigl(2\Phi(z)-1\bigr)+2\bigl(\phi(z)-\phi(0)\bigr),\]
\[h(\rho)=\tfrac2\pi\Bigl(\sqrt{1-\rho^2}+\rho\arcsin\rho-1\Bigr),\]
with $\Phi,\phi$ the standard normal distribution and density; $e(z)=z^2/\sqrt{2\pi}+O(z^4)$ for small $z$ and
$e(z)=|z|-\sqrt{2/\pi}+o(1)$ for large $|z|$, and $h(1)=1-2/\pi$, $h(\rho)=\rho^2/\pi+O(\rho^4)$.

\begin{corollary}[Signal-to-noise of the $\ell_1$ test]\label[corollary]{cor:snr}
In \cref{thm:lap},
\[\E\tau_{\ell_1}(G+\eta)-\E\tau_{\ell_1}(G)=\sum_\omega w_\omega\sigma_\omega\,e(\eta_\omega/\sigma_\omega),\qquad
\mathrm{Var}\,\tau_{\ell_1}(G)=\sum_{\omega,\omega'}w_\omega w_{\omega'}\sigma_\omega\sigma_{\omega'}h(\rho_{\omega\omega'}).\]
If
$\tau_{\ell_1}(G+\eta)$ is approximately normal with the variance of $\tau_{\ell_1}(G)$, the limiting power is
$\Phi(S-z_{1-\alpha})$ with
\[S=\frac{\sum_\omega w_\omega\sigma_\omega\,e(\eta_\omega/\sigma_\omega)}{\bigl(\sum_{\omega,\omega'}w_\omega w_{\omega'}\sigma_\omega\sigma_{\omega'}h(\rho_{\omega\omega'})\bigr)^{1/2}},\]
which for weak signals is $S\approx\sum_\omega w_\omega\eta_\omega^2/\sigma_\omega$ divided by $\sqrt{2\pi}$ times the same denominator.
\end{corollary}
For comparison, $\E\tau_2(G+\eta)-\E\tau_2(G)=\|\eta_{\mathcal A}\|_2^2$ and $\mathrm{Var}\,\tau_2(G)=2\,\mathrm{tr}(\Sigma_{\mathcal A}^2)$,
so the quadratic test weighs each coordinate by its signal alone and pays for correlated noise through
$\mathrm{tr}(\Sigma^2)$, while the $\ell_1$ test weighs it by $\eta^2/\sigma$, discounting noisy windows, and the band
needs one coordinate with $|\eta_\omega|/\sigma_\omega$ of order $\sqrt{2\log K_{\rm eff}}$. Weak signals are what the
experiments test: in the $\ell_1$ test they enter quadratically, so power is not governed by the embedding
distance $\|\eta\|_{L_1}$ that the gauges control. Strong signals are, and there the gauge gives a detection
boundary.

\begin{proposition}[Detection boundary from the lower gauge]\label[proposition]{prop:boundary}
Let $\sigma_*=\sup_{\|a\|_\infty\le1}\mathrm{sd}\bigl(\sum_\omega a_\omega w_\omega G_\omega\bigr)$ and
$\bar\sigma=\sum_\omega w_\omega\sigma_\omega$. The limiting power of the $\ell_1$ test is at least $1-\beta$ whenever
\[\|\eta\|_{L_1(w)}\ \ge\ 2\sqrt{2/\pi}\,\bar\sigma+\sigma_*\bigl(\sqrt{2\log(1/\alpha)}+\sqrt{2\log(1/\beta)}\bigr).\]
For TEMPLE on mean measures of mass at most $M$ in $\{\delta\le H\}$, \cref{thm:measures} gives
\[\|\eta\|=\lim_N\sqrt N\|\Psi_w\xi_N\|_1\ \ge\ \limsup_N\sqrt N\rho_-^{M,H}\bigl(\OT(\mu_A,\mu_B^{(N)})\bigr),\]
so a transport distance
above the right-hand side, mapped through the gauge, is detected.
\end{proposition}
The ratio of the lower gauge to the noise level $\bar\sigma$ is thus what geometry contributes to detection,
uniformly over alternatives; for a given alternative, $S$ decides.

\subsection{Local or global windows}\label{sec:matched}
For window counts the trade-off between local and global windows is explicit. Let the coordinates be the
indicator windows of disjoint sets $W_1,\dots,W_K$, equal weights, $D$ a Poisson process with intensity
$\mu$, and $h=\lim\sqrt N\xi_N$. The counts of disjoint sets are independent, so $\Sigma$ is diagonal with
$\sigma_k^2=\mu(W_k)$, $\eta_k=h(W_k)$, and we call $\mathrm{snr}_k=|h(W_k)|/\sqrt{\mu(W_k)}$ the signal-to-noise
ratio of the window and $I=\sum_k\mathrm{snr}_k^2$ the information of the partition.

\begin{proposition}[Windows of equal mass]\label[proposition]{prop:matched}
(a) Merging two windows never increases the information:
$\mathrm{snr}_{W\cup W'}^2\le\mathrm{snr}_W^2+\mathrm{snr}_{W'}^2$, with equality if and only if $h(W)/\mu(W)=h(W')/\mu(W')$.
(b) If the windows have equal mass, the weak-signal $S$ of \cref{cor:snr} is
\[S_K=\frac{I}{c\sqrt K},\qquad c=\sqrt{2\pi-4}\approx1.51.\]
(c) If $h=r\mu$ on a set $R$ with one sign of $r$ (a coherent change) and the windows partition $R$ into $K$
pieces of equal mass, $I=r^2\mu(R)$ for every $K$, so $S_K=S_1/\sqrt K$: one global window is best.
(d) If $R$ is a union of $L$ cells $C_j$ of equal mass with $h=(-1)^jr\mu$ on $C_j$ (an alternating
redistribution) and each window is a union of $J$ consecutive cells, $J\mid L$, then $S=0$ for even $J$ and
$S=r^2\mu(R)/(c\sqrt L\,J^{3/2})$ for odd $J$: the windows matched to the cells, $J=1$, are best, and the
global window detects nothing.
\end{proposition}
The information of a window is the squared coherence times a persistence-free mass ratio,
$\mathrm{snr}_W^2=\theta_W^2\,|h|(W)^2/\mu(W)$ with $\theta_W=|h(W)|/|h|(W)$ the coherence of \cref{def:hyp} for one
window, so $S_K=\sum_k\theta_k^2|h|(W_k)^2/\mu(W_k)\,/\,(c\sqrt K)$: the $\ell_1$ test rewards coherence squared and
pays $\sqrt K$ for the number of windows. Refinement raises every $\theta_k$ toward $1$ (\cref{prop:refine}) and
raises $K$; the best windows are as large as the difference is coherent. This is the pattern of the
experiments: on the orbits a parameter shifts persistent structure one way, a coherent change, and the
half-planes of sliced Wasserstein, which aggregate it, detect best; on the halos a change of cosmology
redistributes persistence with a sign pattern along the birth axis (\cref{sec:local}), and local windows
match the global ones (\cref{tab:permmix}). Half-planes are nested rather than disjoint, so (c) and (d) are
only the mechanism for them; \cref{cor:snr} with the pilot covariance is the quantitative statement.

\subsection{The exponent and the weights in closed form}\label{sec:pstar}
Group the windows into height bands $b$ (dyadic in $\delta$ or in the radius) and give band $b$ the weight
$w_b$; the exponent $p$ of \cref{sec:wp} is the family $w_b=r_b^{p-1}$. In the weak-signal regime the band
statistics $T_b=\sum_{\omega\in b}|D(\omega)|$ have limiting mean shifts $A_b=\sum_{\omega\in b}\sigma_\omega e(\eta_\omega/\sigma_\omega)\ge0$
and null covariance matrix $V=(V_{bb'})$, and $S(w)=\sum_bw_bA_b/(w^\top Vw)^{1/2}$.

\begin{proposition}[Weights and exponent]\label[proposition]{prop:pstar}
(a) Over $w\ge0$, $S(w)$ is maximized by $w^*\propto V^{-1}A$ when this vector is nonnegative, with
$S(w^*)=(A^\top V^{-1}A)^{1/2}$; for uncorrelated bands $w^*_b\propto A_b/V_{bb}$.
(b) If the bands are uncorrelated and $A_b=a\,r_b^{\gamma_A}$, $V_{bb}=v\,r_b^{\gamma_V}$, the exponent
\[p^*=1+\gamma_A-\gamma_V\]
attains $S(w^*)$ within the family $w_b=r_b^{p-1}$.
(c) For TEMPLE, let $w^{\rm ref}$ be admissible weights of \cref{thm:uniform} and $w^\varepsilon=(1-\varepsilon)w^*+\varepsilon w^{\rm ref}$,
both normalized to sum one. Then $w^\varepsilon$ keeps the upper gauge of \cref{thm:uniform}, its lower gauge is at
least $\varepsilon$ times that of $w^{\rm ref}$, and
$S(w^\varepsilon)\ge(1-\varepsilon)S(w^*)\big/\bigl(1-\varepsilon+\varepsilon\,\mathrm{sd}(w^{\rm ref})/\mathrm{sd}(w^*)\bigr)$, with
$\mathrm{sd}(w)=(w^\top Vw)^{1/2}$.
\end{proposition}
So the exponent is a regression: on the pilots, fit $\log A_b$ and $\log V_{bb}$ against $\log r_b$ and read
$p^*$ off the slopes, or use $w^*$ directly. Part (c) says that optimizing power costs at most a factor
$\varepsilon$ in the guarantee. The pooling power $\beta$ of \cref{thm:pooled} enters the same way, through the
ratio $\int\varphi^\beta d\xi/(\int\varphi^{2\beta}d\mu)^{1/2}$ per window in the Poisson model, a one-dimensional
maximization per window profile; we do not pursue it.

\subsection{Choosing from pilots}\label{sec:select}
The plug-in rule estimates $\Delta_1$ (the mean difference of a fully shifted group), the fiducial and
shifted covariances, and from them the limit of \cref{thm:lap} for each member of a finite menu (instances,
exponents, weights, statistics), on pilot diagrams that are not used for testing; it chooses the member of
largest predicted power and tests with it on the evaluation data.

\begin{proposition}[Selection on pilots]\label[proposition]{prop:select}
(a) If the pilots are independent of the evaluation data, the permutation test with the selected member has
level at most $\alpha$ under exchangeability of the evaluation data, for every $N$.
(b) Let $\beta_j$ be the power of member $j$ and $\hat\beta_j$ its prediction, and suppose
$\Pr(\max_{j\le m}|\hat\beta_j-\beta_j|>\varepsilon)\le\eta$. Then the selected member has power at least
$\max_j\beta_j-2\varepsilon$ with probability at least $1-\eta$ over the pilots.
\end{proposition}
Part (b) moves the work to the accuracy of the predictions. With $n_s$ shifted pilots the plug-in
$\hat\Delta_1$ carries noise of order $n_s^{-1/2}$, and $\|\hat\Delta_1\|^2$ overestimates $\|\Delta_1\|^2$ by
$\mathrm{tr}\,\Sigma_s/n_s+\mathrm{tr}\,\Sigma_f/n_f$, so weak signals are predicted too strong. Cross-fitting removes
the bias of the quadratic part: with $\hat\Delta^{(1)},\hat\Delta^{(2)}$ from disjoint halves of the pilots,
$\hat\Delta^{(1)}_\omega\hat\Delta^{(2)}_\omega$ is unbiased for $\Delta_\omega^2$, and we shrink $\hat\Delta_1$ by the factor
that matches $\sum_\omega(w_\omega/\sigma_\omega)\hat\Delta^{(1)}_\omega\hat\Delta^{(2)}_\omega$, the weak-signal numerator of $S$. For
bounded coordinates, Hoeffding's inequality and a union bound over the menu give $\varepsilon$ of order
$(\log(m/\eta)/n_s)^{1/2}$ times the Lipschitz constant of the limit power in the estimated parameters; we
state this as a heuristic, since that Lipschitz constant grows with the number of coordinates.

\begin{proposition}[Aggregated test]\label[proposition]{prop:aggregate}
Let $p_1,\dots,p_m$ be the permutation $p$-values of $m$ members computed with the same permutations, and
reject when $\min_jp_j\le\hat c$, with $\hat c$ the largest value at which the permutation distribution of
$\min_jp_j$ puts mass at most $\alpha$ below. The test has level at most $\alpha$, $\hat c\ge\alpha/m$, and its power is
at least $\max_j\Pr(p_j\le\alpha/m)$; in the limit of \cref{cor:snr}, at least $\max_j\Phi(S_j-z_{1-\alpha/m})$.
\end{proposition}
The aggregated test needs no pilots and pays $z_{1-\alpha/m}-z_{1-\alpha}\approx\sqrt{2\log m}$ in $S$ for a menu of
size $m$, the price of adaptivity of~\cite{Fromont2013,Schrab2023}; the plug-in rule pays the accuracy of the
pilots instead. For classification the same quantities reappear: the coefficients of a linear classifier
on the windows define a synthesized potential (\cref{rem:classifier}), and $\sum_\omega w_\omega\eta_\omega^2/\sigma_\omega$
is, up to normalization, the population margin of the $\ell_1$-optimal one.

\paragraph*{Checks.} \texttt{code/predict\_power.py} computes the limit of \cref{thm:lap} by exact simulation
through low-rank factors of the pilot covariances, and $S$ of \cref{cor:snr} in closed form. We simulated Poisson
diagrams on $64$ cells with three embeddings (the cells, coarse cells of $8$, and the $63$ cumulative counts, the
one-dimensional analogue of half-planes), a coherent change ($+4\%$ on half the cells) and an alternating one
($\pm12\%$ on blocks of $4$ cells), prevalence $1$ and $\frac12$, $20$ diagrams per group and $300$ replicates of each
permutation test. With the true parameters the Gaussian limit predicts the power of the three tests to within
$0.03$ in most of the $36$ cases and $0.07$ at worst, and (c), (d) of \cref{prop:matched} appear as predicted: on the
coherent change coarse cells beat the cells, $0.74$ to $0.33$ in the $\ell_1$ test, on the alternating change the cells
beat coarse cells, $1.00$ to $0.06$. From $200$ fiducial and $20$ shifted pilots the uncorrected plug-in overstates
weak signals ($0.88$ predicted for a true $0.33$); the cross-fitted one is exact there ($0.33$) and within $0.07$ for
the $\ell_1$ and quadratic tests on the cells, but still overstates coarse cells ($0.85$ for $0.74$) and the cumulative
counts ($0.51$ for $0.26$), and its global shrinkage understates the band where one coordinate carries the
signal ($0.27$ for $0.87$). Its choice is nevertheless right: for each test, change and prevalence it picks the
embedding of largest true power, in all $12$ cases. The closed form $S$, with the cross-fitted plug-in, is within $0.08$ for the cells and
overstates the cumulative counts, whose few effective dimensions make $\tau_{\ell_1}(G)$ far from normal.
On the real contrasts of \cref{sec:exp} the pilots, $20$ shifted boxes or clouds per contrast and fiducial ones, are
disjoint from the evaluation draws, and the prediction is set against the observed power of every embedding, test
and prevalence for which both exist ($168$ cases; numbers in the released results, \texttt{predicted\_power\_<c>.txt}).
Over all of them the predicted power ranks the cases with Spearman correlation $0.83$. On the halo contrasts the
ranking is close ($0.92$ for $\fnl$, $0.95$ for $\Omega_m$, $0.83$ for $\sigma_8$, where nearly every test has power
one), the level is right or slightly low, and for every test and prevalence the embedding with the largest predicted
power is within $0.05$ of the best observed ($18$ of $18$). On the orbit contrasts the level is far off: the Gaussian
limit understates the power against $\rho=4.1$ and $4.3$ ($0.25$ and $0.47$ predicted on average, $0.62$ and $0.68$
observed) and overstates it against $3.5$ ($0.28$ against $0.14$); the ranking is weaker ($0.58$, $0.79$, $0.66$), and
the choice is within $0.05$ of the best in $15$ of $18$ cases. On the halos the pilots choose the embedding and the test;
on the orbits they rank, but their power levels should not be taken at face value.

\section{Experiments}\label{sec:exp}

We test the detection theory and evaluate truncations of $\Psi_w$, to which \cref{thm:uniform,thm:measures} do
not apply, on two families of diagrams and on slice stacks of point clouds (protocol and
tables in \cref{app:exp}; code and results at
\url{https://anonymous.4open.science/r/temple-artifact-E1D6/}). \emph{Halo diagrams}: the six
persistence diagrams (degrees $0$ to $2$, two mass thresholds) of simulated Quijote halo catalogs at
a fiducial cosmology and at shifted $\fnl$, $\Omega_m$ and $\sigma_8$ (matter density, fluctuation amplitude), with $2\times10^3$ to
$6.4\times10^4$ points. \emph{Orbit diagrams}: the Orbit5k generator~\cite{Adams2017}, $\rho=4.0$
against $4.1$, $4.3$ and $3.5$. A halo box gives six diagrams and an orbit cloud two (degrees $0$ and
$1$); each is embedded with its own configuration and the vectors are concatenated. The configurations
are truncations of $\Psi_w$ and others, with $K\le99$ landmarks per diagram,
fitted on held-out pilot diagrams of other simulations, drawn for the second group from its own mixture:
no group labels are used to fit the windows or choose the weights, and the mixture pilots carry the shift
through their geometry. Two groups of $20$ are compared in two ways. The
\emph{band} rejects when the largest standardized coordinate difference,
$\max_k|\bar\Phi_k^{(2)}-\bar\Phi_k^{(1)}|/s_k$, $s_k$ the pooled standard deviation (labels ignored)
times $\sqrt{1/n_1+1/n_2}$, exceeds its critical value; the coordinates its step-down
version rejects are the reported windows (with each group's own variance for the real contrasts). The \emph{quadratic test}~\cite{PaperIII} uses
$10\,\|\bar\Phi^{(2)}-\bar\Phi^{(1)}\|^2$ and reports no window; at
\emph{prevalence} $\frac12$ each diagram of the second group is shifted with probability $\frac12$.
Permuting the group labels of the boxes, which moves a box's six diagrams together, calibrates both tests,
with finite-sample validity under exchangeability of the evaluation diagrams, conditional on the independent
pilot sample (null rates $\NpermNullMin$ to $\NpermNullMax$).

\paragraph*{Coverage on the halo diagrams.} At a resolution (\cref{sec:measured}),
\cref{thm:two} shows why the default misses the bulk: the relative depth is $\NkapPalMin$ to $\NkapPalMax$ for the
default, against $\NkapLadMin$ to $\NkapLadMax$ for the ladder with $s=1.5$, with estimated coherence at least
$\NthetaMin$ where resolved.

\begin{table}[t]
\centering\scriptsize\setlength{\tabcolsep}{3pt}
\begin{tabular}{lcccccc}
\toprule
 & \multicolumn{3}{c}{halos} & \multicolumn{3}{c}{orbits, $4.0$ against} \\
\cmidrule(lr){2-4}\cmidrule(lr){5-7}
configuration & $\fnl$ & $\Omega_m$ & $\sigma_8$ & $4.1$ & $4.3$ & $3.5$ \\
\midrule
default (PALACE) & 0.17/0.48 & 0.14/0.17 & 0.66/0.98 & 0.16/0.09 & 0.21/0.14 & 0.05/0.05 \\
default, no cap & 0.35/0.80 & 0.30/0.86 & 0.76/1.00 & 0.14/0.13 & 0.19/0.16 & 0.04/0.07 \\
ladder & 0.35/0.63 & 0.28/0.48 & 0.87/1.00 & 0.16/0.27 & 0.14/0.46 & 0.09/0.05 \\
pruned ladder & 0.37/0.66 & 0.28/0.43 & 0.87/0.99 & 0.31/0.42 & 0.36/0.25 & 0.11/0.07 \\
pyramid, occupied & 0.31/0.71 & 0.23/0.63 & 0.89/0.99 & 0.21/0.41 & 0.28/0.37 & 0.05/0.05 \\
pyramid, full & 0.46/0.65 & 0.30/0.56 & 0.86/1.00 & 0.51/0.58 & 0.46/0.53 & 0.32/0.09 \\
\midrule
histograms & 0.61/0.81 & 0.62/0.82 & 0.98/1.00 & 0.40/0.29 & 0.30/0.35 & 0.04/0.05 \\
pers.\ image, log & 0.63/0.76 & 0.56/0.91 & 0.96/1.00 & 0.30/0.23 & 0.39/0.29 & 0.05/0.09 \\
ATOL & 0.26/0.73 & 0.23/0.78 & 0.87/1.00 & 0.17/0.17 & 0.12/0.23 & 0.05/0.05 \\
dyadic cells & 0.25/0.63 & 0.17/0.51 & 0.78/0.98 & 0.10/0.16 & 0.09/0.39 & 0.06/0.06 \\
landscapes & 0.18/0.22 & 0.05/0.08 & 0.51/0.63 & 0.39/0.66 & 0.66/0.66 & 0.46/0.71 \\
\midrule
TEMPLE, $\ell_1$ test & 0.77 & 0.77 & 0.99 & 0.35 & 0.35 & 0.04 \\
sliced $W_1$ test & 0.82 & 0.81 & 1.00 & 0.70 & 0.65 & 0.07 \\
\bottomrule
\end{tabular}

\caption{Power at prevalence $\frac12$, permutation-calibrated band/quadratic test, $20$ diagrams per
group, the same draws for every row, $K\le99$ landmarks per diagram ($100$ coordinates for images and landscapes), mixture pilots (for the second group, a
sample of its own mixture). Default: fitted on reference pilots; ladder:
$s=1$; full pyramid: every window of \cref{def:pyramid} that a pilot point meets, occupied: those
holding about five pilot points per diagram; histograms: births and deaths in eight bins each; dyadic cells: those of~\cite[Lemma~4]{DivolLacombe2021quant}
holding most pilot points;
persistence image: $10\times10$ pixels, logarithmic persistence axis; TEMPLE, $\ell_1$ test: $1.1\times10^4$ to
$3.8\times10^4$ windows, no budget; sliced $W_1$: permutation test on the two mean measures, no pilots. Null rates and prevalence $1$: \cref{app:exp}.}\label{tab:perm}
\end{table}

\paragraph*{Detection.} The placements of TEMPLE have more power than the PALACE placement on the
halo diagrams and, with the quadratic test, on the first two orbit contrasts, also when the default sees the pilots of both
groups (\cref{tab:perm,tab:permmix}; paired intervals in \cref{sec:power}). On the halo diagrams histograms and the
log-scaled persistence image detect better than these truncations: the difference there is a smooth
redistribution in the bulk, which marginal summaries capture with little noise. A sliced Wasserstein permutation test between mean measures reads no window and is the
strongest detector, or within Monte Carlo error of it, on four of the six contrasts; a permutation test on $\OT$,
the distance the theory compares, does nearly as well (\cref{tab:permmix}). So does $\Psi_w$ on the
halo contrasts: the permutation test of the radius-weighted $\ell_1$ distance between group means, over
windows holding about five pilot points per box, reaches $\NmixLwLC$, $\NmixLwOm$ and
$\NmixLwsG$, against $\NmixPyroLCQuad$ for the best truncation on $\fnl$ (\cref{sec:power}); on the orbits, whose
differences are persistent, it is weaker and landscapes lead on $4.3$ and $3.5$.

\paragraph*{The three windows as tests.} \Cref{tab:instances} runs the same $\ell_1$ permutation test on the three
instances of \cref{sec:windowed}, on the common draws: TEMPLE (local hats, \cref{sec:uniform}), the Whitney disks
(\cref{sec:disks}), computed as an importance-sampled truncation with centers drawn from the pooled pilot points
(no labels) and the weights $1/(K\delta(p)^2q(p))$, and the sliced Wasserstein distance (global half-planes,
\cref{sec:sw}). On the halo contrasts the three agree within Monte Carlo error. On the orbits the disks gain
about $0.2$ over TEMPLE and still trail the half-planes by $0.1$ to $0.17$; neither more centers, nor centers
stratified by height, nor larger disks close the gap, so it is not a matter of truncation or coverage. The
orbit differences are a coherent shift of persistent structure, which half-planes add up and local windows
split; the halo differences change sign along the birth axis (\cref{sec:local}), where local windows lose
nothing. \Cref{sec:matched} makes this precise. Null rates stay within $[0.015,0.085]$.

\begin{table}[t]
\centering\footnotesize\setlength{\tabcolsep}{3pt}
\resizebox{\linewidth}{!}{\begin{tabular}{lcccccc}
\toprule
 & $\fnl$ & $\Omega_m$ & $\sigma_8$ & 4.1 & 4.3 & 3.5 \\
\midrule
TEMPLE, $\ell_1$ & 0.77 (0.055) & 0.77 (0.025) & 0.99 (0.085) & 0.35 (0.060) & 0.35 (0.045) & 0.04 (0.070) \\
disks, $20$k centers & 0.79 (0.025) & 0.80 (0.055) & 1.00 (0.065) & 0.53 (0.060) & 0.55 (0.060) & 0.07 (0.055) \\
disks, $80$k centers & 0.81 (0.015) & 0.80 (0.050) & 1.00 (0.060) & 0.54 (0.055) & 0.54 (0.060) & 0.07 (0.055) \\
disks, stratified & --- & 0.80 (0.055) & 1.00 (0.060) & 0.53 (0.055) & 0.54 (0.065) & 0.07 (0.055) \\
disks, radius $1.2\delta$ & 0.81 (0.025) & 0.82 (0.050) & 1.00 (0.065) & 0.54 (0.055) & 0.58 (0.075) & 0.06 (0.045) \\
\midrule
sliced Wasserstein & 0.82 (0.040) & 0.81 (0.055) & 1.00 (0.080) & 0.70 (0.060) & 0.65 (0.065) & 0.07 (0.055) \\
$\OT$ & 0.82 (0.025) & 0.79 (0.070) & 1.00 (0.065) & 0.66 (0.045) & 0.65 (0.065) & 0.07 (0.065) \\
\midrule
histograms, quadratic & 0.81 (0.030) & 0.82 (0.045) & 1.00 (0.060) & 0.29 (0.055) & 0.35 (0.070) & 0.05 (0.050) \\
\bottomrule
\end{tabular}
}

\medskip
\resizebox{\linewidth}{!}{\begin{tabular}{lcccccc}
\toprule
 & $\fnl$ & $\Omega_m$ & $\sigma_8$ & 4.1 & 4.3 & 3.5 \\
\midrule
disks $-$ sliced W. & $-0.03$ $[-0.09,+0.03]$ & $-0.01$ $[-0.06,+0.04]$ & $+0.00$ $[+0.00,+0.00]$ & $-0.17$ $[-0.24,-0.10]$ & $-0.10$ $[-0.16,-0.04]$ & $+0.00$ $[-0.03,+0.03]$ \\
disks $-$ TEMPLE & $+0.02$ $[-0.02,+0.06]$ & $+0.03$ $[-0.02,+0.08]$ & $+0.01$ $[+0.00,+0.03]$ & $+0.18$ $[+0.11,+0.26]$ & $+0.20$ $[+0.12,+0.28]$ & $+0.03$ $[+0.00,+0.07]$ \\
TEMPLE $-$ sliced W. & $-0.05$ $[-0.11,+0.00]$ & $-0.04$ $[-0.11,+0.03]$ & $-0.01$ $[-0.03,+0.00]$ & $-0.35$ $[-0.45,-0.26]$ & $-0.30$ $[-0.39,-0.22]$ & $-0.03$ $[-0.06,+0.00]$ \\
\bottomrule
\end{tabular}
}
\caption{The three instances of \cref{sec:windowed} as $\ell_1$ permutation tests on the common draws: power at
prevalence $\frac12$ with the null rate in parentheses ($200$ null draws), and below, paired differences at
prevalence $\frac12$ with $95\%$ bootstrap intervals over the draws. Disks: \cref{sec:disks}, truncated to
$2\cdot10^4$ or $8\cdot10^4$ importance-sampled centers per diagram type; one run (stratified, $\fnl$) ran out of
memory. Generated by \texttt{code/table\_instances.py} from \texttt{results/lsw}.}
\label{tab:instances}
\end{table}

\paragraph*{Localization.} What the windows add is where a difference is. We plant three
differences in degree-$1$ fiducial halo diagrams, $160$ per group (\cref{tab:locperm}): about twenty
extra points per diagram on a disk far from the diagonal (far disk) or inside the bulk (near disk),
and a $4\%$ rise of persistence in a low band of the bulk (bulk shift). Every configuration reports the far disk in most draws. The default stays at the null rate on the other two, and the pyramids, whose windows
at $K\approx99$ are coarse near the diagonal, reach at most $0.31$ and $0.04$; the ladder with $s=1.5$
reports both. The truncation with all radii reports the near disk and the bulk shift in every
draw, its finest windows within $0.5$ disk radii and $0.8$ heights; refining the Whitney layer alone
sharpens the near disk, from $1.07$ to $0.64$ disk radii at depth $2$, and misses the bulk below it (\cref{sec:local}). Some reported window misses the planted region in
$\NlocFalseMin$ to $\NlocFalseMax$ of the draws (nominal $0.05$). On the real contrasts, $500$ fiducial boxes
against $400$, the ladder with $s=1$ rejects most of its windows for $\fnl=+100$, in every degree and at
both mass thresholds: windows centered in the earliest third of births show an excess, later ones a
deficit; for the seed-matched boxes of $\fnl=-100$ every sign flips. A larger $\sigma_8$ gives the
same pattern (correlation $0.9$ over a $3\times3$ grid of birth and height), $\Omega_m$ a different one
(\cref{sec:local}): a sign pattern along the whole birth axis.

\begin{table}[t]
\centering\footnotesize\setlength{\tabcolsep}{2.5pt}
\begin{tabular}{lccccccc}
\toprule
 & & \multicolumn{2}{c}{far disk} & \multicolumn{2}{c}{near disk} & \multicolumn{2}{c}{bulk shift} \\
\cmidrule(lr){3-4}\cmidrule(lr){5-6}\cmidrule(lr){7-8}
configuration & $K$ & report & false & report & false & report & false \\
\midrule
default (PALACE) & $98$ & $0.83$ & $0.03$ & $0.05$ & $0.05$ & $0.05$ & $0.05$ \\
ladder, $s{=}1.5$ & $99$ & $1.00$ & $0.06$ & $0.87$ & $0.05$ & $0.95$ & $0.05$ \\
ladder, $s{=}1.5$ & $400$ & $0.99$ & $0.06$ & $1.00$ & $0.06$ & $1.00$ & $0.04$ \\
ladder, $s{=}1$ & $99$ & $1.00$ & $0.06$ & $1.00$ & $0.05$ & $0.33$ & $0.05$ \\
pruned ladder & $99$ & $0.97$ & $0.07$ & $0.96$ & $0.05$ & $0.23$ & $0.03$ \\
pyramid, occupied & $99$ & $1.00$ & $0.03$ & $0.31$ & $0.04$ & $0.04$ & $0.04$ \\
pyramid, full & $97$ & $1.00$ & $0.04$ & $0.21$ & $0.05$ & $0.03$ & $0.03$ \\
\midrule
TEMPLE, all radii & $10{,}967$ & $0.91$ & $0.04$ & $1.00$ & $0.04$ & $1.00$ & $0.06$ \\
\bottomrule
\end{tabular}

\caption{Localization in the degree-$1$ halo diagrams, permutation step-down band, placement
pilots without planted points, $160$ diagrams per group, $500$ draws. Disks: about $20$ extra points per diagram; bulk
shift: persistence in a low region raised by $4\%$. Report: share of draws with a
reported window; false: share of draws in which some reported window misses the planted region
(nominal $0.05$; Monte Carlo standard error about $0.01$ for a rate near $0.05$).}\label{tab:locperm}
\end{table}

\section{Discussion}\label{sec:disc}

\paragraph*{Guarantees and choice of placement.} The theorems of \cref{sec:uniform} say what a
faithful linear embedding needs: windows at every scale near every point, weighted by radius. A computed embedding is a truncation, and for it the
bounds say what suffices: depth wherever the difference lives, and coherence inside each window or a
resolution finer than the difference. On the halo diagrams that resolution is beyond our budgets, so
the bounds explain why the default misses the bulk. Where the
difference lies in the persistent points, every placement reaches it; where it
lies in the bulk, only windows that reach the diagonal see it. For detection alone, transport between the mean measures is the strongest test on four of the six contrasts,
matched on halos by histograms and TEMPLE's distance; the windows also report where populations differ, at familywise error near the nominal level.

\paragraph*{Why short-lived features.} Cosmological inference distinguishes statistical
ensembles, so features each dismissable as noise can carry information
collectively. On the halo diagrams they matter because they are numerous: per unit persistence the
shortest carry less of the difference than the rest (below the median half-persistence lie half the
points, $5\%$ of the persistence and $3$ to $4\%$ of the difference, \cref{sec:measured}), and short persistence need not imply a small physical scale: persistence is the difference between birth and death
scales, not the scale at which a feature occurs. In cosmology it is the statistical properties of the primordial density field, not the details of one
realization, that encode the physics. Marginal summaries of births and deaths can have more power for a single
contrast, but they discard the pairing of birth and death scales; localizing the responses to different
parameters in the birth--death plane may identify the populations of features most sensitive to each physical
mechanism and guide the construction of cosmological observables. The similarity between the responses to positive $\fnl$ and
increasing $\sigma_8$ is consistent with both enhancing the abundance of massive halos (by $2.4\%$ and
$7.1\%$ above the higher mass threshold; $\Omega_m$: $0.0\%$); a similar degeneracy was observed
in~\cite{BiagettiColeShiu2021}, where subsampling the catalogs to a common number density largely removed it. Subsampling separates changes in
the abundance of halos from changes in their spatial correlations, and it reduces the contribution of abundance
fluctuations to cosmic variance. Subsampling before
computing persistence is not the same as normalizing the persistence measures, since the density of tracers
changes births and deaths as well as their number. Here $\sigma_8$ moves the same windows as $\fnl=+100$ with the
same signs and $\Omega_m$ different ones (\cref{sec:local}); whether the windows separate $\fnl$ from $\sigma_8$
after subsampling, and so help break the degeneracy, is open.

\paragraph*{Limitations.} \Cref{thm:two} is an identity whose content is $\theta$, which depends on the
difference and the windows; $\theta$ and $\kappa$ can only be estimated at a chosen resolution. Evaluated on the data,
the estimated lower side of \cref{thm:pyramid} is a few percent of $\OT$ on the orbit diagrams of degree $0$,
and on the halo diagrams, with the conservative remainder, positive only from $K=6{,}400$ and small there, from the
persistent tail (\cref{sec:measured}). \Cref{thm:uniform,thm:measures} are not evaluated on the data; at
$n\approx2\times10^4$ points and $t\approx1$ their gauges differ by a factor of order $10^5$. Localization is validated on planted
differences only, with no external localizing baseline, and a mean measure is blind to differences in fluctuations. We test one truncation of $\Psi_w$, windows holding about five pilot points per box, weighted around the
pilots' median scale; on the orbits this choice is weak. Data-driven
placements depend on their pilots; the band's standardization and the heuristic for $\beta$ were
revised after a first evaluation, and the final procedure was not rerun on fresh draws
(\cref{sec:power,sec:choosep}). A rejected window indicates a difference somewhere within it, not throughout
it, and the union of reported windows is not a confidence region for the support of the difference.

\paragraph*{AI statement.}
During this work the authors used Claude (Anthropic) to generate parts of the code and run the
experiments, which the authors verified, and to draft and edit the text and check citations. The authors
reviewed and verified all content, including every proof, and take full responsibility for the article.

\bibliography{refs,refs_windowed,refs_disks,refs_detection}

\appendix
\section*{About the appendices}
\addcontentsline{toc}{section}{About the appendices}

The appendices are in three parts. \emph{Proofs}
(\cref{app:windowed,app:uniform,app:sw,app:disks,app:theory,app:place,app:detection}) gives the proofs of the
results of \cref{sec:windowed,sec:uniform,sec:sw,sec:disks,sec:theory,sec:place,sec:detection}, in the order of the
main text. \emph{Extensions} (\cref{sec:wp,sec:cuts,sec:slices}) adds results beyond the main line: other
exponents, with their proofs and the choice of the exponent from pilot data; cuts by level; and slice stacks of
multiparameter modules. \emph{Experiments} (\cref{app:exp,app:tables}) gives the data, configurations and
protocols of \cref{sec:exp} and further tables.

A shorter version of this paper was submitted to the Symposium on Computational Geometry (SoCG 2027). Every
proof and experimental detail of that version is here; \cref{tab:socg} gives the numbers of its results in this
version.

\begin{table}[h]
\centering\small\setlength{\tabcolsep}{5pt}
\begin{tabular}{ll@{\hspace{2em}}ll@{\hspace{2em}}ll}
\toprule
SoCG & here & SoCG & here & SoCG & here\\
\midrule
Definition~1 & Definition~3.1 & Corollary~11 & Corollary~6.5 & Theorem~21 & Theorem~7.8 \\
Lemma~2 & Lemma~3.2 & Proposition~12 & Proposition~6.6 & Theorem~22 & Theorem~7.9 \\
Lemma~3 & Lemma~3.3 & Proposition~13 & Proposition~6.7 & Remark~23 & Remark~E.1 \\
Theorem~4 & Theorem~3.4 & Definition~14 & Definition~7.1 & Lemma~24 & Lemma~F.1 \\
Proposition~5 & Proposition~3.5 & Lemma~15 & Lemma~7.2 & Lemma~25 & Lemma~F.2 \\
Theorem~6 & Theorem~3.6 & Definition~16 & Definition~7.3 & Proposition~26 & Proposition~F.3 \\
Proposition~7 & Proposition~6.1 & Theorem~17 & Theorem~7.4 & Theorem~27 & Theorem~F.4 \\
Proposition~8 & Proposition~6.2 & Proposition~18 & Proposition~7.5 & Proposition~28 & Proposition~H.1 \\
Definition~9 & Definition~6.3 & Definition~19 & Definition~7.6 &  &  \\
Proposition~10 & Proposition~6.4 & Proposition~20 & Proposition~7.7 &  &  \\
\bottomrule

\end{tabular}
\caption{Numbered results of the version submitted to SoCG 2027 and of this version.}
\label{tab:socg}
\end{table}

\apppart{Proofs}
\proofsfor{sec:windowed}{windowed linear embeddings}\label{app:windowed}

\begin{proof}[Proof of \cref{lem:duality}]
For $F\in L_1(\nu)$, $|\int aF\,d\nu|\le\|a\|_\infty\|F\|_1$, with equality for $a=\operatorname{sgn}F$; this holds in any
measure space. The function $(\omega,x)\mapsto a(\omega)\psi(\omega,x)$ is $\nu\otimes|\xi|$-integrable, since
$\int\!\!\int|\psi|\,d\nu\,d|\xi|\le c\nxi$ by Tonelli; Tonelli and Fubini apply because $\nu$ is $\sigma$-finite by
assumption and $|\xi|$ is a Radon measure on the $\sigma$-compact space $T$. So
$\int a\,\Psi\xi\,d\nu=\int\!\!\int a\psi\,d\xi\,d\nu=\int g_a\,d\xi$, and the two displays give the claim.
\end{proof}

\begin{proof}[Proof of \cref{prop:winupper}]
\emph{Sufficiency.} For $\|a\|_\infty\le1$ and $x,y\in\overline T$,
$|g_a(x)-g_a(y)|\le\int|\psi(\omega,x)-\psi(\omega,y)|\,d\nu\le C^*\|x-y\|_\infty$, and $g_a=0$ on $\diag$. So $g_a/C^*$
satisfies the hypothesis of (F1), and $\int g_a\,d(\mu-\mu')\le C^*\OT(\mu,\mu')$; take the maximum over $a$
(\cref{lem:duality}).

\emph{Necessity.} Suppose $\|\Psi\mu-\Psi\mu'\|\le C\OT(\mu,\mu')$ for all diagrams with one point. For $x,y\in T$,
$\|\psi(\cdot,x)-\psi(\cdot,y)\|=\|\Psi\delta_x-\Psi\delta_y\|\le C\OT(\delta_x,\delta_y)\le C\|x-y\|_\infty$. For
$x\in T$ and $z\in\diag$, $\|\psi(\cdot,x)-\psi(\cdot,z)\|=\|\Psi\delta_x-\Psi0\|\le C\OT(\delta_x,0)=C\delta(x)\le
C\|x-z\|_\infty$, since $\delta(x)$ is the distance from $x$ to $\diag$. For $x,y\in\diag$ both sides vanish. So
$C\ge C^*$.

\emph{Diagrams.} An optimal plan for $W_p(A,B)$ pairs at most $|A|+|B|\le2n$ points with points or with the
diagonal, and by H\"older the sum of the at most $2n$ costs is at most $(2n)^{1-1/p}$ times their $\ell_p$ norm; so
$\OT(A,B)=W_1(A,B)\le(2n)^{1-1/p}W_p(A,B)$, also for $p=\infty$ with $W_\infty=\dB$.
\end{proof}

\begin{proof}[Proof of \cref{thm:synthesis}]
(a) Let $f$ and $a=a(f)$ be as in the hypothesis. Then $g_a=\kappa g_{a/\kappa}$ with $g_{a/\kappa}\in\mathcal F_\psi$
(if $\kappa=0$, then $g_a=0$), so by \cref{lem:duality}
\[\OT(\mu,\mu')-\eps'\le\int f\,d\xi=\int g_a\,d\xi+\int(f-g_a)\,d\xi\le\kappa\|\Psi\xi\|+\int\rho\,d|\xi|.\]
(b) For a pair in $\mathcal P$ with $\OT(\mu,\mu')=s>0$, (a) with $A(s)$, $\kappa(s)$, $\rho_s$ and any $\eps'>0$ gives
$s\le\kappa(s)\|\Psi\xi\|+s/2+\eps'$; let $\eps'\to0$. So $\|\Psi\xi\|\ge s/(2\kappa(s))\ge\rho_-(s)$. The function
$\rho_-$ is nondecreasing on $(0,\infty)$ as an infimum over shrinking sets; set $\rho_-(0)=0$, which covers the
pairs with $\OT=0$.
\end{proof}

\begin{proof}[Proof of \cref{rem:converse}]
If every such $f$ agrees on $V$ with some $g_a$, $\|a\|_\infty\le\kappa$, then
$\int f\,d\xi=\int g_a\,d\xi\le\kappa\|\Psi\xi\|$ for $\xi\in V$ by \cref{lem:duality}; take the supremum over $f$.
Conversely, if $\|\xi\|_{\mathrm{OT}}\le\kappa\|\Psi\xi\|$ on $V$, the linear functional $\ell(\Psi\xi)=\int f\,d\xi$ is well
defined on $\Psi V$ (if $\Psi\xi=0$ then $\|\xi\|_{\mathrm{OT}}=0$, so $\int f\,d\xi=0$) and has norm at most $\kappa$. Extend it to
$L_1(\nu)$ with the same norm (Hahn--Banach) and represent it by $a\in L_\infty(\nu)$, $\|a\|_\infty\le\kappa$, which is
possible because $\nu$ is $\sigma$-finite. Then $\int f\,d\xi=\int a\,\Psi\xi\,d\nu=\int g_a\,d\xi$ for $\xi\in V$.
\end{proof}

\begin{proof}[Proof of \cref{cor:readout}]
Restricting $\nu_j$ to $\Omega'_j$ can only decrease $\|\psi(\cdot,x)-\psi(\cdot,y)\|_{L_1(\nu_j)}$, so the best upper
constant of $\Psi'_j$ is at most $C^*_j$ (\cref{prop:winupper}); summing over $j$ gives the first claim. For the
second, $|(s_k-s_l)(A)-(s_k-s_l)(A')|\le\sum_j\|a_{kj}-a_{lj}\|_\infty\|\Psi'_j(A_j)-\Psi'_j(A'_j)\|_1\le
\max_j\|a_{kj}-a_{lj}\|_\infty\sum_jC^*_j\OT(A_j,A'_j)$, which is less than $(s_k-s_l)(A)$ for every $l\ne k$ under
the hypothesis, so $s_k(A')>s_l(A')$.
\end{proof}

\begin{proof}[Proof of \cref{prop:rademacher}]
For fixed signs, $\sup_{\|a\|_\infty\le L}\int a\,\bigl(\sum_i\sigma_i\Psi(A^i)\bigr)d\nu=L\|\sum_i\sigma_i\Psi(A^i)\|_{L_1(\nu)}$,
attained at $a=L\operatorname{sgn}\sum_i\sigma_i\Psi(A^i)$ (\cref{lem:duality}, applied to the signed measure
$\sum_i\sigma_iA^i$); averaging over $\sigma$ gives the identity. By Tonelli, $\E_\sigma\|\sum_i\sigma_i\Psi(A^i)\|_1=
\int\E_\sigma|\sum_i\sigma_i\Psi_\omega(A^i)|\,d\nu(\omega)$, and Khintchine's inequality with the optimal
constants~\cite{Szarek1976} gives $2^{-1/2}(\sum_ix_i^2)^{1/2}\le\E|\sum_i\sigma_ix_i|\le(\sum_ix_i^2)^{1/2}$ for real $x_i$,
the upper one by Jensen. For i.i.d.\ $A^i$, Jensen again gives $\E(\sum_i\Psi_\omega(A^i)^2)^{1/2}\le(N\E\Psi_\omega(A)^2)^{1/2}$.
\end{proof}

\begin{proof}[Proof of \cref{cor:margin}]
The class of readouts is $\mathcal F_L+\{b:|b|\le B\}$, whose empirical Rademacher complexity is at most
$\hat{\mathfrak R}_N(\mathcal F_L)+B/\sqrt N$ ($\E_\sigma|\sum_i\sigma_i|\le\sqrt N$). The bound is the empirical margin
bound~\cite[Thm.~5.8]{Mohri2018}, \cite{BartlettMendelson2002}, with this complexity.
\end{proof}

\proofsfor{sec:uniform}{the coarse and uniform embedding}\label{app:uniform}

We use the triangulations, nodal functions and truncated interpolants of \cref{app:pyramid}.

\begin{proof}[Proof of \cref{lem:local}]
Take $h_0=2^{a+1}$ and $r_j=h_02^j$ as in \cref{app:pyramid}, and stop at the level $J'=b-a-1\ge0$, with
$r_{J'}=2^b$, instead of at the height of the support:
\[f=\sum_{j=0}^{J'-1}D_j+\tilde I_{J'}f+R,\qquad D_j=\tilde I_jf-\tilde I_{j+1}f,\qquad R=f-\tilde I_0f.\]
For $j<J'$ the coefficients are those of the proof of \cref{thm:pyramid}: at most $3$ on the lattice
hats of level $j$ and $18$ on its center hats, which are lattice hats of level $j-1$, so at most $21$ on
each hat. By \cref{lem:nodal}(a) the top term $\tilde I_{J'}f=\sum_qf(q)N_q$, over the kept nodes, has
coefficients $f(p)/2^b$, at most $A/2^b\le1$, on lattice hats of radius $2^b$, and
$(2f(c)-\sum_{p\sim c}f(p))/2^b$, at most $6$, on center hats of radius $2^{b-1}$, which receive at most
$3+6$ in total. Only kept nodes carry coefficients, so every hat used is capped and lies in
$\cH_a,\dots,\cH_b$ (hats centered at negative birth vanish on $T$). By \cref{lem:trunc}(a),
$|R|\le\min\{2\delta,\tfrac32h_0\}\le2\min\{\delta,2^{a+1}\}$. Integrate against $\xi$; the interchange of sum
and integral is justified by $\sum_i\sum_{\varphi\in\cH_i}\varphi\le4(b-a+1)\delta$ on the levels used.
\end{proof}

\begin{proof}[Proof of \cref{lem:amplitude}]
Let $S$ be the set of points of $\mu$ and $\nu$, and for $A>0$ let $\mathrm{OT}^{(A)}$ be the transport cost in
which mass moves between points of $S$ at cost $\|x-y\|_\infty$ and to or from the diagonal at cost
$\min\{\delta(x),A\}$, that is, a unit may also be created or deleted anywhere at cost $A$. This is an
uncapacitated transshipment problem on a finite network with integer supplies, so it has an integral
optimal flow. If that flow creates or deletes a unit at cost $A<\delta$, its cost is at least $A$;
otherwise it is a plan for $\OT$, of cost at least $t$. So $\mathrm{OT}^{(A)}\ge\min\{t,A\}$, and
$\mathrm{OT}^{(t)}=t$. Arcs between all pairs of points of $S$ do not change the cost, since
$\|\cdot\|_\infty$ and $\min\{\delta,A\}$ are $1$-Lipschitz, so by linear programming duality
$t=\max\sum_{x\in S}f(x)\,\xi(\{x\})$ over $f\colon S\to\R$ with $|f(x)-f(y)|\le\|x-y\|_\infty$ and
$|f(x)|\le\min\{\delta(x),t\}$. Extend an optimal $f$ by $\tilde f(z)=\min_{s\in S\cup\diag}\{f(s)+\|z-s\|_\infty\}$,
with $f=0$ on $\diag$. It is $1$-Lipschitz; it agrees with $f$ on $S$, since $|f(s)|\le\delta(s)$, the
distance from $s$ to $\diag$; and it vanishes on $\diag$, since $f(s)+\|z-s\|_\infty\ge-\delta(s)+\delta(s)$ there.
Clamping to $[-t,t]$ keeps the three properties.
\end{proof}
With masses in $m\mathbb Z$ the same argument gives $|f|\le t/m$. For measures with arbitrarily small atoms
the lemma fails: $m(\delta_y-\delta_x)$ with $\|x-y\|_\infty=\eps$ has $\OT=m\eps$ and needs $f(y)-f(x)=\eps$.

\begin{proof}[Proof of \cref{thm:uniform}]
Let $\xi=B-A$ and $t=\OT(A,B)=W_1(A,B)>0$. Upper bound: each level contributes at most $4t$, as in the
proof of \cref{thm:pyramid}, so $\sum_iw_iL_i\le4t$, and $W_1\le(2n)^{1-1/p}W_p$ on $\mathcal D_n$
(\cref{prop:exponents}(a)). Lower bound: take $f$ from \cref{lem:amplitude}, $b=\lceil\log_2t\rceil$ and
$a=\lfloor\log_2(t/(16n))\rfloor$, so that $2^b\ge t\ge|f|$ and
$2\int\min\{\delta,2^{a+1}\}\,d|\xi|\le2^{a+2}|\xi|(T)\le2^{a+3}n\le t/2$. \Cref{lem:local} gives
$t\le21\sum_{i=a}^bL_i+t/2$, so $\sum_iw_iL_i\ge\frac t{42}\min_{a\le i\le b}w_i$, and the window $a\le i\le b$ lies in
$t/(32n)<2^i\le2t$. Since $\rho_-$ is nondecreasing and $W_p\le W_1$, $\rho_-(W_p)\le\rho_-(W_1)$. For
$w_i=c/(1+i^2)$ every $i$ in the window has $|i|\le|\log_2t|+\log_2(32n)+1$, and the resulting bound is
nondecreasing in $t$ because $\log_2(32n)+1\ge6$; it tends to $\infty$ with $t$ and is positive for $t>0$.
\end{proof}

\begin{proof}[Proof of \cref{prop:forced}(b) and (c)]
(a) is proved in \cref{app:wp}. (b) Near a diagram of $n$ distinct points of $T$, $\mathcal D_n$ is homeomorphic
to an open subset of $\R^{2n}$ under $W_p$, and by invariance of domain no continuous map from it to
$\R^K$ with $K<2n$ is injective. (c) For affine $\varphi$ on the convex set $U$,
$\varphi(x+e)+\varphi(x-e)-2\varphi(x)=0$, while $W_1(\{x,x\},\{x+e,x-e\})>0$.
\end{proof}

\begin{proof}[Proof of \cref{thm:measures}]
By (F1) take $f$ with $\int f\,d\xi\ge(1-\eps)\OT$; $|f|\le\delta\le H$ on the support, and clamping $f$ to
$[-H,H]$ changes nothing there. Apply \cref{lem:local} with $2^b\ge H$, $2^b<2H$, and $2^{a+3}M\le t/2$,
$|\xi|(T)\le2M$, and let $\eps\to0$. The upper bound is that of \cref{thm:uniform}. For $p>1$, an
$\OT$-optimal plan exists~\cite{DivolLacombe2021} and can be chosen so that no unit moves further than
$\delta(x)+\delta(y)\le2H$, since such a unit can be routed through the diagonal at no greater cost, so $\OTp^p\le(2H)^{p-1}\OT$; and $\OT\le(2M)^{1-1/p}\OTp$ by \cref{prop:exponents}(b).
\end{proof}

\begin{proof}[Proof of \cref{prop:refine}]
\emph{Coverage and multiplicity.} For $x\in T$ let $r=2^i$ with $\delta(x)/r\in[2^{J+1},2^{J+2})$ and $p$ a
nearest point of $r\mathbb Z^2$, $\|x-p\|_\infty\le r/2$. Then $\delta(p)/r\in[2^{J+1}-\tfrac12,2^{J+2}+\tfrac12)\subset[2^J,2^{J+3})$,
so the hat at $p$ lies in $\mathcal W_J$ and is at least $r/2\ge2^{-J-3}\delta(x)$ at $x$. A hat of $\mathcal W_J$ that
contains $x$ has $\delta(x)/r\in(2^J-1,2^{J+3}+1)$: at most five levels, four hats each, each at most
$r<2^{1-J}\delta(x)$. So $2^{-J-3}\delta\le\sum_{\mathcal W_J}\varphi\le40\cdot2^{-J}\delta$.
\emph{Deficit.} Let $h=d\xi/d|\xi|\in\{\pm1\}$. For a hat $\varphi$ and $s=\pm1$,
$\int\varphi\,d|\xi|-|\int\varphi h\,d|\xi||\le\int\varphi|h-s|\,d|\xi|$, and $|h-\mathrm{sign}\,c|\le2|h-c|$ for real
$c$. Given $\eta>0$ take $g\in C_c(T)$ with $\int\delta|h-g|\,d|\xi|<\eta$; it is uniformly continuous on $T$,
with modulus $\omega$. For a hat whose window meets $T$ pick $x_\varphi\in T$ in it and take $c=g(x_\varphi)$, so
that $|g(x)-g(x_\varphi)|\le\omega(2r)$ on the window. Then
\[\sum_{\mathcal W_J}\Bigl(\int\varphi\,d|\xi|-\Bigl|\int\varphi\,d\xi\Bigr|\Bigr)\le80\cdot2^{-J}\Bigl(\eta+\int\delta\,\omega(2^{2-J}\delta)\,d|\xi|\Bigr),\]
the denominator of $\theta_J$ is at least $2^{-J-3}\nxi$, and the last integral tends to $0$ by dominated
convergence. So $\limsup_J(1-\theta_J)\le640\,\eta/\nxi$ for every $\eta>0$.
\end{proof}

\proofsfor{sec:sw}{the sliced Wasserstein distance}\label{app:sw}

Write $u=(-1,1)/\sqrt2$ and $w=(1,1)/\sqrt2$. For $p=(b,d)$ with $m=(b+d)/2$, $p-\pi_\Delta p=(-\delta,\delta)=\sqrt2\,\delta(p)\,u$.
For a vector $v$, $\frac1{2\pi}\int_{S^1}|\langle v,\theta\rangle|\,d\theta=\frac2\pi|v|$, the mean of $|\cos|$ times the Euclidean
norm.

\begin{proof}[Proof of \cref{prop:swl1}]
(a) For finite counting measures $\alpha,\beta$ on $\R$ of equal mass, $W(\alpha,\beta)=\int_\R|F_\alpha(x)-F_\beta(x)|\,dx$ with
$F_\alpha(x)=\alpha((-\infty,x])$. With $\alpha=\langle A,\theta\rangle+\langle\pi_\Delta B,\theta\rangle$ and
$\beta=\langle B,\theta\rangle+\langle\pi_\Delta A,\theta\rangle$,
\[F_\alpha(x)-F_\beta(x)=\sum_{p\in A}\psi_{\theta,x}(p)-\sum_{q\in B}\psi_{\theta,x}(q)=(\Psi A-\Psi B)(\theta,x).\]
Integrate over $x$ and average over $\theta$. The function $\psi$ is the difference of indicators of closed subsets of
$S^1\times\R\times\overline T$, so it is jointly measurable, and $\nu$ is $\sigma$-finite.

(b) $\int_\R|\psi_{\theta,x}(p)|\,dx=|\langle p-\pi_\Delta p,\theta\rangle|=\sqrt2\,\delta(p)|\langle u,\theta\rangle|$, whose average
over $\theta$ is $\frac{2\sqrt2}\pi\delta(p)$. For fixed $\theta$ the sign of $\psi_{\theta,x}(p)$, where it is not zero, is the sign of
$\langle\pi_\Delta p-p,\theta\rangle=-\sqrt2\delta(p)\langle u,\theta\rangle$, the same for all $p\in T$; so for $\mu\ge0$ there is no
cancellation in $\int\psi_{\theta,x}\,d\mu$, and $\|\Psi\mu\|=\int\!\!\int|\psi|\,d\nu\,d\mu=\frac{2\sqrt2}\pi\Pers(\mu)$ by Tonelli.

(c) For $\|a\|_\infty\le1$ let $H_\theta(s)=\int_0^sa(\theta,x)\,dx$ and $h_\theta=-H_\theta$, which is $1$-Lipschitz and jointly
measurable. Then $\int_\R a(\theta,x)\psi_{\theta,x}(p)\,dx=H_\theta(\langle\pi_\Delta p,\theta\rangle)-H_\theta(\langle p,\theta\rangle)
=h_\theta(\langle p,\theta\rangle)-h_\theta(\langle\pi_\Delta p,\theta\rangle)$, and $g_a$ has the stated form. Conversely, for a jointly
measurable family of $1$-Lipschitz $h_\theta$, which we may normalize by $h_\theta(0)=0$, the derivative
$a=-\partial_sh_\theta$ exists almost everywhere, is bounded by $1$ and can be chosen jointly measurable (as a limit
of difference quotients), and $g_a$ is the given potential.
\end{proof}

\begin{proof}[Proof of \cref{prop:swupper}]
By \cref{prop:winupper} the best constant is
\[C^*=\sup_{x\ne y}\frac{\|\psi(\cdot,x)-\psi(\cdot,y)\|_{L_1(\nu)}}{\|x-y\|_\infty}.\]
Fix $x,y\in T$ and $\theta$, and write $a=\langle x,\theta\rangle$, $a'=\langle\pi_\Delta x,\theta\rangle$, $b=\langle y,\theta\rangle$
and $b'=\langle\pi_\Delta y,\theta\rangle$. As a function of $s$, $\psi_{\theta,s}(x)-\psi_{\theta,s}(y)$ is the difference of
the distribution functions of $\delta_a+\delta_{b'}$ and $\delta_{a'}+\delta_b$, so the integral of its absolute value in $s$
is the one-dimensional distance between these two pairs of points, the cheaper of the two matchings:
\[m(\theta)=\min\bigl\{|\langle x-\pi_\Delta x,\theta\rangle|+|\langle y-\pi_\Delta y,\theta\rangle|,\;
|\langle x-y,\theta\rangle|+|\langle\pi_\Delta x-\pi_\Delta y,\theta\rangle|\bigr\}.\]

\emph{Upper bound.} Let $x-y$ have coordinates $\Delta m$, $\Delta\delta$ in $(m,\delta)$, so
$\|x-y\|_\infty=|\Delta m|+|\Delta\delta|$, $|x-y|=\sqrt2(\Delta m^2+\Delta\delta^2)^{1/2}\le\sqrt2\|x-y\|_\infty$ and
$|\pi_\Delta x-\pi_\Delta y|=\sqrt2|\Delta m|\le\sqrt2\|x-y\|_\infty$. Bounding $m(\theta)$ by its second term and
averaging, $\|\psi(\cdot,x)-\psi(\cdot,y)\|\le\frac2\pi(|x-y|+|\pi_\Delta x-\pi_\Delta y|)\le\frac{4\sqrt2}\pi\|x-y\|_\infty$. If
$y\in\diag$, then $\psi(\cdot,y)=0$ and the norm is $\frac{2\sqrt2}\pi\delta(x)\le\frac{2\sqrt2}\pi\|x-y\|_\infty$ by \cref{prop:swl1}(b).
So $C^*\le4\sqrt2/\pi$, and \cref{prop:winupper} gives the inequality for all persistence measures and the
bound on diagrams.

\emph{Sharpness.} Let $x\in T$ with $\delta(x)=\delta_0>0$ and $y=x+\eps(1,1)$, $\eps>0$. Then $\delta(y)=\delta_0$,
$\|x-y\|_\infty=\eps$, $x-y=\pi_\Delta x-\pi_\Delta y=-\sqrt2\eps w$, and
$m(\theta)=\min\{2\sqrt2\delta_0|\langle u,\theta\rangle|,\,2\sqrt2\eps|\langle w,\theta\rangle|\}$. As $\eps\to0$,
$m(\theta)/\eps\to2\sqrt2|\langle w,\theta\rangle|$ for every $\theta$ with $\langle u,\theta\rangle\ne0$, and
$m(\theta)/\eps\le2\sqrt2$, so by dominated convergence
$\|\psi(\cdot,x)-\psi(\cdot,y)\|/\eps\to\frac1{2\pi}\int2\sqrt2|\langle w,\theta\rangle|\,d\theta=\frac{4\sqrt2}\pi$. Since
$\OT(\delta_x,\delta_y)\le\|x-y\|_\infty=\eps$, no constant below $4\sqrt2/\pi$ bounds $\SW$ by $\OT$.
\end{proof}

The embedding into a Hilbert space goes through subgraphs, which make $L_1$ distances squared $L_2$ distances.
\begin{lemma}[Subgraph embedding]\label[lemma]{lem:subgraph}
For a $\sigma$-finite measure $\nu$ and $f\in L_1(\nu)$ let $\Phi f\in L_2(\nu\otimes ds)$ be
$\Phi f(\omega,s)=\mathbf 1[0<s\le f(\omega)]-\mathbf 1[f(\omega)<s\le0]$. Then
$\|\Phi f-\Phi g\|_{L_2}^2=\|f-g\|_{L_1}$.
\end{lemma}
\begin{proof}
For fixed $\omega$, $|\Phi f(\omega,s)-\Phi g(\omega,s)|$ is $1$ for $s$ between $f(\omega)$ and $g(\omega)$ (half-open) and
$0$ otherwise, in each of the cases $f,g\ge0$, $f,g\le0$ and $g<0<f$. Integrate the square over $s$, then over
$\omega$ (Tonelli).
\end{proof}

\proofsfor{sec:disks}{Whitney disks}\label{app:disks}

Throughout, $d\nu'(p)=dp/\delta(p)$, so that $\|\Lambda(\xi)\|=\int|\xi(D_p)|\,d\nu'(p)$ and $\|\Lambda(\delta_x)-\Lambda(\delta_y)\|=\nu'(E_x\triangle E_y)$.

\begin{proof}[Proof of \cref{lem:disk-mass}]
Since $\delta$ is affine with gradient $\mathsf n/\sqrt2$, $\delta(p)=\delta(x)+\rho\langle\omega,\mathsf n\rangle/\sqrt2=\delta(x)+\rho\cos\psi/\sqrt2$,
and $p\in E_x\iff\rho\le\delta(p)\iff\rho\,k(\psi)\le\delta(x)$; at equality $\delta(p)=\rho$. Since $\delta$ is $\frac1{\sqrt2}$-Lipschitz for $|\cdot|$
and $|x-p|\le\delta(p)$ on $E_x$, $|\delta(x)-\delta(p)|\le\delta(p)/\sqrt2$. For the mass, apply \cref{prop:disk-slice} (proved below,
independently of this part) to $\xi=\delta_x$: $\nu'(E_x)=\sqrt2\int2\ell_x(r)\,dr/r$, with $\ell_x(r)=\sqrt{2\delta_x^2-(r-2\delta_x)^2}$ on
$[(2-\sqrt2)\delta_x,(2+\sqrt2)\delta_x]$, $\delta_x=\delta(x)$. For $a>R>0$, substituting $r=a+R\cos\theta$,
\[\int_{a-R}^{a+R}\sqrt{R^2-(r-a)^2}\,\frac{dr}r=R^2\int_0^\pi\frac{\sin^2\theta\,d\theta}{a+R\cos\theta}=\pi\bigl(a-\sqrt{a^2-R^2}\bigr).\]
With $a=2\delta_x$ and $R=\sqrt2\,\delta_x$ this is $\pi(2-\sqrt2)\delta_x$, so $\nu'(E_x)=2\sqrt2\,\pi(2-\sqrt2)\delta_x=4\pi(\sqrt2-1)\delta_x$.
The map $(x,p)\mapsto1[|x-p|\le\delta(p)]$ is Borel, so by Tonelli $\int|\Lambda(\xi)|\,d\nu\le\iint1_{E_x}(p)\,d\nu'(p)\,d|\xi|(x)=c_0\Pers(|\xi|)$, with
equality and no cancellation when $\xi\ge0$.
\end{proof}

\begin{proof}[Proof of \cref{thm:disk-upper}]
Let $x(t)=x+te$, $e=y-x$, $t\in[0,1]$, a segment in the convex set $\overline T$. If $1_{E_x}(p)\ne1_{E_y}(p)$ then
$g_p(t)=|p-x(t)|-\delta(p)$ changes sign on $[0,1]$, so $\nu'(E_x\triangle E_y)\le\int N\,d\nu'$ with $N(p)=\#\{t:\ g_p(t)=0\}$. The zero set
$\{(p,t):g_p(t)=0\}$ is parametrized by $F(t,\psi)=x(t)+R\,\omega(\psi)$ with $R=R_{x(t)}(\psi)=\delta(x(t))/k(\psi)$ (\cref{lem:disk-mass}),
so by the area formula $\int N\,d\nu'=\int_0^1\!\int_0^{2\pi}|\det DF|/\delta(F)\,d\psi\,dt$. Here
$\partial_tF=e+\langle\nabla\delta,e\rangle\,\omega/k$ and $\partial_\psi F=R\,\omega'+R_\psi\,\omega$, with $\omega'=-\sin\psi\,\mathsf n+\cos\psi\,\tau$ and
$R_\psi/R=-\sin\psi/(\sqrt2k)$. Writing $e=\langle e,\omega\rangle\omega+\langle e,\omega'\rangle\omega'$ and
$\langle\nabla\delta,e\rangle=(\cos\psi\langle e,\omega\rangle-\sin\psi\langle e,\omega'\rangle)/\sqrt2$,
\[\det DF=R\Bigl(\langle e,\omega\rangle\bigl(1+\tfrac{\cos\psi}{\sqrt2k}\bigr)-\langle e,\omega'\rangle\tfrac{\sin\psi}{\sqrt2k}\Bigr)+R\,\langle e,\omega'\rangle\tfrac{\sin\psi}{\sqrt2k}
=R\,\frac{\langle e,\omega\rangle}{k},\]
using $k+\cos\psi/\sqrt2=1$, and $\delta(F)=R$ on $\partial E_{x(t)}$. Hence $\int N\,d\nu'=L(e):=\int_0^{2\pi}|\langle e,\omega(\psi)\rangle|\,d\psi/k(\psi)$, and
$L(e)\le|\langle e,\mathsf n\rangle|A_n+|\langle e,\tau\rangle|A_\tau$ with
\[A_n=\int_0^{2\pi}\frac{|\cos\psi|\,d\psi}{1-\cos\psi/\sqrt2}=2\pi,\qquad A_\tau=\int_0^{2\pi}\frac{|\sin\psi|\,d\psi}{1-\cos\psi/\sqrt2}=4\sqrt2\ln(1+\sqrt2)\approx4.986.\]
For $A_\tau$, substitute $c=\cos\psi$: $A_\tau=2\int_{-1}^1dc/(1-ac)=\frac2a\ln\frac{1+a}{1-a}$ with $a=1/\sqrt2$, and $\frac{1+a}{1-a}=(1+\sqrt2)^2$.
For $A_n$, $\frac{\cos\psi}{1-a\cos\psi}=\frac1a\bigl(\frac1{1-a\cos\psi}-1\bigr)$; with
$\int_{-\pi/2}^{\pi/2}\frac{d\psi}{1-a\cos\psi}=\frac4{\sqrt{1-a^2}}\arctan\sqrt{\tfrac{1+a}{1-a}}=4\sqrt2\arctan(1+\sqrt2)=\frac{3\sqrt2\pi}2$
(as $\arctan(1+\sqrt2)=3\pi/8$) and $\int_0^{2\pi}\frac{d\psi}{1-a\cos\psi}=\frac{2\pi}{\sqrt{1-a^2}}=2\sqrt2\pi$, the half-circle where $\cos\psi\ge0$
contributes $\sqrt2(\frac{3\sqrt2\pi}2-\pi)$ and the other half $-\sqrt2\bigl((2\sqrt2\pi-\frac{3\sqrt2\pi}2)-\pi\bigr)$, so
$A_n=\sqrt2\bigl(\frac{3\sqrt2\pi}2-\pi\bigr)-\sqrt2\bigl(\frac{\sqrt2\pi}2-\pi\bigr)=2\pi$. Since $A_n>A_\tau$,
$L(e)\le2\pi\bigl(|\langle e,\mathsf n\rangle|+|\langle e,\tau\rangle|\bigr)=2\sqrt2\,\pi\,\|e\|_\infty$. For $y\in\diag$ the bound follows by continuity, since
$\nu'(E_x)=c_0\delta(x)\to0$ and $c_0<2\sqrt2\pi$.

For measures, let $\pi$ be a plan for $\OT(\mu,\mu')$; by \cref{lem:disk-mass} and Fubini, $\Lambda(\mu)-\Lambda(\mu')=\int(\Lambda(\delta_x)-\Lambda(\delta_y))\,d\pi(x,y)$
with $\Lambda(\delta_z)=0$ for $z\in\diag$, so $\|\Lambda(\mu)-\Lambda(\mu')\|\le2\sqrt2\pi\int\|x-y\|_\infty\,d\pi$. On $\mathcal D_n$ an optimal matching has at most
$2n$ terms, so $W_1\le(2n)^{1-1/p}W_p$ by H\"older. For sharpness, take $e=h\mathsf n$: $L(e)/\|e\|_\infty=\sqrt2A_n=2\sqrt2\pi$, and as $h\to0$ each $p$
near $\partial E_x$ is crossed once, so $\nu'(E_x\triangle E_{x+e})=L(e)+o(h)$.
\end{proof}

\begin{proof}[Proof of \cref{prop:disk-slice}]
In the coordinates $u=(b+d)/\sqrt2$, $v=(d-b)/\sqrt2=\sqrt2\,\delta$, the level line $\delta(p)=r$ is $v_p=\sqrt2r$, and
$x\in D_p\iff(u_p-u_x)^2+(\sqrt2r-\sqrt2\delta_x)^2\le r^2\iff|u_p-u_x|\le\ell_x(r)$. Since $dp=du\,dv=\sqrt2\,du\,dr$,
$d\nu'=\sqrt2\,du\,dr/r$. For each $r$ the inner integrand is $|F_{\alpha_r}-F_{\beta_r}|$, the difference of the distribution
functions, and $\int|F_\alpha-F_\beta|\,du=W_1(\alpha,\beta)$ on the line.
\end{proof}

\begin{proof}[Proof of \cref{lem:disk-cross}]
The two ends of one chord coincide only at the two ends of its support in $r$. For distinct points $a\ne b$ and signs
$s_a,s_b$, the equation $u_a+s_a\ell_a(r)=u_b+s_b\ell_b(r)$ implies, squaring twice with $c=u_b-u_a$,
\[P(r):=4\ell_a^2\ell_b^2-(\ell_a^2+\ell_b^2-c^2)^2=-(\ell_a^2-\ell_b^2)^2+2c^2(\ell_a^2+\ell_b^2)-c^4=0 .\]
Here $\ell_a^2-\ell_b^2=4r(\delta_a-\delta_b)-2(\delta_a^2-\delta_b^2)$ is affine in $r$ and $\ell_a^2+\ell_b^2$ is quadratic with leading coefficient $-2$, so
if $\delta_a\ne\delta_b$, $P$ is quadratic with leading coefficient $-16(\delta_a-\delta_b)^2-4c^2<0$ and has at most $2$ roots. If $\delta_a=\delta_b$
then $c\ne0$, and either $s_a=s_b$ (no root) or $2\ell_a(r)=|c|$ (at most $2$ roots). There are $4\binom m2$ pairs of ends of distinct
points and $2m$ support ends, so at most $8\binom m2+2m=4m(m-1)+2m$ breakpoints.
\end{proof}

\begin{proof}[Proof of \cref{thm:disk-one}]
Use polar coordinates about $x$ (\cref{lem:disk-mass}), in which $d\nu'=\rho\,d\rho\,d\psi/\delta(p)$. Fix $\psi$ with
$\langle\omega(\psi),z\rangle\le-|z|/2$, an arc of length $2\pi/3$, let $R=R_x(\psi)=\delta(x)/k(\psi)$, and take $p=x+\rho\,\omega(\psi)$ with $\rho=R-s$,
$0\le s<S:=\min\{|z|,\delta(x)\}/(2k)$. Then $p\in E_x$, and $\delta(p)=\delta(x)+(R-s)(1-k)=R-s(1-k)$. Also
$|p-y|^2=\rho^2-2\rho\langle\omega,z\rangle+|z|^2\ge(\rho+|z|/2)^2$, so $|p-y|\ge R-s+|z|/2>R-s+sk=\delta(p)$ since $sk<|z|/2$; hence $p\notin E_y$.
As $s\le R/2$, $\rho\ge R/2$, and $\delta(p)\le R+s/\sqrt2\le R(1+\frac1{2\sqrt2})$ (the factor exceeds $1$ where $\cos\psi<0$), so
$\rho/\delta(p)\ge\sqrt2/(2\sqrt2+1)$. Integrating over $s\in[0,S)$, with $k\le1+\frac1{\sqrt2}$,
\[\nu'(E_x\setminus E_y)\ge\frac{2\pi}3\cdot\frac{\sqrt2}{2\sqrt2+1}\cdot\frac{\min\{|z|,\delta(x)\}}{2(1+1/\sqrt2)}=c_1\min\{|z|,\delta(x)\},\]
as $(2\sqrt2+1)(2+\sqrt2)=5\sqrt2+6$. The same holds for $E_y\setminus E_x$ with $\delta(y)$. Finally, checking the orders of $|z|,\delta(x),\delta(y)$,
$\min\{|z|,\delta(x)\}+\min\{|z|,\delta(y)\}\ge\min\{|z|,\delta(x)+\delta(y)\}\ge\min\{\|z\|_\infty,\delta(x)+\delta(y)\}=\OT(\delta_x,\delta_y)$.
\end{proof}

\begin{proof}[Proof of \cref{cor:disk-split}]
The function $f=2\cdot1_{E_x}-1_{E_{x+e}}-1_{E_{x-e}}$ is integer valued. If $1_{E_x}(p)=1\ne1_{E_{x+e}}(p)$ then $f(p)\ge1$, and if
$1_{E_x}(p)=0\ne1_{E_{x+e}}(p)$ then $f(p)\le-1$; so $|f|\ge1_{E_x\triangle E_{x+e}}$ and, by \cref{thm:disk-one},
$\|\Lambda(\{x,x\})-\Lambda(\{x+e,x-e\})\|=\int|f|\,d\nu'\ge c_1\min\{|e|,\delta(x)\}$. Since $\delta$ is affine,
$\delta(x+e)+\delta(x-e)=2\delta(x)$, so $\OT(\{x,x\},\{x+e,x-e\})\le\min\{2\|e\|_\infty,4\delta(x)\}\le4\min\{|e|,\delta(x)\}$.
\end{proof}

\begin{proof}[Proof of \cref{prop:disk-local}]
Write $p=x_0+\rho\,\omega(\psi)$ with $\rho=R_{x_0}(\psi)+s\sigma/k(\psi)$. For bounded $y$, $|p-x_0-sy|=\rho-s\langle\omega,y\rangle+O(s^2)$ and
$\delta(p)=\delta(x_0)+\rho\cos\psi/\sqrt2$, so $x_0+sy\in D_p\iff\sigma\le\langle\omega,y\rangle+O(s)$, uniformly. Hence, with $\xi_s=A_s-B_s$,
$\xi_s(D_p)\to G(\psi,\sigma)=\#\{y\in A':\langle\omega,y\rangle\ge\sigma\}-\#\{y\in B':\langle\omega,y\rangle\ge\sigma\}$ off a null set, and $\xi_s(D_p)=0$ for
$|\sigma|>\max|y|+O(s)$, where all points are inside or all outside and $|A'|=|B'|$. In these coordinates
$d\nu'=(\rho/\delta(p))(s/k)\,d\sigma\,d\psi$ with $\rho/\delta(p)\to1$, so dominated convergence gives the first limit, with
$\int|G(\psi,\sigma)|\,d\sigma=W_1$ of the projections. For $\OT$: matching inside the cluster costs $s\,W_{1,\infty}(A',B')$, while any deletion
costs at least $\delta(x_0)-O(s)$.

For the constant, $1/k\ge2-\sqrt2$ and the projections onto $\omega(\psi+\pi)=-\omega(\psi)$ have the same $W_1$, so the first limit is at
least $2(2-\sqrt2)\int_0^\pi W_1\,d\psi$. On the line the optimal matching pairs the $i$-th smallest projection of $A'$ with the $i$-th
smallest of $B'$, so it depends only on the order of the projections within $A'$ and within $B'$. That order changes only at
directions $\psi\in[0,\pi)$ orthogonal to $y-y'$ for two points $y,y'$ of $A'$, or of $B'$: at most $2\binom n2=n(n-1)$ angles, so at most
$K=1+n(n-1)$ intervals $I_j$ of lengths $h_j$, $\sum h_j=\pi$, on each of which the matching is a fixed bijection $\gamma_j$. On $I_j$,
$W_1=\sum_{y\in A'}|\langle y-\gamma_j(y),\omega(\psi)\rangle|$, and $\int_{I_j}|\langle v,\omega\rangle|\,d\psi\ge|v|\,2(1-\cos\frac{h_j}2)\ge|v|\,h_j^2/(2\pi)$ for $h_j\le\pi$, the worst
case being an interval centered at a zero of $\langle v,\omega\rangle$. Summing, with $\sum_y|y-\gamma_j(y)|\ge W_{1,2}(A',B')$, the matching cost for $|\cdot|$, and
$\sum_jh_j^2\ge\pi^2/K$ by Cauchy--Schwarz,
\begin{multline*}2(2-\sqrt2)\int_0^\pi W_1\,d\psi\ge2(2-\sqrt2)\,W_{1,2}(A',B')\,\frac{\pi^2}{2\pi K}\\
=\frac{(2-\sqrt2)\pi}K\,W_{1,2}(A',B')\ge\frac{(2-\sqrt2)\pi}{1+n(n-1)}\,W_{1,\infty}(A',B').\qedhere\end{multline*}
\end{proof}

\begin{proof}[Proof of \cref{prop:disk-measures}, with a standard oscillatory estimate]
In the coordinates $(u,v)$ let
\[\Phi(u,v)=\chi(u/L)\,\varphi(v/h),\qquad \mu=a\Bigl(1+\sin\frac{2\pi u}\eps\Bigr)\Phi,\qquad \mu'=a\Bigl(1-\sin\frac{2\pi u}\eps\Bigr)\Phi,\]
with $\chi\in C_c^\infty(-1,1)$ even, $\varphi\in C_c^\infty(1,2)$, $h\asymp H$, $L\ge h$, and $a$ chosen so that the masses are at most $M$
($aLh\asymp M$); so $\xi=\mu-\mu'=2a\sin(\frac{2\pi u}\eps)\Phi$.

\emph{Transport.} Test against $f=c\,\eps\sin(\frac{2\pi u}\eps)\Theta$, with $\Theta$ a cutoff equal to $1$ on $\mathrm{supp}\,\Phi$, vanishing near the diagonal,
$|\nabla\Theta|\lesssim1/h$. For an absolute $c$, $f$ is $1$-Lipschitz for $\|\cdot\|_\infty$ and vanishes on $\diag$, and
$\int f\,d\xi=2ca\eps\int\sin^2(\frac{2\pi u}\eps)\Phi\asymp a\eps Lh$. Moving each half wave onto the next gives the matching upper bound,
so $t_\eps\asymp\eps M$.

\emph{Disks.} For a disk $D$ of radius $r\asymp h$ and $\kappa=2\pi/\eps$, $|\int_De^{i\kappa u}\Phi|\le C\,r^{1/2}\kappa^{-3/2}$: integrating once by parts in $u$
leaves a boundary term, an oscillatory integral over the circle with non-degenerate stationary points where the normal is
$\pm\tau$, bounded by van der Corput's lemma by $Cr(\kappa r)^{-1/2}$, and an interior term of the same order; the constants depend on
$\|\Phi\|_{C^2}$ at scale $h$~\cite[Ch.~VIII]{SteinHA1993}. Only centers $p$ with $\delta(p)\in[0.29h,4.9h]$ and $|u_p|\le L+5h$ have
$D_p$ meeting $\mathrm{supp}\,\Phi$, a set of $\nu'$-measure $\lesssim L+h$. Hence
$\|\Lambda(\xi)\|\lesssim a\,h^{1/2}\eps^{3/2}(L+h)\asymp M\eps^{3/2}h^{-1/2}\asymp t_\eps^{3/2}/\sqrt{MH}$.
\end{proof}

\proofsfor{sec:theory}{what a finite configuration reads}\label{app:theory}

\begin{proof}[Proof of \cref{prop:upper}]
Each $\varphi_k$ is $1$-Lipschitz, and by the cap it vanishes on $\diag$. By (F1), $|\Delta_k|\le\OT(\mu,\nu)$; multiply by $w_k$, square and sum. For
the second inequality write $\xi=\xi^+-\xi^-$, defined on compact subsets of $T$; $|\xi|\le\mu+\nu$, so $\nxi<\infty$. Then $\mu-\xi^-=\nu-\xi^+\ge0$, and the plan that
leaves this common part in place, sends $\xi^-$ to the diagonal and brings $\xi^+$ from it costs
$\int\delta\,d|\xi|$.
\end{proof}

\begin{proof}[Proof of \cref{thm:two}]
By the definitions, $\|\Phi(\nu)-\Phi(\mu)\|_2=K^{-1/2}\|\Delta\|_2=\|\Delta\|_1/(\zeta K)$, and
$\|\Delta\|_1=\theta\sum_k\int\varphi_k\,d|\xi|$ equals $\theta\,o\int \varphi^*\,d|\xi|$; this is the
equality.
Next $\int \varphi^*\,d|\xi|\ge\int_{\delta\ge h_0}\varphi^*\,d|\xi|=\kappa\int_{\delta\ge h_0}\delta\,d|\xi|
=\kappa(\nxi-T_\xi(h_0))$. The last step uses $o\ge1\ge\zeta$.
\end{proof}

\begin{proof}[Proof of \cref{cor:ot}]
With $s_k=\mathrm{sign}\,\Delta_k$, the function $\frac1\ell\sum_ks_k\varphi_k$ vanishes on the diagonal
and is $1$-Lipschitz, since along any segment at most $\ell$ of the $1$-Lipschitz terms have a non-zero
derivative at almost every point.
Apply (F1) and the proof of \cref{thm:two}.
\end{proof}

\begin{proof}[Proof of \cref{prop:coh}]
Write $a_k=\int\varphi_k\,d\xi^+$ and $b_k=\int\varphi_k\,d\xi^-$, so that $\Delta_k=a_k-b_k$,
$\int\varphi_k\,d|\xi|=a_k+b_k$ and $|\Delta_k|=a_k+b_k-2\min\{a_k,b_k\}$. If $\min\{a_k,b_k\}>0$ then
$\xi^\pm(B_k)>0$, so the open ball $B_k=B(p_k,r_k)$ meets both $S^+$ and $S^-$; for $x\in B_k\cap S^\pm$ and
$y\in B_k\cap S^\mp$, $\|x-y\|_\infty<2r_k$, so $s<2r_k$ on $B_k\cap(S^+\cup S^-)$, which carries $|\xi|$ on $B_k$.
Hence $2\min\{a_k,b_k\}\le a_k+b_k=\int_{\{s<2r_k\}}\varphi_k\,d|\xi|$; if $\min\{a_k,b_k\}=0$ this holds
trivially. Summing, $\sum_k|\Delta_k|\ge\sum_k\int\varphi_k\,d|\xi|-\sum_k\int_{\{s<2r_k\}}\varphi_k\,d|\xi|$,
and dividing by $\sum_k\int\varphi_k\,d|\xi|$ gives the first claim.
For the second, extend $\varphi_k$ by $0$ to $\diag$. Then $\Delta_k=\int(\varphi_k\circ g-\varphi_k)\,d\mu$,
since mass sent to the diagonal contributes nothing. The integrand is at most $\|g(x)-x\|_\infty\le\eps$ in
absolute value, $\varphi_k$ being $1$-Lipschitz, and vanishes unless $x\in B_k$ or $g(x)\in B_k$; either way
$\|x-p_k\|_\infty<r_k+\eps$. So $|\Delta_k|\le\eps\,\mu(B(p_k,r_k+\eps))$.
For the block, let $\mu$ have mass $M$ uniform on $B(c,\sigma)$ and let $g$ translate by $\eps\le\sigma$ along a
coordinate axis. Then $\xi$ is two strips of mass $M\eps/(2\sigma)$ each, inside $B(c,\sigma+\eps)$. On them
$\varphi\ge r-2\sigma$ for the window $B(c,r)$, so $\int\varphi\,d|\xi|\ge(r-2\sigma)M\eps/\sigma$, while
$|\Delta|\le\eps M$ by the second claim.
\end{proof}

The same bound on the coordinates gives their moments, which inference needs.
\begin{remark}[Moments]\label[remark]{prop:clt}
If $\E\,\Pers(D)^q<\infty$ then $\Phi(D)$ has finite moments of order $q$, since
$|\Phi_k(D)|\le w_k\Pers(D)$, whatever the number of points; with $q=2$ the central limit theorem
for the mean embedding holds at fixed $K$.
\end{remark}

\paragraph*{The band.}
The multiplier-bootstrap band~\cite{Chernozhukov2013-jl} asks for more than \cref{prop:clt}. With
$q=4$, or sub-exponential tails of $\Pers(D)$, the moment and envelope conditions
of~\cite[Cor.~3.1]{Chernozhukov2013-jl} hold for the standardized coordinates, again with no bound on
the number of points, provided their variances are bounded away from zero. For the coordinates $\int\varphi^\beta$ with $\beta<1$ the same holds
with $\E\,\Pers_\beta(D)^4<\infty$, and for window counts it needs moments of the number of points. The
result is for one sample and needs $B_n^2\log^7(Kn)/n\le Cn^{-c}$ under sub-exponential tails, or
$B_n^4\log^7(Kn)/n\le Cn^{-c}$ under fourth moments, a regime that $20$ to $40$ diagrams per
group and a few hundred coordinates do not reach; we use the band as a calibrated procedure and
check its level on null data (\cref{sec:power}, \cref{tab:null20}). Neither the step-down version
that reports windows nor the two-sample setting is covered by that result;
the main experiments therefore calibrate both tests by permuting the group labels, which is exact
under exchangeability, and for localization the step-down permutation band of Westfall and Young,
which, conditional on the independent pilot sample, controls exactly the probability of reporting any
window disjoint from the difference when the coordinates of those windows are jointly exchangeable between
groups (subset pivotality; the same law for each window separately is not enough). Both are exact for equal laws, not for equal mean measures
with unequal variances; for the real contrasts, with unequal group sizes, we studentize each window
by the two groups' variances (Welch, recomputed under every permutation), which holds the level in a planted
check under equal laws for every configuration and under unequal variances for all but the full pyramid (\cref{sec:local}).

\proofsfor{sec:place}{placing the landmarks}\label{app:place}

\subsection{The ladder}\label{app:ladder}

\begin{proof}[Proof of \cref{lem:ladder}]
Let $h=h_j\le\delta<2h$ with $j<J$, and measure $m-m_0$ in units of $sh$, so that the landmarks of
rung $j$ sit at the integers and those of rung $j+1$ at the even integers. Since every rung
has a landmark at or beyond $m_1$, the point lies between two consecutive landmarks of rung $j+1$,
so by symmetry let the
position be $u\in[0,1]$. From the landmark of rung $j+1$ at $0$, $\varphi(x)=(\delta-ush)_+$. From the
nearest landmark of rung $j$, at distance $\min\{u,1-u\}sh$,
$\varphi(x)=(2h-\delta-\min\{u,1-u\}sh)_+$. If $u\le\tfrac12$ the first alone gives
$\varphi(x)/\delta\ge1-ush/\delta\ge1-\tfrac s2$, since $\delta\ge h$. If $u\ge\tfrac12$ the two cross at $\delta^*=h+(u-\tfrac12)sh$ with common value
$(1-\tfrac s2)h$, and $\delta^*<2h$ because $s<2$; the second, divided by $\delta$, decreases in $\delta$ and the first increases,
so the larger ratio is smallest at $\delta^*$, where it is $(1-\tfrac s2)/(1+(u-\tfrac12)s)$, least
at $u=1$. For the last claim, a ball of rung $j$ containing $x$ has $|m-m_k|<h_j$, and the
landmarks of a rung are $sh_j$ apart.
\end{proof}

On the halo diagrams of \cref{sec:exp} the smallest relative depth of a point inside the extent
with $h_0\le\delta<h_J$ is $0.144$ to $0.150$ for $s=1.5$ and $0.335$ to $0.337$ for $s=1$, the
values of the lemma, and the points in no ball, $0.3$ to $0.9\%$ of those above $h_0$, all lie
outside it. The multiplicity is at most $(J+1)\lceil2/s\rceil$, but the overlap $o$, which is what
enters \cref{thm:two}, stays near $2$ because high rungs seldom contain a low point.

\subsection{The dyadic pyramid}\label{app:pyramid}

Throughout, $r_j=h_02^j$ with $h_0=2\rho_0$, so that $\mathcal P(\rho_0,H)$ consists of the hats of
radius $r_j$ at the points of $r_j\mathbb Z^2$ with $\delta\ge r_j$, for $0\le j\le J:=I-1$, and of the
hats of radius $h_0/2$ at the points of $(h_0/2)\mathbb Z^2$ with $\delta\ge h_0/2$; note $r_J\ge H$. We
write $\varphi_{p,r}$ for the hat of radius $r$ at $p$.

\paragraph*{The triangulations.}
Let $\mathcal T_r$ be the triangulation of the plane whose vertices are the \emph{lattice nodes}
$r\mathbb Z^2$ and the \emph{centers} $r(\mathbb Z+\tfrac12)^2$, obtained by cutting every cell of the
lattice by its two diagonals, and let $V_r$ be the space of continuous functions that are affine on
each triangle. For a node $q$ let $N_q\in V_r$ be the nodal function, equal to $1$ at $q$ and $0$ at
the other nodes.

\begin{lemma}\label[lemma]{lem:nodal}
(a) For a center $c$, $N_c=\tfrac2r\varphi_{c,r/2}$. For a lattice node $p$ with adjacent centers
$c_1,\dots,c_4$, $N_p=\tfrac1r\bigl(\varphi_{p,r}-\sum_i\varphi_{c_i,r/2}\bigr)$.
(b) $\mathcal T_{r}$ refines $\mathcal T_{2r}$, so $V_{2r}\subset V_r$.
(c) The diagonal $\diag$ is a union of edges of $\mathcal T_r$, and the centers of $\mathcal T_{2r}$
are lattice nodes of $\mathcal T_r$.
\end{lemma}
\begin{proof}
(a) On a cell with center $c$, $\varphi_{c,r/2}$ is the $\ell_\infty$-distance to the boundary of the
cell, which is affine on each of the four triangles, $r/2$ at $c$ and $0$ at the corners. On the
cell $[0,r]^2$ adjacent to $p=0$, $\varphi_{p,r}=r-\max\{x,y\}$ is affine on each side of the diagonal
through $p$, hence on each triangle; its nodal values are $r$ at $p$, $r/2$ at the four adjacent
centers and $0$ elsewhere. Subtracting the center terms leaves $r$ at $p$ and $0$ at every other
node. (b) The edges of $\mathcal T_{2r}$ lie on lattice lines of $2r\mathbb Z$, which are lattice lines
of $r\mathbb Z$, or on diagonals of cells of side $2r$, each of which is the union of the diagonals of
two cells of side $r$. (c) is immediate.
\end{proof}

\paragraph*{Truncated interpolation.}
Let $f$ be $1$-Lipschitz on $\overline T$ for $\ell_\infty$ with $f=0$ on $\diag$, so
$|f|\le\delta$. At level $j$ call a node of $\overline T$ \emph{kept} if it is a lattice node with $\delta\ge r_j$ or a
center with $\delta\ge r_j/2$ (nodes with negative birth carry no value of $f$ and are never kept). Since $\delta$ takes values in $\tfrac{r_j}2\mathbb Z$ on the nodes, the
nodes of $T$ that are not kept are the lattice nodes with $\delta=r_j/2$ (\emph{dropped}) and the nodes
on the diagonal. Let
\[\tilde I_jf=\sum_{q\ \mathrm{kept}}f(q)\,N_q\in V_{r_j}.\]
By \cref{lem:nodal}(a) it is a combination of hats of $\mathcal P$: the nodal function of a
kept lattice node uses its own hat and those of its adjacent centers, which have
$\delta\ge r_j-\tfrac{r_j}2$ and radius $r_j/2$. The edge $b=0$ of $T$ is a lattice line of every
$\mathcal T_{r_j}$, so a triangle that meets the interior of $T$ lies in $\overline T$, and on $T$
the interpolant uses values of $f$ on $\overline T$ only; hats centered at $b<0$ vanish on $T$.

\begin{lemma}\label[lemma]{lem:trunc}
(a) $|\tilde I_jf(x)|\le\delta(x)$ and $|f-\tilde I_jf|\le\tfrac32r_j$ on $T$.
(b) $\tilde I_{j+1}f$ vanishes at the dropped nodes of level $j$.
\end{lemma}
\begin{proof}
(a) On a triangle, $\tilde I_jf(x)$ is the combination of the nodal values with the barycentric
coordinates of $x$; each nodal value is at most $\delta$ of its node in absolute value, and $\delta$ is
affine, which gives the first bound. The full interpolant $I_jf$ satisfies $|f-I_jf|\le r_j$, because
$I_jf(x)$ is a convex combination of values of $f$ at points within $\ell_\infty$-distance $r_j$ of
$x$; and $I_jf-\tilde I_jf$ is the combination of the nodal functions of the dropped nodes with
coefficients at most $r_j/2$.
(b) A dropped node of level $j$ is $(ar_j,(a+1)r_j)$. It is the midpoint of an edge of
$\mathcal T_{r_{j+1}}$ that joins a node on the diagonal to a lattice node with $\delta=r_{j+1}/2$,
which is dropped at level $j+1$; $\tilde I_{j+1}f$ vanishes at both ends of that edge.
\end{proof}

\begin{proof}[Proof of \cref{thm:pyramid}]
\emph{Upper bound.} Fix a level. A point lies in at most four balls of that level. With
$s_p=\mathrm{sign}\int\varphi_p\,d\xi$, the function $\tfrac14\sum_ps_p\varphi_p$ is $1$-Lipschitz
and vanishes on the diagonal, so by (F1) the level contributes at most $4\,\OT(\mu,\nu)$, and
there are $I+1$ levels.

\emph{Lower bound.} If $I=0$ the decomposition below is empty, $R=f$, and the bound holds since
$|f|\le\delta=\min\{\delta,2\rho_0\}$ on the support, where $\delta\le H=\rho_0$. A hat that does not meet $\{\delta\le H\}$ integrates to zero against $\xi$, so
only the coefficients of the others matter; at level $J$ they belong to nodes with $\delta<2r_J$.
With $\tilde I_{J+1}f:=0$,
\[f=\sum_{j=0}^{J}D_j+R,\qquad D_j=\tilde I_jf-\tilde I_{j+1}f,\qquad R=f-\tilde I_0f .\]
By \cref{lem:nodal}(b), $D_j\in V_{r_j}$, so $D_j=\sum_qD_j(q)N_q$ over the nodes of level $j$. It
vanishes at the nodes on the diagonal, and at the dropped nodes by \cref{lem:trunc}(b). At a kept
node $D_j(q)=f(q)-\tilde I_{j+1}f(q)$, so $|D_j(q)|\le\tfrac32r_{j+1}=3r_j$ by \cref{lem:trunc}(a)
(for $j=J$, $|D_J(q)|=|f(q)|\le2r_J$). Expanding the nodal functions by \cref{lem:nodal}(a),
$D_j$ is a combination of hats of radius $r_j$ with coefficients $D_j(p)/r_j$, at most $3$ in
absolute value, and of hats of radius $r_j/2$ at centers $c$ with coefficients
$\bigl(2D_j(c)-\sum_{p\sim c}D_j(p)\bigr)/r_j$, at most $18$. By \cref{lem:nodal}(c) the center hats
of level $j\ge1$ are hats of level $j-1$, so each hat of $\mathcal P$ receives a total
coefficient of at most $21$. Finally $|R|\le\min\{2\delta,\tfrac32h_0\}\le2\min\{\delta,2\rho_0\}$ by
\cref{lem:trunc}(a). Integrating against $\xi$, which may be done term by term since the sum of the
absolute coefficients times the hats is at most $84(I+1)\delta$ and $\nxi<\infty$,
$\int f\,d\xi\le21\,\|\Delta\|_{\mathcal P}+2\int\min\{\delta,2\rho_0\}\,d|\xi|$, and the supremum
over $f$ is $\OT(\mu,\nu)$ by (F1).
\end{proof}

\subsubsection{Strips and the number of coordinates}\label{app:strips}
The ladder sits inside the pyramid, and strips trade landmarks for accuracy.

\begin{proposition}[The ladder inside the pyramid, and the price of sparsity]\label[proposition]{prop:band}
(a) The hats of $\mathcal P$ whose balls touch the diagonal, those with $\delta(p)=\rho_i$, are
the ladder of \cref{def:ladder} with $h_0=\rho_0$ and $s=1$.
(b) For $\mu,\nu$ as in \cref{thm:pyramid} and $t\ge0$ let the \emph{strip} $\mathcal P_t$ keep, at level $i$, the hats of $\mathcal P$ with
$\delta(p)\le(2^{t+2}+1)\rho_i$. Then
\[\OT(\mu,\nu)\ \le\ 21\,\|\Delta\|_{\mathcal P_t}+2\!\int\!\min\{\delta,2\rho_0\}\,d|\xi|+\frac{6}{2^{t+1}-1}\,\nxi ,\]
and $\mathcal P_t$ has $O(2^t)$ times as many landmarks as the ladder.
\end{proposition}
So an error $\eps\,\nxi$, relative to $\nxi$ and not to $\OT$, costs $O(1/\eps)$ ladders' worth of
landmarks, and up to a constant factor no linear embedding does better.

\begin{theorem}[Lower bound on the number of coordinates]\label{thm:lower}
Let $\gamma\ge1$, $\rho>0$, $0<\eps\le1/(6\gamma)$, $m_1>m_0\ge\rho/\eps$, and let
$B=\{x\in T:\ m_0\le m(x)\le m_1,\ \rho/(2\eps)\le\delta(x)\le\rho/\eps\}$. Let
$\psi_1,\dots,\psi_K$ be real functions on $T$ and $F\colon\R^K\to\R$ with $F(0)=0$. If
\[\OT(\mu,\nu)\ \le\ F\Bigl(\int\psi_1\,d\xi,\dots,\int\psi_K\,d\xi\Bigr)
+\gamma\!\int\!\bigl(\min\{\delta,\rho\}+\eps\,\delta\bigr)\,d|\xi|\]
for all finitely supported persistence measures $\mu,\nu$ on $B$, $\xi=\nu-\mu$, then the restrictions
of the $\psi_k$ to $B$ span a space of dimension at least $(m_1-m_0)/(72\gamma^2\eps\rho)$.
\end{theorem}

The proof (\cref{app:pyramid}) is a packing argument: it packs that many points with disjoint balls
into $B$; with fewer independent coordinates some signed measure on them has a zero embedding,
while a sum of hats certifies that it is far from zero in $\OT$. So on long bands \emph{the strip is optimal
up to a constant factor}, about $1.6\times10^3$ as $(m_1-m_0)\eps/\rho\to\infty$, since \cref{prop:band}(b)
is a bound of this form ($\gamma=2$ on both terms, $\rho=2\rho_0$, $\eps=3/(2^{t+1}-1)$, $t\ge5$) with
$O((m_1-m_0)/(\eps\rho)+I)$ hats meeting $B$; and \emph{some condition is necessary for a
ladder}, since at most about $8\eps(m_1-m_0)/(s\rho)+(2/s+1)(J+1)$ of its hats meet $B$, so no such bound holds for
$\eps<\sqrt s/(24\gamma)$; $\theta$ is the condition we use.

\begin{proof}[Proof of \cref{prop:band}]
(a) The lattice points of $\rho_i\mathbb Z^2$ with $\delta=\rho_i$ are $(a\rho_i,(a+2)\rho_i)$, that is,
$m\in\rho_i\mathbb Z$ at height $\rho_i$, with radius $\rho_i$.
(b) In the expansion above, delete the terms $D_j(q)N_q$ of the nodes with $\delta(q)>2^{t+1}r_j$.
At a point $x$, a deleted node $q$ with $N_q(x)\ne0$ has $\delta(q)\le\delta(x)+r_j$, hence
$r_j<\delta(x)/(2^{t+1}-1)$; the nodal functions of a level sum to at most $1$ and $|D_j(q)|\le3r_j$,
so the deleted terms sum to at most $\sum_{r_j<\delta(x)/(2^{t+1}-1)}3r_j\le6\,\delta(x)/(2^{t+1}-1)$. The
remaining terms use lattice hats with $\delta(p)\le2^{t+1}r_j$ and center hats with
$\delta(c)\le(2^{t+1}+\tfrac12)r_j$, which is $\delta\le(2^{t+2}+1)\rho_i$ in terms of their own radius.
At level $i$ these fill a band of height $O(2^t\rho_i)$ at density $\rho_i^{-2}$, so the count is
$O(2^t)$ times that of the ladder.
\end{proof}

\begin{proof}[Proof of \cref{thm:lower}]
Put $a=3\gamma\rho$ and take the points $x_{il}$ with $m=m_0+2ai\le m_1$ and
$\delta=\rho/(2\eps)+2al\le\rho/\eps$, $i,l\ge0$. There are at least
$\frac{m_1-m_0}{2a}\cdot\frac{\rho}{2\eps\cdot2a}=\frac{m_1-m_0}{72\gamma^2\eps\rho}$ of them, they lie in
$B$, two of them are at $\ell_\infty$-distance $|\Delta m|+|\Delta\delta|\ge2a$, and
$a\le\rho/(2\eps)\le\delta(x_{il})$ because $\eps\le1/(6\gamma)$. So the open balls $B(x_j,a)$ are
disjoint and do not meet the diagonal. Let $N$ be the number of points and suppose the vectors
$(\psi_k(x_j))_{j}$, $k=1,\dots,K$, span a proper subspace of $\R^N$. Take $y\ne0$ orthogonal to it and
$\xi=\sum_jy_j\delta_{x_j}$, so that $\int\psi_k\,d\xi=0$ for every $k$ and the first term on the right
vanishes. On $B$, $\min\{\delta,\rho\}+\eps\delta\le2\rho$, so the second term is at most
$2\gamma\rho\sum_j|y_j|$. The function $f=\sum_j\mathrm{sign}(y_j)\,(a-\|x-x_j\|_\infty)_+$ is
$1$-Lipschitz, since the hats have disjoint supports, and vanishes on the diagonal, so by (F1)
$\OT(\xi^-,\xi^+)\ge\int f\,d\xi=a\sum_j|y_j|=3\gamma\rho\sum_j|y_j|$, a contradiction.
\end{proof}

\begin{proof}[Proof of \cref{prop:displace}]
(a) By the translation estimate for functions of bounded variation, applied along one axis after
the other,
\[|\xi|(T)\le\int_{\mathbb R^2}|\bar u(x-e)-\bar u(x)|\,dx\le|e_1|\,|D_b\bar u|(\mathbb R^2)+|e_2|\,|D_d\bar u|(\mathbb R^2)\le\eps V(u);\] and $\min\{\delta,2\rho_0\}\le2\rho_0$. (b) The plan that
moves every point by $e$ costs $\eps M$, so $\OT\le\eps M$. For the converse let $c$ be the center of the
support, $w$ the signed unit vector of a coordinate $i$ with $|e_i|=\eps$, so that $\langle w,e\rangle=\eps$,
and $f=\max\{-\delta,\min\{\delta,\langle w,x-c\rangle\}\}$. As a clamp of $1$-Lipschitz functions $f$ is
$1$-Lipschitz for $\|\cdot\|_\infty$ ($\|w\|_1=1$), and it vanishes on the diagonal. On the support,
$|\langle w,x-c\rangle|\le\sigma\le\delta(x)$, and at $x+e$, $|\langle w,x+e-c\rangle|\le\sigma+\eps\le\delta(x)-\eps\le\delta(x+e)$;
so the clamp is inactive at both points and $\int f\,d\xi=\int(f(x+e)-f(x))\,d\mu=\eps M$. By (F1),
$\OT\ge\eps M$. The last inequality combines (a), (b) and \cref{thm:pyramid}. For the tent
$u=(1-\|x-c\|_\infty/\sigma)_+$ one partial derivative has modulus $1/\sigma$ and the other vanishes almost
everywhere on the support, of area $4\sigma^2$; the tent is continuous and vanishes on the edge of its
support, so $\bar u$ has no jump and $V(u)=4\sigma$, while $M=\frac43\sigma^2$.
\end{proof}

\subsection{Optimal placement}\label{app:placement}

We use the coordinates $(m,\delta)$ and landmarks $p$ with $r=\delta_p$, so that
$\varphi_p(x)=(\delta_p-|m_x-m_p|-|\delta_x-\delta_p|)_+$. Landmarks may have negative birth; only the
restriction of a hat to $T$ matters. Two cases describe when $\varphi_p(x)\ge\kappa\delta_x$:
\begin{equation}\label{eq:serve}
\delta_p\ge\delta_x:\ \ |m_x-m_p|\le(1-\kappa)\delta_x;\qquad
\delta_p<\delta_x:\ \ |m_x-m_p|\le2\delta_p-(1+\kappa)\delta_x .
\end{equation}

\begin{proof}[Proof of \cref{prop:stab}]
By~\eqref{eq:serve}, a landmark above $x$ serves it exactly when $m_p$ lies in the interval of $x$, at
any height, and a landmark below $x$ that serves it also has $m_p$ in that interval, since
$2\delta_p-(1+\kappa)\delta_x<(1-\kappa)\delta_x$. Raising every landmark of a solution to the height
$\max_X\delta_x$ therefore keeps it a solution, and solutions correspond to sets of points stabbing
all intervals. The sweep that repeatedly takes the smallest right endpoint among the intervals not
yet stabbed is optimal for interval stabbing.
\end{proof}

\begin{proof}[Proof of \cref{thm:pruned}]
(a) is \cref{lem:ladder}, whose proof uses only the two rungs around $\delta_x$ and the nearest
landmark on each; the picked landmark has height $h2^j\le\delta_x$ or $h2^{j+1}\le2\delta_x$.
(b) Let $Q$ be an optimal solution for $(\kappa^*,\lambda^*)$. Charge each picked landmark $p$ to a
landmark $q\in Q$ that serves a point $x$ that picked $p$. By~\eqref{eq:serve},
$\delta_x\in[\delta_q/\lambda^*,\,2\delta_q/(1+\kappa^*)]$ and $|m_x-m_q|\le(1-\kappa^*)\delta_x$. The
picked landmark has height $\eta\in(\delta_x/2,2\delta_x]$ and $|m_p-m_x|\le s\eta/2$. So the
landmarks charged to $q$ have heights in $(\delta_q/(2\lambda^*),\,4\delta_q/(1+\kappa^*)]$, an interval
that contains at most $\lfloor\log_2(8\lambda^*/(1+\kappa^*))\rfloor+1$ rung heights, and on a rung of
height $\eta$ they satisfy $|m_p-m_q|\le s\eta/2+(1-\kappa^*)\delta_x<\eta\,(s/2+2(1-\kappa^*))$, an
open interval of length $\eta\,(s+4(1-\kappa^*))$, which contains at most
$\lceil1+4(1-\kappa^*)/s\rceil\le\lfloor2+4(1-\kappa^*)/s\rfloor$ points spaced $s\eta$ apart.
\end{proof}

\begin{proof}[Proof of \cref{thm:ptas}]
\emph{Served sets are homothets.} Write a landmark as $p=(m_p,\delta_p)$ and put
$u=(m_p-m_x)/\delta_x$, $v=\delta_p/\delta_x$. By~\eqref{eq:serve}, $p$ serves $x$ iff
$v-|u|-|1-v|\ge\kappa$ and $v\le\lambda$. For $v\ge1$ this reads $|u|\le1-\kappa$; for $v<1$ it reads
$|u|\le2v-1-\kappa$, which needs $v\ge\frac{1+\kappa}2$. Hence the landmarks serving $x$ form
$S(x)=(m_x,0)+\delta_x S_0$ with
$S_0=\{(u,v):\ \tfrac{1+\kappa}2\le v\le\lambda,\ |u|\le\min\{1-\kappa,\,2v-1-\kappa\}\}$, a convex
pentagon (a triangle if $\lambda=1$) with nonempty interior, contained in $\{v>0\}$; every point of
$S(x)$ is an admissible landmark.

\emph{Finite candidates.} Let $V$ be the set of vertices of the polygons $S(x)$, $x\in X$, together
with the points where two non-parallel edges of two of them cross; $|V|=O(n^2)$ and $V$ is computed in
$O(n^2)$ time. Let $L$ be an optimal set of landmarks. For $p\in L$ let $F_p=\{x:p\in S(x)\}$ and
$Q_p=\bigcap_{x\in F_p}S(x)$, a compact convex polygon containing $p$. A vertex $q$ of $Q_p$ is either a
vertex of some $S(x)$ or lies in the relative interiors of two edges with different directions, on
whose lines $Q_p$ turns; in both cases $q\in V$, and $q\in S(x)$ for every $x\in F_p$. Replacing each
$p$ by such a $q$ gives an optimal solution inside $V$. So $\mathrm{opt}_{\kappa,\lambda}(X)$ is the
minimum number of points of $V$ that hit every $S(x)$.

\emph{Pseudo-disks.} Fix an interior point $c_0$ of $S_0$ and, for $r=(r_x)_{x\in X}$ with $r_x>0$, let
$S_r(x)=(m_x,0)+\delta_x\bigl(c_0+(1+r_x)(S_0-c_0)\bigr)\supseteq S(x)$. Since $V$ is finite and each
$S(x)$ is closed, $S_r(x)\cap V=S(x)\cap V$ for all small $r$. The line of an edge of $S_r(x)$ with
outer normal $\nu$ is at offset $\langle(m_x,0)+\delta_xc_0,\nu\rangle+\delta_x(1+r_x)h(\nu)$, with
$h(\nu)>0$ the support function of $S_0-c_0$; so two edges of $S_r(x)$ and $S_r(y)$ on one line, or a
vertex of one on the boundary of the other, satisfy a nontrivial affine equation in $(r_x,r_y)$.
For $r$ outside finitely many hyperplanes the $S_r(x)$ are homothets of a convex polygon in general
position, hence a family of pseudo-disks~\cite[Lemma~2]{BrimkovEtAl2014homothetic}, and they have
the same incidences with $V$ as the $S(x)$.

\emph{Local search.} Pseudo-disks are $2$-admissible, so the local search of~\cite{MustafaRay2010},
which only uses the incidences between $V$ and the ranges, returns a hitting set of size at most
$(1+\eps)$ times the minimum in time $O(n\,|V|^{O(1/\eps^2)})=n^{O(1/\eps^2)}$. Neither step depends on
$\kappa$ or $\lambda$ beyond the shape of $S_0$.
\end{proof}

\proofsfor{sec:detection}{which windows detect a difference}\label{app:detection}

\begin{proof}[Proof of \cref{thm:lap}]
\emph{Level.} Under the null hypothesis the $m+n$ diagrams are exchangeable, so the observed statistic is
uniformly ranked among its values over the permutation group (randomized ties, or the conservative $p$-value
$(1+\#\{\tau^\pi\ge\tau\})/(1+B)$ with $B$ random permutations), and the permutation test has level at most
$\alpha$ for every $m,n$~\cite{Hoeffding1952}; nothing is assumed about the coordinates.

\emph{The statistic.} Write $\sqrt ND=\sqrt N(\bar X'-\E X')-\sqrt N(\bar X-\E X)+\sqrt N\Delta_N$. The two centered
terms are independent; the second converges to $\mathcal N(0,\lambda'\Sigma)$ with $\lambda'=\lim N/m=1-\lambda$ by the
multivariate central limit theorem, the first to $\mathcal N(0,\lambda\Sigma)$ by the Lindeberg--Feller theorem for the
triangular array $P_B^{(N)}$, whose Lindeberg condition follows from the uniform $(2+\epsilon)$-th moments and whose
covariance converges to $\Sigma$. Hence $\sqrt ND\Rightarrow G+\eta$ with $G\sim\mathcal N(0,\Sigma)$, and
$\tau(\sqrt ND)\Rightarrow\tau(G+\eta)$ for $\tau_{\ell_1}$ and $\tau_2$ by continuous mapping; for the band the pooled standard
deviations $s_\omega$ converge in probability to $\sigma_\omega$ (the between-group part of the pooled variance is
$O(\|\Delta_N\|^2)=O(N^{-1})$), and Slutsky's lemma gives the same with $s_\omega$ replaced by $\sigma_\omega$
(coordinates with $\sigma_\omega=0$ are constant in the limit and dropped).

\emph{The critical value.} Condition on the pooled sample $Z_1,\dots,Z_{m+n}$. A random relabelling makes
$\sqrt ND^\pi$ a scaled difference of means of a sample drawn without replacement from the pooled sample, with
conditional mean $0$ and conditional covariance $\frac{m+n}{m+n-1}\hat\Sigma_{\rm pool}$ (as $N(\frac1m+\frac1n)=1$), which
converges to $\Sigma$ in probability, since $\hat\Sigma_{\rm pool}$ is the within-group covariance plus a between-group term
$\frac{mn}{(m+n)^2}\Delta_N\Delta_N^\top+o_P(1)$, which vanishes. The combinatorial central limit theorem (Hoeffding's,
in the multivariate form of~\cite{Romano1990}, whose Lindeberg-type condition holds in probability by the moment
assumptions) gives $\sqrt ND^\pi\Rightarrow\mathcal N(0,\Sigma)$ conditionally, in probability. The law of $\tau(G)$ is
continuous at $c_{1-\alpha}$ when $\Sigma\ne0$ ($\tau(G)$ is a norm, a maximum of absolute Gaussian coordinates, or a
Gaussian quadratic form, none with atoms at positive values), so the permutation quantile $\hat c_N$ converges in
probability to $c_{1-\alpha}$, and $\Pr(\tau(\sqrt ND)>\hat c_N)\to\Pr(\tau(G+\eta)>c_{1-\alpha})$.
\end{proof}

\begin{proof}[Proof of \cref{cor:snr}]
For $Y\sim\mathcal N(\eta,\sigma^2)$, $\E|Y|=\sigma\,\E|Z+\eta/\sigma|$, and for $z\ge0$
$\E|Z+z|=\int(z+u)\phi(u)du-2\int_{-\infty}^{-z}(z+u)\phi(u)du=z+2\bigl(\phi(z)-z\Phi(-z)\bigr)=z(2\Phi(z)-1)+2\phi(z)$,
an even function of $z$; subtracting $\E|Z|=2\phi(0)$ gives $e$, and summing over coordinates the mean shift.
Its expansions: $e(0)=e'(0)=0$, $e''(z)=2\phi(z)$, so $e(z)=\phi(0)z^2+O(z^4)=z^2/\sqrt{2\pi}+O(z^4)$; and
$2\Phi(z)-1\to1$, $\phi(z)\to0$ give $e(z)=|z|-2\phi(0)+o(1)$. For the variance, if $(U,V)$ is standard bivariate
normal with correlation $\rho$, $\E|UV|=\frac2\pi(\sqrt{1-\rho^2}+\rho\arcsin\rho)$, so
$\mathrm{Cov}(|U|,|V|)=h(\rho)$; $h(1)=\frac2\pi(\frac\pi2-1)=1-\frac2\pi$, and $\sqrt{1-\rho^2}=1-\frac{\rho^2}2-\frac{\rho^4}8+O(\rho^6)$,
$\rho\arcsin\rho=\rho^2+\frac{\rho^4}6+O(\rho^6)$ give $h(\rho)=\frac{\rho^2}\pi+\frac{\rho^4}{12\pi}+O(\rho^6)$. The power formula is the
normal approximation stated in the corollary, $\Pr(\tau(G+\eta)>c_{1-\alpha})$ with $\tau(G+\eta)$ and $\tau(G)$ normal
of equal variances and $c_{1-\alpha}=\E\tau(G)+z_{1-\alpha}\mathrm{sd}\,\tau(G)$.
\end{proof}

\begin{proof}[Proof of \cref{prop:boundary}]
Write $\|v\|=\sum_\omega w_\omega|v_\omega|=\sup_{\|a\|_\infty\le1}\sum_\omega a_\omega w_\omega v_\omega$. Then $\|G\|$ is the supremum of a
centered Gaussian process indexed by $a$ with maximal standard deviation $\sigma_*$, so by the Borell--TIS
inequality~\cite[Ch.~3]{LedouxTalagrand1991} $\Pr(\|G\|>\E\|G\|+u)\le e^{-u^2/(2\sigma_*^2)}$, and
$\E\|G\|=\sum_\omega w_\omega\sigma_\omega\E|Z|=\sqrt{2/\pi}\,\bar\sigma$. Hence $c_{1-\alpha}\le\E\|G\|+\sigma_*\sqrt{2\log(1/\alpha)}$, and by the
triangle inequality $\Pr(\|G+\eta\|>c_{1-\alpha})\ge\Pr(\|G\|<\|\eta\|-c_{1-\alpha})\ge1-\beta$ as soon as
$\|\eta\|-c_{1-\alpha}\ge\E\|G\|+\sigma_*\sqrt{2\log(1/\beta)}$, which the displayed condition implies. For TEMPLE,
$\sqrt N\|\Psi_w\xi_N\|_1\ge\sqrt N\rho^{M,H}_-(\OT(\mu_A,\mu_B^{(N)}))$ for every $N$ by \cref{thm:measures}, and the left side
converges to $\|\eta\|$; this is for the untruncated embedding, whose limit needs the $L_1$ central limit
theorem noted after \cref{thm:lap}.
\end{proof}

\begin{proof}[Proof of \cref{prop:matched}]
(a) With $a=h(W)$, $b=h(W')$, $s=\mu(W)$, $t=\mu(W')$, the Cauchy--Schwarz inequality
$(a+b)^2=\bigl(\frac a{\sqrt s}\sqrt s+\frac b{\sqrt t}\sqrt t\bigr)^2\le\bigl(\frac{a^2}s+\frac{b^2}t\bigr)(s+t)$ is the claim, with
equality if and only if $a/s=b/t$.
(b) The coordinates are independent with $\sigma_k^2=\mu(W_k)=\sigma^2$, so in \cref{cor:snr}
$\mathrm{Var}\,\tau(G)=\sum_kw^2\sigma^2h(1)=Kw^2\sigma^2(1-2/\pi)$ and the weak-signal numerator is
$\sum_kw\eta_k^2/(\sigma\sqrt{2\pi})$; their ratio is $\sum_k(\eta_k/\sigma)^2\big/\bigl(\sqrt{2\pi(1-2/\pi)}\sqrt K\bigr)=I/(c\sqrt K)$.
(c) Each window has $h(W_k)=r\mu(W_k)$, so $\mathrm{snr}_k^2=r^2\mu(W_k)$ and $I=r^2\mu(R)$, independent of $K$.
(d) A window of $J$ consecutive cells has $h(W)=r\,\mu(R)/L$ in absolute value for odd $J$ (the signs of $J-1$ cells
cancel in pairs) and $0$ for even $J$, and $\mu(W)=J\mu(R)/L$; so $\mathrm{snr}^2=r^2\mu(R)/(LJ)$, $I=(L/J)\,r^2\mu(R)/(LJ)=r^2\mu(R)/J^2$,
and by (b) with $K=L/J$, $S=r^2\mu(R)/(J^2c\sqrt{L/J})=r^2\mu(R)/(c\sqrt L\,J^{3/2})$.
For the coherence form, $|h(W)|=\theta_W|h|(W)$ by the definition of $\theta_W$.
\end{proof}

\begin{proof}[Proof of \cref{prop:pstar}]
(a) For positive definite $V$,
\[w^\top A=\langle V^{1/2}w,V^{-1/2}A\rangle\le(w^\top Vw)^{1/2}(A^\top V^{-1}A)^{1/2},\]
with equality
if and only if $w\propto V^{-1}A$; if this vector is nonnegative it is admissible, so it maximizes $S$ over $w\ge0$.
(b) For diagonal $V$, $w^*_b\propto A_b/V_{bb}=(a/v)\,r_b^{\gamma_A-\gamma_V}=(a/v)\,r_b^{p^*-1}$, and $S$ is invariant
under scaling of $w$.
(c) The upper gauge of \cref{thm:uniform} uses only $\sum_iw_i=1$ and $w_i\ge0$, both kept by $w^\varepsilon$. Its lower
gauge $\rho_-(t)=\inf_{s\ge t}\frac s{42}\min\{w_i:\ s/(32n)<2^i\le2s\}$ is nondecreasing in each $w_i$ and positively
homogeneous, and $w^\varepsilon\ge\varepsilon w^{\rm ref}$, so $\rho_-^{w^\varepsilon}\ge\varepsilon\rho_-^{w^{\rm ref}}$. For the power,
$A\ge0$ gives
$A^\top w^\varepsilon\ge(1-\varepsilon)A^\top w^*$, and the triangle inequality for the norm $\mathrm{sd}$ gives
$\mathrm{sd}(w^\varepsilon)\le(1-\varepsilon)\mathrm{sd}(w^*)+\varepsilon\,\mathrm{sd}(w^{\rm ref})$; divide.
\end{proof}

\begin{proof}[Proof of \cref{prop:select}]
(a) Conditionally on the pilots the selected member is fixed, and the permutation test with a fixed member has
level at most $\alpha$ under exchangeability of the evaluation data (proof of \cref{thm:lap}); integrate over the
pilots. (b) On the event $\max_j|\hat\beta_j-\beta_j|\le\varepsilon$, with $j^*$ a maximizer of $\beta$ and $\hat j$ of $\hat\beta$,
$\beta_{\hat j}\ge\hat\beta_{\hat j}-\varepsilon\ge\hat\beta_{j^*}-\varepsilon\ge\beta_{j^*}-2\varepsilon$; here $\beta_j$ is the power of member $j$
conditional on nothing but its own choice, which is legitimate because the evaluation data are independent of the
pilots.
\end{proof}

\begin{proof}[Proof of \cref{prop:aggregate}]
Let $\Pi$ be the set of permutations used (the identity and $B$ random ones), and for each $\pi\in\Pi$ let
$p_j^\pi$ be the $p$-value of member $j$ computed on the relabelled data against the same set, so that
$p_j=p_j^{\rm id}$. For each $j$ the values $p_j^\pi$, $\pi\in\Pi$, are ranks, so the uniform distribution on $\Pi$ puts mass at
most $u$ on $\{p_j^\pi\le u\}$ for every $u$; by the union bound it puts mass at most $\alpha$ on $\{\min_jp_j^\pi\le\alpha/m\}$,
hence $\hat c\ge\alpha/m$ (the resolution $1/(B+1)$ must be below $\alpha/m$). Under exchangeability the observed
$\min_jp_j$ is uniformly ranked among $\{\min_jp_j^\pi\}$, so the test has level at most $\alpha$, as in~\cite{Fromont2013}.
It rejects whenever some $p_j\le\alpha/m$, so its power is at least $\max_j\Pr(p_j\le\alpha/m)$, and by \cref{thm:lap} at
level $\alpha/m$ and the normal approximation of \cref{cor:snr} this tends to at least $\max_j\Phi(S_j-z_{1-\alpha/m})$.
\end{proof}

\apppart{Extensions}

\section{Other exponents}\label{sec:wp}

For $p>0$ let $\Pers_p(\mu)=\int\delta^p\,d\mu$, and for $1\le p<\infty$ let $\OTp(\mu,\nu)$ be the infimum of
$(\int\|x-y\|_\infty^p\,d\pi)^{1/p}$ over the plans of \cref{sec:prelim}; it is a metric on the
persistence measures with $\Pers_p<\infty$, equal to the $p$-Wasserstein distance on
diagrams for the ground metric $\|\cdot\|_\infty$~\cite{DivolLacombe2021}, and $\mathrm{OT}_\infty=\dB$ on diagrams. A ground
metric $\ell_q$ in place of $\ell_\infty$ changes every distance by a factor between $1$ and $2^{1/q}\le2$, and the bounds
below only in their constants. We write $M(\mu)=\mu(T)$ for the
mass, the number of points of a diagram. The exponent is a choice of the application: $p=2$ is the
geometry of Fr\'echet means and of the gradient-descent algorithm that computes them~\cite{Turner2014},
$p=1$ that of medians~\cite{Turner2020} and of the mean measures used here, and for every $p\ge1$ the diagram
map is $1$-Lipschitz from the cellwise $L^p$ norm of monotone functions on a finite cell complex to $W_p$ with
the $\ell_p$ ground metric~\cite[Thm.~4.6]{SkrabaTurner2020}, hence, up to the factor above, with ours.
This appendix states the bounds for other exponents summarized in \cref{sec:wpmain}. We begin by
comparing the distances.

\begin{proposition}[Comparing exponents]\label[proposition]{prop:exponents}
Let $1\le p\le q\le\infty$.
(a) For diagrams $A,B$, \ $W_q(A,B)\le W_p(A,B)\le(M(A)+M(B))^{1/p-1/q}\,W_q(A,B)$.
(b) For persistence measures of finite mass and $q<\infty$, $\OTp(\mu,\nu)\le(M(\mu)+M(\nu))^{1/p-1/q}\mathrm{OT}_q(\mu,\nu)$.
(c) If $D$ bounds $\delta$ on the supports of $\mu,\nu$ and the distance between any two of their
points, then $\mathrm{OT}_q(\mu,\nu)^q\le D^{q-p}\,\OTp(\mu,\nu)^p$ for $q<\infty$.
\end{proposition}
Part (a) with $q=\infty$ is the comparison behind~\cite[Prop.~3.1]{Mitra2021}, with the constant
explicit. Its first inequality fails for measures, where an atom of mass $t<1$ moved by $\eta$ has
$\OTp=t^{1/p}\eta>\OT=t\eta$; (c) replaces it there.

\paragraph*{Linear embeddings.} For diagrams the bounds of \cref{thm:two,thm:pyramid} pass to every
exponent through \cref{prop:exponents}.

\begin{theorem}[Every exponent, linear coordinates]\label{thm:wplinear}
Let $1\le p\le\infty$, let $A,B$ be diagrams in $\{\delta\le H\}$, $\xi=B-A$, and $n=M(A)+M(B)$.
(a) For the pyramid $\mathcal P(\rho_0,H)$,
\[\tfrac1{21}\Bigl(W_p(A,B)-2\!\int\!\min\{\delta,2\rho_0\}\,d|\xi|\Bigr)\ \le\ \|\Delta\|_{\mathcal P}
\ \le\ 4\,(I+1)\,n^{1-1/p}\,W_p(A,B).\]
(b) For every configuration with equal weights, with the quantities of \cref{def:hyp},
$\|\Phi(B)-\Phi(A)\|_2$ is at least $\frac{\theta\kappa}{K}\bigl(W_p(A,B)-T_\xi(h_0)\bigr)$ and at most
$n^{1-1/p}\,W_p(A,B)$.
\end{theorem}
At $p=\infty$ the upper bound reads $n\,\dB$, the form of the bottleneck certificate. The lower
bounds are weak for $p>1$: in the example above $W_p$ is smaller than $\OT$ by $n^{1-1/p}$, and at
$p=\infty$ the remainder is below $\dB$ when $\rho_0<\dB/(4n)$. The upper factor is forced.

The factor $n^{1-1/p}$ on the upper side is forced (\cref{prop:forced}). Below $p=1$ the situation
reverses.

\begin{proposition}[Exponents at most one]\label[proposition]{prop:snowflake}
Let $0<\beta\le1$, let $\mu,\nu$ be persistence measures with $\Pers_\beta<\infty$, let
$\Phi^{(\beta)}_k(\mu)=\int\varphi_k^\beta\,d\mu$, and let
$\mathrm{C}_\beta(\mu,\nu)=\inf_\pi\int\|x-y\|_\infty^\beta\,d\pi$ over the plans of \cref{sec:prelim}. Then
$|\Phi^{(\beta)}_k(\mu)-\Phi^{(\beta)}_k(\nu)|\le\mathrm C_\beta(\mu,\nu)$ for every $k$, and
$\sum_k|\Phi^{(\beta)}_k(\mu)-\Phi^{(\beta)}_k(\nu)|\le2\ell\,\mathrm C_\beta(\mu,\nu)$ if every point lies in at most $\ell$
balls.
\end{proposition}
The cost $\mathrm C_\beta$ is $W_1$ for the metric $\|x-y\|^\beta$, larger than $\OT$ for small
displacements, so this is weaker stability, with no lower bound; the hypothesis $\Pers_\beta<\infty$
is needed, and window counts, $\beta=0$, are covered by no such bound. For $p>1$ the factor
$n^{1-1/p}$ can be kept out of one side between measures, with the scale-weighted norm
$\|\Delta\|_{\mathcal P,p}=\sum_{\varphi\in\mathcal P}r(\varphi)^{p-1}\bigl|\int\varphi\,d\xi\bigr|$, $r(\varphi)$ the radius.

\begin{theorem}[Transport from the coordinates, for measures]\label{thm:wpmeasure}
Let $1\le p<\infty$, let $\mu,\nu$ be persistence measures in $\{\delta\le H\}$ with
$\Pers_p<\infty$, and $\xi=\nu-\mu$. Then
\[\OTp(\mu,\nu)\ \le\ A_p\,\|\Delta\|_{\mathcal P,p}^{1/p}
+3\cdot2^{1-1/p}\Bigl(\int\min\{\delta,2\rho_0\}^p\,d|\xi|\Bigr)^{1/p},\qquad
A_p=8\,(1+6\cdot2^{p-1})^{1/p},\]
and $\|\Delta\|_{\mathcal P,p}$ is at most $4\sum_{i=0}^I\rho_i^{p-1}\,\OT(\mu,\nu)$ and, for $p>1$, at most
\[\frac{4(2H)^{p-1}}{1-2^{1-p}}\,(M(\mu)+M(\nu))^{1-1/p}\,\OTp(\mu,\nu).\]
\end{theorem}
The first inequality is the dyadic bound of empirical-measure
theory~\cite{Dereich2013,FournierGuillin2015,WeedBach2019}, in a version
of~\cite[Lemma~4]{DivolLacombe2021quant} for persistence measures; what is new is the partition of
unity by hats, which reads the bound off the coordinates (\cref{app:wp}). Its two sides scale alike
in the mass, so no number of points appears; the second inequality carries a mass factor, so the
two are not a distortion bound.

\paragraph*{Pooled coordinates.} For stability in $W_p$ without a bound on the number of points,
as gradient methods need, the sum over the points is replaced by an $\ell_p$ norm: for $1\le p\le\infty$
\[F^{(p)}_k(\mu)=\Bigl(\int\varphi_k^p\,d\mu\Bigr)^{1/p},\qquad F^{(\infty)}_k(A)=\max_{x\in A}\varphi_k(x),\]
so $F^{(1)}$ is the unweighted embedding and $F^{(\infty)}$ max-pooling.

\begin{theorem}[Pooled coordinates are stable]\label{thm:pooled}
Let $1\le p\le\infty$ and let $\ell$ bound the number of balls of the configuration that contain a
point. For persistence measures with $\Pers_p<\infty$ (diagrams if $p=\infty$),
$|F^{(p)}_k(\mu)-F^{(p)}_k(\nu)|\le\OTp(\mu,\nu)$ for every $k$, and
$\|F^{(p)}(\mu)-F^{(p)}(\nu)\|_p\le(2\ell)^{1/p}\,\OTp(\mu,\nu)$.
\end{theorem}
The $p$-sum is the pooled counterpart of the landmarks of~\cite{Mitra2024,MajhiMitraVirk-coarse}, which
are whole diagrams with $n$ points: it is stable in $W_p$ for every $n$ because $W_p$ is itself a
$p$-sum of displacements, but it reads the points one at a time, so unlike a tent on the space of
diagrams it cannot see a change of multiplicity.
Neither the summed nor the pooled coordinates have both bounds free of $n$ for $p>1$: if $A_n$ is $n$ copies of a point
$x$ and $B_n$ is $n+1$ copies, then $W_p(A_n,B_n)=\delta(x)$, while
$\|F^{(p)}(B_n)-F^{(p)}(A_n)\|_p\le\ell^{1/p}\,\delta(x)\,n^{1/p-1}/p\to0$. We do not know whether a map into Hilbert space,
necessarily nonlinear by \cref{prop:forced}, can have both for some $1<p\le2$; for $p>2$ none
exists~\cite{Wagner2021}. Every bound so far compares two
diagrams or measures through per-diagram coordinates, so it holds on each slice of a slice stack,
with no admissible scale per slice (\cref{prop:wpstack}, \cref{sec:slices}).

\subsection{Proofs}\label{app:wp}

\begin{proof}[Proof of \cref{prop:exponents}]
(a) An optimal matching for $W_q$ is a bijection after appending copies of the diagonal, with at
most $n=M(A)+M(B)$ pairs not both on the diagonal; let $c\in\R^n$ be their costs, so
$W_q=\|c\|_q$. Then $W_p\le\|c\|_p\le n^{1/p-1/q}\|c\|_q$. Conversely, with the costs $c'$ of an
optimal matching for $W_p$, $W_q\le\|c'\|_q\le\|c'\|_p=W_p$.
(b) Let $\pi$ be a plan for $\mathrm{OT}_q$ and $\pi'$ its restriction to pairs not both on $\diag$.
Every such pair has a coordinate in $T$, so $\pi'$ has mass at most $M(\mu)+M(\nu)$, and by
H\"older's inequality $\int d^p\,d\pi'\le\pi'(\cdot)^{1-p/q}(\int d^q\,d\pi')^{p/q}$; take the infimum
over $\pi$. (c) An optimal plan for $\OTp$ moves mass between points of the supports, or between a
point and its nearest point of the diagonal, so every cost is at most $D$ and
$\int d^q\,d\pi\le D^{q-p}\int d^p\,d\pi$.
\end{proof}

\begin{proof}[Proof of \cref{thm:wplinear}]
(a) By \cref{prop:exponents}(a), $W_p\le W_1$, so the left inequality follows from that of
\cref{thm:pyramid}; and $\|\Delta\|_{\mathcal P}\le4(I+1)W_1\le4(I+1)n^{1-1/p}W_p$. (b) The same two
inequalities with \cref{thm:two}, using $W_p\le W_1=\OT\le\nxi$.
\end{proof}

\begin{proof}[Proof of \cref{prop:forced}(a)]
Write $g(x)=\Gamma(\{x\})$; additivity gives $\Gamma(\emptyset)=0$ and $\Gamma(nA)=n\Gamma(A)$, where $nA$
repeats every point $n$ times. First claim of (a): for $x,y\in T$ the diagrams $n\{x\}$ and $n\{y\}$ have $n$
points and $W_p\le n^{1/p}\|x-y\|_\infty$, so
$n\|g(x)-g(y)\|\le C(n)\,n^{1/p}\|x-y\|_\infty$ and $C(n)\ge L\,n^{1-1/p}$; with an upper gauge in place of
$C(n)$, $n\|g(x)-g(y)\|\le\rho_+(n^{1/p}\|x-y\|_\infty)$, which is the gauge form. If $L=0$ then $g$ is
constant, and $\|g(x)\|=\|\Gamma(\{x\})-\Gamma(\emptyset)\|\le C(1)\,\delta(x)$ tends to $0$ at the
diagonal (if $C(1)=\infty$ there is nothing to prove), so $g=0$ and $\Gamma=0$ by additivity.
Second claim of (a): let $\omega$ be a modulus of continuity, nondecreasing, with $\omega(t_0)<\infty$ for some
$t_0>0$. Let $\|x-y\|_\infty\le t_0/2$, divide the segment from $x$ to $y$, which lies in $T$, into
$k$ equal steps $z_0,\dots,z_k$, and let $n=\lceil k^p\rceil$, so that $1\le n^{1/p}/k\le2$ (for $p=\infty$ let
$n=k^2$ and read $n^{1/p}$ as $1$; the bounds below hold with $k\,\omega(t_0)/n=\omega(t_0)/k$). Then
$n\|g(z_i)-g(z_{i+1})\|\le\omega(n^{1/p}\|x-y\|_\infty/k)\le\omega(t_0)$, and summing over the steps
$\|g(x)-g(y)\|\le k\,\omega(t_0)/n\le k^{1-p}\omega(t_0)$, which tends to $0$ as $k\to\infty$. So $g$
is locally constant, hence constant on $T$, and $\|g(x)\|\le\omega(\delta(x))\to0$ at the diagonal.
\end{proof}

\begin{proof}[Proof of \cref{prop:snowflake}]
For $0<\beta\le1$ and $a,b\ge0$, $|a^\beta-b^\beta|\le|a-b|^\beta$, so $\varphi_k^\beta$ satisfies
$|\varphi_k(x)^\beta-\varphi_k(y)^\beta|\le\|x-y\|^\beta$, and $\varphi_k^\beta\le\delta^\beta$, the cost of sending a point to
the diagonal. For a plan $\pi$ between $\mu$ and $\nu$,
$\Phi^{(\beta)}_k(\nu)-\Phi^{(\beta)}_k(\mu)=\int(\varphi_k(y)^\beta-\varphi_k(x)^\beta)\,d\pi\le\int\|x-y\|^\beta\,d\pi$, with
$\varphi_k=0$ on the diagonal; take the infimum over $\pi$. For the sum, at most $2\ell$ of the terms
$|\varphi_k(x)^\beta-\varphi_k(y)^\beta|$ are non-zero for each pair.
\end{proof}

\begin{proof}[Proof of \cref{thm:pooled}]
Extend $\varphi_k$ by $0$ to $\diag$. For a plan $\pi$ between $\mu$ and $\nu$,
$F^{(p)}_k(\mu)=\|\varphi_k(x)\|_{L^p(\pi)}$ and $F^{(p)}_k(\nu)=\|\varphi_k(y)\|_{L^p(\pi)}$, since
the mass sent to or taken from the diagonal contributes $0$. By Minkowski's inequality and the
Lipschitz property,
$|F^{(p)}_k(\mu)-F^{(p)}_k(\nu)|\le\|\varphi_k(x)-\varphi_k(y)\|_{L^p(\pi)}\le(\int\|x-y\|^p\,d\pi)^{1/p}$;
take the infimum over $\pi$. For the vector, raise to the power $p$ and sum over $k$ inside the
integral: for every pair $(x,y)$ at most $2\ell$ of the terms $|\varphi_k(x)-\varphi_k(y)|^p$ are non-zero,
and each is at most $\|x-y\|^p$. For $p=\infty$ use a matching and the maximum in place of the
integral.
\end{proof}

\begin{proof}[Proof of \cref{thm:wpmeasure}]
We use the notation of \cref{app:pyramid}: $r_j=2\rho_02^j$ for $0\le j\le J=I-1$, so $r_J\ge H$, the
triangulations $\mathcal T_{r_j}$ and the nodal functions $N^j_q$. We work in the half-plane
$\{d>b\}$; for measures on $T$ the distance $\OTp$ is the same there, since an optimal plan sends
mass to the nearest point of the diagonal, whose coordinates are non-negative.

\emph{Reduction.} Let $\gamma=\mu-\xi^-=\nu-\xi^+\ge0$. A plan between $\xi^+$ and $\xi^-$, together with
the identity on $\gamma$, is a plan between $\nu$ and $\mu$ of the same cost, so
$\OTp(\mu,\nu)\le\OTp(\xi^+,\xi^-)$.

\emph{Active nodes.} Call a node $q$ of $\mathcal T_{r_j}$ \emph{active} if $\delta(q)\ge2r_j$. By
\cref{lem:nodal}(a) its nodal function is a combination of hats of $\mathcal P$: its own hat, of
radius $r_j$, and those of the adjacent centers, of radius $r_j/2$, which have
$\delta\ge2r_j-r_j/2\ge r_j/2$; for a center, $N^j_q=\frac2{r_j}\varphi_{q,r_j/2}$. The nodal
functions of $\mathcal T_{r_j}$ are a partition of unity, the support of $N^j_q$ lies within
$\ell_\infty$-distance $r_j$ of $q$, and by \cref{lem:nodal}(b)
$N^{j+1}_q=\sum_{q'}N^{j+1}_q(q')\,N^j_{q'}$ over the nodes $q'$ of $\mathcal T_{r_j}$, with
non-negative coefficients that sum to $1$ over $q$ for each $q'$. If $q$ is active at level $j+1$ and
$N^{j+1}_q(q')>0$, then $\|q-q'\|_\infty<r_{j+1}$ and $\delta(q')>2r_{j+1}-r_{j+1}=2r_j$: only active
nodes of level $j$ feed an active node of level $j+1$.

\emph{Quantization.} For a measure $\alpha$ on $T$ let $Q\alpha=\sum_q(\int N^0_q\,d\alpha)\,\delta_q$
over the active nodes of level $0$. The plan that moves the fraction $N^0_q(x)$ of the mass at $x$ to
$q$ when $q$ is active, and to the diagonal otherwise, has cost at most $3^p\min\{\delta(x),r_0\}^p$
per unit mass: if $x$ has an active vertex then $\delta(x)\ge r_0$, the moves to active vertices
cost at most $r_0^p$, and an inactive vertex has $\delta<2r_0$, so $\delta(x)<3r_0$; if $x$ has none,
its mass goes to the diagonal at cost $\delta(x)^p$, and $\delta(x)<2r_0$ because $\delta$ is affine on
the triangle. Hence
$\OTp(\alpha,Q\alpha)\le3(\int\min\{\delta,2\rho_0\}^p\,d\alpha)^{1/p}$.

\emph{Transport up the hierarchy.} Let $a_j(q)=\int N^j_q\,d\xi^+$ and $b_j(q)=\int N^j_q\,d\xi^-$ for
the active nodes $q$ of level $j$, and $D_j=\sum_q|a_j(q)-b_j(q)|$. We build a plan between $Q\xi^+$
and $Q\xi^-$. At level $0$ match $\min\{a_0(q),b_0(q)\}$ at each node at no cost. The unmatched mass
$(a_j-b_j)^\pm$ at an active node $q'$ is split among the nodes $q$ of level $j+1$ in the proportions
$N^{j+1}_q(q')$; the part that reaches an inactive node is sent to the diagonal, and at each active
node the arriving masses of the two signs are matched as far as possible. By the nesting identity
the arriving masses differ by $a_{j+1}-b_{j+1}$, so the unmatched mass at level $j+1$ is again
$(a_{j+1}-b_{j+1})^\pm$; at level $J$ it is sent to the diagonal. A unit of mass that has reached
level $j$ lies within $\sum_{i\le j}r_i<2r_j$ of the node where it started, so a matched pair costs at
most $(4r_j)^p$ per unit; a unit sent to the diagonal at an inactive node $q$ of level $j$ can go
there directly from its starting node, at distance at most $2r_j+\delta(q)<4r_j$, and at level $J$
the starting node has $\delta\le H+r_0\le2r_J$. The mass handled at level $j+1$ is at most $D_j$, so
\[\OTp(Q\xi^+,Q\xi^-)^p\le\sum_{j=0}^{J}(8r_j)^pD_j.\]

\emph{Back to the hats.} By the expansion of the active nodal functions,
$r_j^pD_j\le r_j^{p-1}\bigl(S_j+6S'_j\bigr)$, where $S_j$ is the sum of $|\int\varphi\,d\xi|$ over the
hats of radius $r_j=\rho_{j+1}$ at active lattice nodes and $S'_j$ over the hats of radius
$r_j/2=\rho_j$ at the centers of $\mathcal T_{r_j}$ that appear; a center hat appears once on its own,
with coefficient $2$, and in at most four lattice expansions. A hat of $\mathcal P$ of radius $\rho_i$
appears with weight at most $\rho_i^{p-1}$ as a lattice hat at level $i-1$ and $6(2\rho_i)^{p-1}$ as a
center hat at level $i$, so
$\sum_j(8r_j)^pD_j\le8^p(1+6\cdot2^{p-1})\,\|\Delta\|_{\mathcal P,p}$. The triangle inequality, with
$a^{1/p}+b^{1/p}\le2^{1-1/p}(a+b)^{1/p}$ for the two quantization terms, gives the bound.

\emph{Upper bound.} At most four balls of one level contain a point, so for signs $s_\varphi$ the
function $\frac14\sum_{\varphi\in\mathcal P_i}s_\varphi\varphi$ is $1$-Lipschitz and vanishes on the
diagonal, and (F1) gives $\sum_{\varphi\in\mathcal P_i}|\int\varphi\,d\xi|\le4\,\OT(\mu,\nu)$. Multiply
by $\rho_i^{p-1}$ and sum; $\sum_{i\le I}\rho_i^{p-1}\le\rho_I^{p-1}/(1-2^{1-p})$ with $\rho_I<2H$,
and \cref{prop:exponents}(b) gives the last form.
\end{proof}

\subsection{Choosing the exponent from pilots}\label{app:choosep}

\paragraph*{The prediction.} Let $A$ and $B$ be the pilot coordinates of the two groups for one
exponent (in the earlier design $200$ and $40$ diagrams, those that set the scales of its band), restricted
to the coordinates the test uses, and $s_k$ the standard deviation of coordinate $k$ in $A$. Split $B$ in
halves, let $d_k^{(1)},d_k^{(2)}$ be the standardized differences of each half from $A$, and
$\hat d_k^2=\max\{d_k^{(1)}d_k^{(2)}-1/|A|,0\}$, which is unbiased for $d_k^2$ up to the floor; it reduces
the winner's curse of the largest effect but does not remove it (with all $d_k=0$ and $500$
coordinates the largest $\hat d_k^2$ is about $0.3$). In the design with $n$ diagrams per group and prevalence $q$, coordinate
$k$ of the band has mean $\mu_k=q\,\hat d_k\sqrt{n/2}$ on the pilot scale, and, since the bootstrap
resamples the mixed group, spread $\sigma_k=(1+q(1-q)\hat d_k^2/2)^{1/2}$. Treating the coordinates as
independent, which overlapping windows are not, the critical value $c$ solves $\prod_k\Pr(|N(0,\sigma_k^2)|<c)=1-\alpha$ and the predicted
power is $1-\prod_k\Pr(|N(\mu_k,\sigma_k^2)|<c)$. The quadratic test is unstudentized, $T=\frac n2\|\bar
x_B-\bar x_A\|^2$, with null law $\sum_ig_iZ_i^2$ for the eigenvalues $g_i$ of the pilot covariance; under
the alternative $T=\sum_ig_i(Z_i+\eta_i)^2$ with $\eta=\sqrt{n/2}\,q\,U^\top\hat\Delta/\sqrt g$, where
$\hat\Delta$ is the pilot mean difference shrunk so that $\|\hat\Delta\|^2$ is unbiased. Both are closed
form up to one root and a simulation of weighted chi-squares, the latter as in the test itself
(\texttt{code/closed\_form.py}).

\begin{table}[h]
\centering\scriptsize\setlength{\tabcolsep}{2.2pt}
\begin{tabular}{llcccccc}
\toprule
 & & \multicolumn{3}{c}{halos} & \multicolumn{3}{c}{orbits, $4.0$ against} \\
\cmidrule(lr){3-5}\cmidrule(lr){6-8}
landmarks & $\beta$ & $f_{\rm NL}$ & $\Omega_m$ & $\sigma_8$ & $4.1$ & $4.3$ & $3.5$ \\
\midrule
ladder, $s{=}1$ & $0$ & $0.53$ ($0.48$) & $\mathbf{0.26}$ ($\mathbf{0.66}$) & $\mathbf{0.99}$ ($\mathbf{1.00}$) & $\mathbf{0.11}$ ($0.16$) & $0.14$ ($0.22$) & $0.05$ ($\mathbf{0.11}$) \\
 & $\frac12$ & $\mathbf{0.55}$ ($\mathbf{0.60}$) & $0.20$ ($0.57$) & $1.00$ ($0.99$) & $0.08$ ($\mathbf{0.09}$) & $0.13$ ($\mathbf{0.26}$) & $0.04$ ($0.12$) \\
 & $1$ & $0.52$ ($0.53$) & $0.22$ ($0.38$) & $0.97$ ($1.00$) & $0.06$ ($0.07$) & $0.08$ ($0.35$) & $0.03$ ($0.12$) \\
 & $2$ & $0.34$ ($0.42$) & $0.07$ ($0.10$) & $0.96$ ($0.96$) & $0.02$ ($0.12$) & $\mathbf{0.04}$ ($0.32$) & $\mathbf{0.00}$ ($0.11$) \\
\midrule
pruned ladder & $0$ & $0.48$ ($0.51$) & $\mathbf{0.41}$ ($\mathbf{0.68}$) & $\mathbf{0.97}$ ($\mathbf{1.00}$) & $0.29$ ($0.12$) & $0.38$ ($0.23$) & $0.02$ ($0.12$) \\
 & $\frac12$ & $\mathbf{0.62}$ ($0.67$) & $0.35$ ($0.61$) & $0.96$ ($0.98$) & $\mathbf{0.67}$ ($0.15$) & $\mathbf{0.64}$ ($\mathbf{0.24}$) & $0.01$ ($0.11$) \\
 & $1$ & $0.47$ ($\mathbf{0.58}$) & $0.09$ ($0.33$) & $0.97$ ($1.00$) & $0.73$ ($0.25$) & $0.53$ ($0.16$) & $0.06$ ($0.14$) \\
 & $2$ & $0.13$ ($0.45$) & $0.07$ ($0.15$) & $0.69$ ($0.95$) & $0.39$ ($\mathbf{0.86}$) & $0.36$ ($0.57$) & $\mathbf{0.16}$ ($\mathbf{0.14}$) \\
\midrule
pyramid & $0$ & $0.57$ ($0.63$) & $\mathbf{0.34}$ ($\mathbf{0.67}$) & $\mathbf{0.99}$ ($\mathbf{0.99}$) & $0.19$ ($0.12$) & $\mathbf{0.25}$ ($0.24$) & $0.05$ ($\mathbf{0.06}$) \\
 & $\frac12$ & $\mathbf{0.66}$ ($0.66$) & $0.26$ ($0.71$) & $1.00$ ($0.99$) & $\mathbf{0.25}$ ($0.16$) & $0.28$ ($0.24$) & $0.11$ ($0.10$) \\
 & $1$ & $0.59$ ($0.65$) & $0.20$ ($0.49$) & $0.99$ ($1.00$) & $0.23$ ($\mathbf{0.23}$) & $0.15$ ($\mathbf{0.23}$) & $0.05$ ($0.12$) \\
 & $2$ & $0.43$ ($\mathbf{0.82}$) & $0.08$ ($0.23$) & $0.91$ ($0.99$) & $0.07$ ($0.27$) & $0.14$ ($0.25$) & $\mathbf{0.05}$ ($0.08$) \\
\bottomrule
\end{tabular}

\caption{Power at half prevalence for every exponent run, band and quadratic test in parentheses;
bold: the exponent $\hat\beta$ chosen from the pilot diagrams for that test.}\label{tab:pfull}
\end{table}

\paragraph*{A synthetic family.} Clouds of $390$ points in the plane: a loop of radius $1$ ($200$
points, radial noise $0.04$), a small loop of radius $0.25$ beside it ($40$ points) and $150$ uniform
clutter points outside both; alpha complex, degrees $0$ and $1$. Three contrasts: the small loop's
radius ($0.25$ against $0.29$: one moderately persistent point moves over a floor of short-lived ones),
the clutter ($150$ against $165$ points: only short-lived points change) and the noise of the large
loop ($0.04$ against $0.045$). Same design and tests as above, exponents $\beta\in\{0,\frac12,1,2,3\}$, the pyramid
occupied by about one pilot point per window. \Cref{tab:synth} gives $\hat\beta$ and the power it
attains against the best exponent. The choice is right where the windows hold many points; it fails
for the pyramid on the loop contrast, where one window holds the single signal point and the normal
approximation behind the prediction does not hold.

\begin{table}[h]
\centering\scriptsize\setlength{\tabcolsep}{3pt}
\begin{tabular}{llccccccc}
\toprule
 & & \multicolumn{3}{c}{band} & \multicolumn{3}{c}{quadratic test} \\
\cmidrule(lr){3-5}\cmidrule(lr){6-8}
contrast & landmarks & $\hat\beta$ & at $\hat\beta$ & best ($\beta$) & $\hat\beta$ & at $\hat\beta$ & best ($\beta$) \\
\midrule
loop & pruned ladder & $3$ & $0.20$ & $0.20$ ($3$) & $0.5$ & $0.11$ & $0.14$ ($2$) \\
loop & pyramid & $3$ & $0.18$ & $0.43$ ($1$) & $0$ & $0.03$ & $0.18$ ($2$) \\
clutter & pruned ladder & $0$ & $0.27$ & $0.27$ ($0$) & $0.5$ & $0.62$ & $0.62$ ($0.5$) \\
clutter & pyramid & $0$ & $0.21$ & $0.22$ ($0.5$) & $0.5$ & $0.54$ & $0.54$ ($0.5$) \\
noise & pruned ladder & $0.5$ & $0.11$ & $0.11$ ($0.5$) & $3$ & $0.24$ & $0.24$ ($3$) \\
noise & pyramid & $0.5$ & $0.10$ & $0.10$ ($0.5$) & $3$ & $0.22$ & $0.22$ ($3$) \\
\bottomrule
\end{tabular}

\caption{The synthetic family: exponent chosen from the pilot clouds, power at half prevalence at
that exponent, and the best power over $\beta\in\{0,\frac12,1,2,3\}$.}\label{tab:synth}
\end{table}

\section{Cuts by level}\label{sec:cuts}

Implementations of landmark embeddings keep the $n$ most persistent points of a diagram to bound
$N$~\cite{PaperII,Majhi2026-complex}. That truncation is not continuous, and
\cite{Majhi2026-complex} leaves a continuous alternative open. \Cref{prop:upper} needs no
truncation, but where a budget is wanted for cost, a cut by level has what a cut by rank lacks.
Let $D_{\ge\eps}$ be the points of $D$ with $\delta\ge\eps$, and let $S_\eps D$ be $D$ with every
point moved to $(b+\eps,d-\eps)$ and the points with $\delta\le\eps$ deleted.

\begin{proposition}\label[proposition]{prop:cut}
(a) $\|\Phi(D)-\Phi(D_{\ge\eps})\|_2\le\sum_{x\in D,\,\delta(x)<\eps}\delta(x)$.
(b) $S_\eps$ is $1$-Lipschitz for $\OT$, for every $p$-Wasserstein distance and for $\dB$; $S_\eps D$
has at most $\Pers(D)/\eps$ points; and $\OT(D,S_\eps D)=\sum_x\min\{\delta(x),\eps\}$.
\end{proposition}
\begin{proof}
(a) Send the deleted points to the diagonal and apply \cref{prop:upper}. (b) Keep a matching
between $D$ and $D'$ after the shift. A matched pair that survives keeps its distance. If $x$
survives and $y$ does not, send the shifted $x$ to the diagonal at cost
$\delta(x)-\eps\le\delta(x)-\delta(y)\le\|x-y\|_\infty$. A point matched to the diagonal now costs
$\delta(x)-\eps$ or nothing. Surviving points have $\delta>\eps$, which gives the count. The plan
that moves each point by $\eps$ or deletes it costs $\sum_x\min\{\delta(x),\eps\}$, and this is
optimal because it equals $\Pers(D)-\Pers(S_\eps D)$ and $\delta$ is a test function in (F1).
\end{proof}
So on $\{\Pers\le P\}$ the bottleneck statements of~\cite{PaperII} apply to $S_\eps D$ with
$N=P/\eps$: a bound on total persistence replaces a bound on the number of points.

\section{Slice stacks of multiparameter modules}\label{sec:slices}

For a persistence module $\mathcal M$ over $\R^2$ and a finite net of lines $\ell_1,\dots,\ell_S$ of
positive slope with weights $\omega_s$, the slice-stack embedding of~\cite{Majhi2026-complex} is
$\Psi(\mathcal M)=(\omega_s\Phi^{(s)}(\mathcal M|_{\ell_s}))_{s=1}^S$, the stack of landmark embeddings of the barcodes
of the restrictions, each with its own configuration. With $\omega_s$ the smaller direction cosine
of $\ell_s$, the sliced matching distance $\max_s\omega_s\dB(\mathcal M|_{\ell_s},\mathcal M'|_{\ell_s})$ is a lower
bound for the interleaving distance~\cite{Lesnick2015,Cerri2013betti,Landi2018}, and~\cite{Majhi2026-complex}
proves $\|\Psi(\mathcal M)-\Psi(\mathcal M')\|_2\le\sqrt S\,N$ times it, with a lower bound on a single witnessing
slice under admissibility at the \emph{realized scale} $\tau/\omega_s$.

Write $\mu_s$ for the persistence measure of the barcode on $\ell_s$, or its mean over a population,
$\xi_s=\nu_s-\mu_s$, and $\OT^S(\mu,\nu)=(\sum_s\omega_s^2\OT(\mu_s,\nu_s)^2)^{1/2}$.

\begin{proposition}\label[proposition]{prop:stack}
(a) $\|\Psi(\nu)-\Psi(\mu)\|_2\le\OT^S(\mu,\nu)\le(\sum_s\omega_s^2\|\xi_s\|_\delta^2)^{1/2}$.
(b) If coordinate $(s,k)$ differs then $\xi_s$ is not zero on $B(p_{s,k},r_{s,k})$.
(c) If every per-slice configuration has equal weights, with quantities
$K_s,\kappa_s,\theta_s,h_{0,s}$ of \cref{def:hyp} for $\xi_s$, then
$\|\Psi(\nu)-\Psi(\mu)\|_2\ge\min_s\frac{\theta_s\kappa_s}{K_s}\cdot
\bigl(\sum_s\omega_s^2(\|\xi_s\|_\delta-T_{\xi_s}(h_{0,s}))_+^2\bigr)^{1/2}$.
\end{proposition}
\begin{proof}
Apply \cref{prop:upper,prop:where} and \cref{thm:two} to each block, multiply by $\omega_s$, square
and sum.
\end{proof}

Three differences from the bottleneck statements matter in practice. The constant $\sqrt S\,N$
becomes $1$. The lower bound adds the slices up and needs no witnessing slice, whose
identification costs $S$ bottleneck distances. And the hypotheses have no scale: rescaling a slice
rescales $h_0$ and leaves $\kappa$, $\theta$, $o$ of a ladder unchanged. In~\cite{Majhi2026-complex}
admissibility at the realized scale $\tau/\omega_s$ makes slices far from the diagonal expensive,
and a near-diagonal fan is shown to be the cheapest admissible net. That argument has no
counterpart here, so the net can be chosen for the data. A line parallel to an axis has $\omega=0$
and is outside the family of lines of positive slope; it is the one-parameter filtration at a
fixed threshold of the other parameter. \Cref{prop:stack} holds for a net of such lines with any
positive weights, as a statement about those filtrations; what is lost is the relation to the
interleaving distance. We do not know which distance on modules $\OT^S$ should be compared with for
lines of positive slope: for $\OT$ on a slice the argument that bounds $\omega_s\dB$ by the
interleaving distance costs a factor of the number of bars, and a Wasserstein-type distance on
modules~\cite{BjerkevikLesnick2021} may be the right object.

\subsection*{Every exponent, through the slice stack}\label{sec:wpslices}

The slice stack of~\cite{Majhi2026-complex} embeds a two-parameter module by stacking the landmark
embeddings of its restrictions to a net of lines (\cref{sec:slices}), with the bottleneck
certificate on each slice. Write $\mu_s,\nu_s$ for the persistence measures of the two
barcodes on slice $s$ (or their means over populations), $\xi_s=\nu_s-\mu_s$, $n_s$ for the number of
bars of the two barcodes together, $\omega_s$ for the weight of the slice, and
\[\OTp^S(\mu,\nu)=\Bigl(\sum_s\omega_s^2\,\OTp(\mu_s,\nu_s)^2\Bigr)^{1/2}.\]

\begin{proposition}[Slice stacks, every exponent]\label[proposition]{prop:wpstack}
Let $1\le p\le\infty$.
(a) For barcodes with finite bars in $T$, $\|\Psi(\mathcal M')-\Psi(\mathcal M)\|_2\le\max_sn_s^{1-1/p}\,\OTp^S(\mu,\nu)$; there is no factor at
$p=1$, and at $p=\infty$ the bound has the form of the bound of~\cite{Majhi2026-complex} by the
sliced matching distance.
(b) With the pyramid on every slice,
$\sum_s\omega_s\|\Delta_s\|_{\mathcal P}\ge\frac1{21}\sum_s\omega_s\bigl(W_p(\mu_s,\nu_s)-2\int\min\{\delta,2\rho_0\}\,d|\xi_s|\bigr)$
for barcodes, and \cref{thm:wpmeasure} holds slice by slice for mean measures.
(c) The pooled coordinates satisfy
$\bigl(\sum_s\omega_s^p\|F^{(p)}_s(\nu_s)-F^{(p)}_s(\mu_s)\|_p^p\bigr)^{1/p}\le(2\ell)^{1/p}\bigl(\sum_s\omega_s^p\OTp(\mu_s,\nu_s)^p\bigr)^{1/p}$
for $p<\infty$, with no dependence on the number of bars.
\end{proposition}
\begin{proof}
Apply \cref{thm:wplinear,thm:pooled} to each slice, multiply by the weight, and sum: squares in (a),
first powers in (b), $p$-th powers in (c).
\end{proof}
At $p=\infty$ the sliced matching distance is bounded by the interleaving
distance~\cite{Lesnick2015,Cerri2013betti,Landi2018}; for $p<\infty$ we know no distance on modules that bounds
$\OTp^S$, the $\ell^p$-distances of~\cite{BjerkevikLesnick2021} included, so the statements are about
the slices. What changes is the price of a slice: the
bottleneck certificate needs admissibility at the scale $\tau/\omega_s$, which favors a fan of lines
near the diagonal of the parameter plane, while the transport bounds carry no scale, so the net, and the exponent on each
slice, can follow the data.

\apppart{Experiments}

\section{Experimental details}\label{app:exp}

\subsection{Data, configurations and protocol}\label{sec:protocol}

\paragraph*{Halo diagrams.} We use halos from the Quijote and Quijote-PNG
simulations~\cite{villaescusa2020quijote,coulton2023quijotepng} at redshift $z=0.5$ in redshift
space, with minimum particle numbers $50$ and $202$, the thresholds of~\cite{calles2026fast}. The
simulations are boxes of side $1\,h^{-1}\mathrm{Gpc}$ at a fiducial cosmology and at individually
shifted values of the amplitude $\fnl$ of local primordial non-Gaussianity ($0\to+100$, the step of
the Fisher derivatives of~\cite{YipEtAl2024}), the matter density parameter $\Omega_m$
($0.3175\to0.3275$) and the fluctuation amplitude $\sigma_8$ ($0.834\to0.849$).
The filtration is the $\alpha\mathrm{DTM}\ell$-filtration of~\cite[Sec.~2.3]{BiagettiColeShiu2021}, a
distance-to-measure (DTM) filtration~\cite{Anai2019} with exponent $2$
and $15$ nearest neighbors, the point itself included (in~\cite{BiagettiColeShiu2021} it is not), on the
Delaunay triangulation of the halos: a halo enters at its DTM value $f$, an edge when the two balls
of radii $\sqrt{t^2-f^2}$ at its ends meet, and a triangle or tetrahedron with its last edge, so
that filtration values are radii, in $h^{-1}\mathrm{Mpc}$. The neighbor search is periodic in the box and
the triangulation is not; boundary effects are localized and small at this box size~\cite[Sec.~3.2]{BiagettiColeShiu2021}. The filtrations
of~\cite{BiagettiColeShiu2021,YipEtAl2024} use six neighborhood sizes. Persistence is computed with
\textsc{Gudhi}~\cite{maria2014gudhi} in degrees $0$, $1$ and $2$, giving six diagrams per box; the
diagrams are embedded separately and the embeddings concatenated. All finite off-diagonal points are
kept, and a diagram has $2\times10^3$ to $6.4\times10^4$ of them. In the degree-$0$ diagrams of the
lower-threshold sample the $10$th, $50$th and $90$th percentiles of the half-persistence are $0.004$,
$0.105$ and $0.65\,h^{-1}\mathrm{Mpc}$, and the largest values exceed $10\,h^{-1}\mathrm{Mpc}$.

\paragraph*{Orbit diagrams.} Clouds of $1{,}000$ iterates of
$x'=x+\rho y(1-y)$, $y'=y+\rho x'(1-x')$ modulo $1$ from a uniform random start, the generator of the
Orbit5k benchmark~\cite{Adams2017}, with $\rho=4.0$ as the reference class and $\rho=4.1$, $4.3$ and
$3.5$ as the contrasts; alpha complex, degrees $0$ and $1$. Here the classes differ by \NxiOrb{} of
the total persistence in degree $1$.

\paragraph*{Configurations.} All are fitted on $40+40$ pilot diagrams that take no further part (on
the halos, boxes of other simulation seeds than the evaluation boxes):
reference diagrams, and for the second group either diagrams from the same $50/50$ mixture as that
group (\emph{mixture pilots}, the main design) or shifted diagrams only (\emph{pure pilots}, a
reference that knows the alternative),
with a budget of $K=99$ landmarks per diagram unless stated (\cref{tab:hyp} lists the number
realized, $97$ to $99$ on the halo diagrams), and all but one satisfy the cap.
\emph{Default}: farthest-point sampling in the bottleneck metric, radius $1.75$ times the
nearest-landmark distance, clipped to $[\tau/2,4\tau]$ with $\tau$ the median half-persistence, and
capped~\cite{PaperII}; \emph{no cap}: the same on the central $98\%$ of the points, uncapped.
\emph{Ladder}: \cref{def:ladder} with $s=1.5$ or $1$ over the central $98\%$ of $m$, up to twice the
$99.5\%$ quantile of half-persistence. \emph{Pruned ladder}: \cref{thm:pruned} with $s=1$.
\emph{Pyramid}: the hats of \cref{def:pyramid} whose windows a pilot point meets (\emph{full}) or hold
about five pilot points per diagram (\emph{occupied}); under a budget neither is the pyramid of
\cref{thm:pyramid}. Under a budget each
takes the smallest lowest height that fits. The default is fitted on the reference pilots, as
in~\cite{PaperII}; the other placements on the pooled pilots of both groups. A halo box has six
diagrams, so a test runs on about $6K$ coordinates, $590$ of them nonzero at $K=99$; the histograms
have $96$. The permutation band standardizes each coordinate by the standard deviation of both groups' evaluation
diagrams taken together, labels ignored, which
permuting the labels leaves unchanged; the bootstrap band of the earlier design estimates its scales
on further pilot diagrams.

\paragraph*{Inference.} In the earlier design two groups of diagrams are compared coordinate by
coordinate with a simultaneous band at level $0.05$ from a multiplier bootstrap~\cite{Chernozhukov2013-jl}, with
scales estimated on the pilot diagrams, and with a quadratic test~\cite{PaperIII}, which reports no window
(\cref{app:choosep}). Both are also calibrated by permuting the group labels of the boxes, which moves a box's six diagram types
together ($500$ permutations; the band then with
pooled scales),
the version reported in \cref{tab:perm,tab:permmix,tab:permfull,tab:complex}; the bootstrap versions below are
conservative. A difference is reported when the band excludes zero in some coordinate; the
reported region is the union of the balls of the coordinates rejected by the step-down version of
the band, which agrees with the band on the global decision. In the earlier design level is estimated from groups of $40$
reference diagrams (of $20$ in \cref{tab:null20}); power from $20$ per group, the second group
containing each shifted diagram with probability $q$, the prevalence.

\subsection{The bottleneck certificate on the halo diagrams}\label{sec:audit}

We audited the hypotheses of the certificate of \cref{sec:intro} with the library functions
of~\cite{PaperII}, on $40$ fiducial and $40$ shifted boxes (\cref{tab:audit}, \cref{app:tables}).
Three things fail at once. \emph{Admissibility}: at the library's default $\tau$ a third to three fifths of the points lie closer to
the diagonal than $\tau/2$, which the theorem excludes, and the functional Lebesgue number is zero, for
every configuration we fitted. A smaller $\tau$ is always admissible, with farthest-point sampling and
$K\ge\lceil8D/\tau\rceil^2$ landmarks~\cite[Cor.~2.1]{PaperII}, but the half-persistences reach $10^{-4}$, so $\tau\approx2\cdot10^{-4}$, $D\approx50$
and $K\approx10^{12}$, with certified separation $\tau/(4\sqrt K)<10^{-10}$; trimming the points below $\tau/2$
instead removes the bulk, where the difference lives. \emph{Coherence holds trivially}: every pair of boxes is coherent, and the ratio
$\|\Phi(A)-\Phi(B)\|/c_\tau$, with $c_\tau=\frac14\tau\min_{r_k\ge\tau/4}w_k$~\cite[Thm.~2.1]{PaperII}, has the same distribution for two boxes of one population as for boxes of
two. A coordinate is a sum over thousands of points, so any two boxes differ by more than
$w_k\tau/4$ somewhere; this happens whenever $N\tau$ exceeds the sampling fluctuation of a
coordinate, and the certificate is then a statement about noise. \emph{The default cover misses the
bulk}: it leaves $65$ to $99\%$ of the points of a diagram in no window and reads $0.3$ to $26\%$ of
its total persistence, because farthest-point sampling goes to the rare persistent points and the
clipped radii are small there.

\subsection{The quantities of the decomposition, estimated}\label{sec:measured}

The measure $|\xi|$ is not observable without a resolution: at a fine enough scale the difference
of two empirical means is noise. We bin each diagram on a grid in $(m,\delta)$, take the sign of
$\xi$ constant on blocks of the grid whose size is proportional to their height, and estimate
integrals against $|\xi|$ in two ways. The \emph{cross-fitted} estimate takes the signs from one
half of the diagrams and the values from the other; it is unbiased for
$\int g\,s\,d\xi\le\int g\,d|\xi|$, a lower estimate. The \emph{plug-in} estimate uses all diagrams
for both and is biased upward by noise. Each quantity of \cref{def:hyp} is a ratio of such
integrals, and we report the interval between the two extreme combinations. Populations: $1{,}000$
reference and $400$ shifted diagrams.

\begin{figure}[t]
\centering\includegraphics[width=\linewidth]{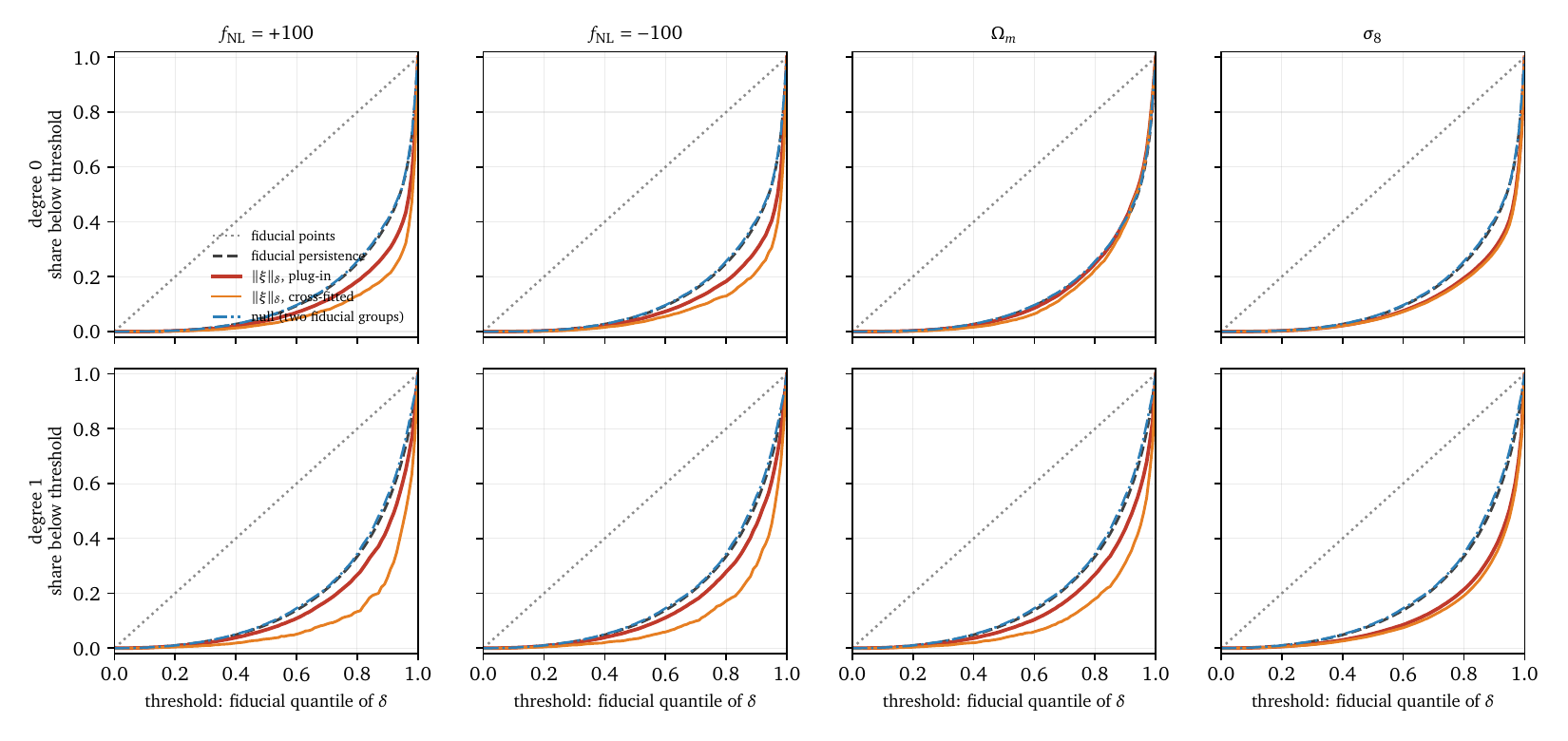}
\caption{Share of the persistence-weighted difference $\nxi$ below a half-persistence threshold
(plug-in and cross-fitted), against the shares of fiducial points and persistence; degree-$0$
and degree-$1$ diagrams of the lower mass threshold, $500$ fiducial against $400$ shifted boxes.}\label{fig:cumfrac}
\end{figure}

\Cref{tab:hyp} gives the result for the diagram with most points and for one orbit contrast; all
halo diagram types are in \cref{app:tables}. We call a case \emph{resolved} when the two estimates
of $\nxi$ agree within $25\%$, which holds for $\NnResolved$ of the $\NnAll$ halo cases; ranges are
over those. The weighted total variation $\nxi$ is \NxiLC{} of the total persistence for $\fnl$ and
\NxiSe{} for $\sigma_8$ on this grid ($m$-steps of a quarter of the lowest height of the ladder with
$K=400$, sign blocks as below); it depends on the resolution: on $50$ quantile bins in $m$ and $100$
in $\delta$ the cross-fitted value for the degree-$0$ diagram of $\fnl$ is $2.2\%$. The net change of total
persistence is $\NnetFacMin$ to $\NnetFacMax$ times smaller for $\fnl$: persistence is redistributed across the plane, its gains and losses nearly
canceling in total ($\nxi$ is not a transport cost). Where the difference lies in persistence is
shown in \cref{fig:cumfrac}: per unit persistence the short-lived features carry less of it than the
rest. Below the fiducial median half-persistence ($0.105\,h^{-1}$Mpc; half of the points, $5.3\%$ of the
persistence) lie $2.7\%$ of the weighted difference for $\fnl$, $3.4\%$ for $\Omega_m$ and $4.1\%$ for
$\sigma_8$ (degree $0$, lower threshold, cross-fitted); below the $75\%$ quantile, $10$ to $17\%$ against
$19.7\%$ of the persistence. The difference sits mostly in the upper quartile of half-persistence,
about $0.3$ to a few $h^{-1}$Mpc, still close to the diagonal on the scale of the diagram; two halves
of the fiducial boxes give a curve that tracks the persistence share.

For the ladder the relative depth is
$\NkapLadMin$ to $\NkapLadMax$, the estimated coherence at least $\NthetaMin$, the overlap at most
$\NovlLadMax$, and the realized distortion $\|\Phi(\nu)-\Phi(\mu)\|_2/\nxi$ is \NdistLadMin{} to
\NdistLadMax; the lower bound of \cref{thm:two} is smaller by a factor of $\NguarFacMin$ to
$\NguarFacMax$, which is the slack $o/\zeta$ and the tail. These are descriptions of the two
populations at the chosen resolution, not tests of the identity, and they need far more diagrams
than a pilot provides. The sign blocks are bands of heights of ratio $2^{2^{-j}}$, cut into pieces of width
$\delta2^{-j}$ along the diagonal, $j\in\{0,1,2\}$, on a grid with $m$-steps of a quarter of the lowest
height of the ladder with $K=400$; we report the level with the largest cross-fitted $\nxi$, a choice made on
the same data, so these values are exploratory. The cross-fitted and plug-in values bracket each quantity as a
sensitivity range, not a confidence interval. Since the
blocks scale with height, as the ladder's windows do, a part of the coherence of the ladder is built
into the estimate.
Refining the blocks further ($j$ up to $4$, and single grid cells), the coherence of the ladder with $s=1$ on
the halo diagrams is $0.7$ to $1.0$ at $j\in\{0,1\}$ in both estimates; at finer levels the
cross-fitted $\nxi$ collapses and the plug-in coherence falls toward that of noise, so with these
populations $\theta$ is not identified below that scale. On the orbit diagrams of degree $0$ it is
$0.95$ to $1.0$ up to $j=4$ on $4.1$ and $4.3$; on $3.5$ the plug-in falls to $0.66$ at $j=4$.
\Cref{thm:pyramid} itself can be evaluated on the mean measures of $200$ boxes per group, on a grid of
$50$ quantile bins in $m$ and $70$ logarithmic bins in $\delta$, with $\OT$ by exact partial transport.
Both sides carry sampling noise. We bracket the resolution term between its plug-in estimate, biased
up by noise, and a cross-fitted one over eight splits, biased down, and with the latter subtract from
$\OT$ its value between two halves of the reference boxes. With the plug-in term the left side is
negative for every halo diagram type up to $K=1{,}600$ windows and positive at $K=6{,}400$ for $4$ of
the $24$ types of the four halo contrasts ($\fnl=\pm100$, $\Omega_m$, $\sigma_8$); with the cross-fitted term, for $17$ of $24$ at $K=6{,}400$ (all six of $\fnl=+100$) and
a few types earlier, mostly high-mass types of $\Omega_m$, where the transport distance is barely above its noise.
On the orbit diagrams it is positive in degree $0$ from $K\approx99$ ($400$ for $3.5$) under both, and
in degree $1$ at $K=6{,}400$. Where positive, the estimated lower bound is below $3\%$ of $\OT$ on the
halo diagrams and $5\%$ on the orbits. At $K=6{,}400$, $2\rho_0$ exceeds the median half-persistence of
the most populous halo diagram, so the bound is carried by the persistent tail, not the bulk.
For the default the relative depth is $\NkapPalMin$ to $\NkapPalMax$ and the
distortion is smaller than the ladder's by a factor of $\NdistRatioMin$ to $\NdistRatioMax$. On the
orbit diagrams of degree $1$ the same holds: relative depth \NkapOrbPal{} for the default against
\NkapOrbPrun{} for the pruned ladder.

\begin{table}[t]
\centering\scriptsize\setlength{\tabcolsep}{2.2pt}
\begin{tabular}{lccccccc}
\toprule
configuration & $K$ & tail & $\kappa$ & $\theta$ & $\zeta$ & distortion & guaranteed \\
\midrule
\multicolumn{8}{l}{\emph{halos, fiducial against shifted $f_{\rm NL}$ (degree $0$, all halos)}} \\
default & $98$ & $0$--$0.14$ & $0.0029$--$0.0036$ & $0.80$--$1.0$ & $0.30$--$0.48$ & $0.079$--$0.10$ & $0.021$ \\
ladder, $s{=}1.5$ & $98$ & $0.040$--$0.23$ & $0.47$--$0.55$ & $0.82$--$0.96$ & $0.37$ & $16$--$19$ & $3.0$ \\
ladder, $s{=}1$ & $98$ & $0.11$--$0.28$ & $0.64$--$0.74$ & $0.81$--$0.92$ & $0.39$--$0.40$ & $25$--$29$ & $3.8$ \\
pruned ladder & $99$ & $0.11$--$0.28$ & $0.65$--$0.75$ & $0.71$--$0.78$ & $0.39$ & $27$--$31$ & $3.4$ \\
pyramid & $99$ & $0.36$--$0.47$ & $0.70$--$0.76$ & $0.64$--$0.68$ & $0.48$ & $24$--$28$ & $2.4$ \\
\midrule
\multicolumn{8}{l}{\emph{halos, fiducial against shifted $\sigma_8$ (degree $0$, all halos)}} \\
default & $98$ & $0$--$0.018$ & $0.0035$--$0.0036$ & $0.98$--$1.0$ & $0.40$--$0.43$ & $0.088$--$0.091$ & $0.034$ \\
ladder, $s{=}1.5$ & $98$ & $0.16$--$0.18$ & $0.47$ & $0.74$--$0.75$ & $0.53$ & $10$ & $2.9$ \\
ladder, $s{=}1$ & $98$ & $0.23$--$0.24$ & $0.66$--$0.67$ & $0.72$--$0.73$ & $0.47$ & $19$ & $3.7$ \\
pruned ladder & $99$ & $0.23$--$0.24$ & $0.71$--$0.72$ & $0.80$--$0.81$ & $0.38$ & $32$ & $4.3$ \\
pyramid & $99$ & $0.46$--$0.47$ & $0.74$ & $0.74$--$0.75$ & $0.41$ & $33$ & $2.9$ \\
\midrule
\multicolumn{8}{l}{\emph{orbits, $\rho=4.0$ against $4.1$ (degree $1$)}} \\
default & $98$ & $0$--$0.097$ & $0.011$--$0.013$ & $0.84$--$1.0$ & $0.45$--$0.57$ & $0.23$--$0.27$ & $0.086$ \\
ladder, $s{=}1.5$ & $98$ & $0$--$0.11$ & $0.32$--$0.38$ & $0.84$--$1.0$ & $0.21$--$0.23$ & $26$--$29$ & $2.5$ \\
ladder, $s{=}1$ & $98$ & $0$--$0.11$ & $0.35$--$0.40$ & $0.82$--$1.0$ & $0.28$--$0.30$ & $22$--$25$ & $2.6$ \\
pruned ladder & $99$ & $0$--$0.11$ & $0.71$--$0.78$ & $0.55$--$0.65$ & $0.27$--$0.30$ & $25$--$28$ & $3.5$ \\
pyramid & $99$ & $0.021$--$0.15$ & $0.36$--$0.41$ & $0.73$--$0.92$ & $0.32$--$0.36$ & $24$--$27$ & $2.3$ \\
\bottomrule
\end{tabular}

\caption{The quantities of \cref{thm:two}; intervals are [cross-fitted, plug-in] combinations.
Distortion: $\|\Phi(\nu)-\Phi(\mu)\|_2/\nxi$; guaranteed: $\theta\kappa(1-T_\xi/\nxi)/K$ at the lower
ends, the bound evaluated at estimates (a sensitivity value, not a confidence bound); both in units of $10^{-3}$.}\label{tab:hyp}
\end{table}

\subsection{Level and power}\label{sec:power}

\paragraph*{The main design.} \Cref{tab:permmix} extends \cref{tab:perm}: mixture pilots, which carry the shift but no group labels, every
configuration on the same $200$ null and $100$ power draws per prevalence, permutation-calibrated
tests, null rates $\NpermNullMin$ to $\NpermNullMax$. Paired $95\%$ bootstrap intervals over the common
draws (in the code package) give: TEMPLE's placements are ahead of the default, also of the default
fitted on both groups' pilots, on every halo contrast with the band (all but the occupied pyramid) and
on $4.1$ and $4.3$ with the quadratic test, and the full pyramid's band also on all three orbit
contrasts; the sliced Wasserstein test is ahead of every TEMPLE configuration of \cref{tab:perm} on the
halo diagrams (on $\sigma_8$ only of their band) and on $4.1$ and $4.3$ (the pruned ladder
with $\beta=2$, in \cref{tab:permmix} only, beats it on $4.1$ with the quadratic test, $0.78$); on $3.5$ the landscapes with the quadratic test are ahead
of every other row, and the full pyramid's band is ahead of the sliced test.
The band's standardization was changed after a first evaluation: with scales estimated on pilot
diagrams, nearly empty windows of the full pyramid had pilot scales near zero and dominated the
permutation maximum, so we standardize by the standard deviation of the evaluation diagrams of both
groups, which permuting the labels leaves unchanged. Under the earlier scales the full pyramid beats
the default on three contrasts, ties on two and loses on $\sigma_8$, and the pruned ladder beats COMPLEX's
configuration on $4.1$ (\cref{sec:boss}); those results are kept in the code package. The
placements, not the statistic, were fixed before evaluation; two of them carry the detection claims: the pruned ladder beats the
default on five of the six contrasts (intervals excluding $0$) and loses on none, and the full
pyramid beats it on all six; against the histograms the pruned ladder loses on three and the full
pyramid wins on three ($4.1$, $4.3$, $3.5$) and loses on three; against the dyadic cells of~\cite[Lemma~4]{DivolLacombe2021quant}
(the $\le99$ cells per diagram that hold most pilot points) the pruned ladder wins on four and the full
pyramid on five, with the band, and neither loses. On all six contrasts, refitting each configuration
on five fresh pilot draws, with the evaluation draws of the main fit, moves its power by a standard
deviation of at most $0.056$ (band) and $0.09$ (quadratic test), and in $1$ of $96$ cells the main fit lies
more than $0.05$ outside the range of the refits; the
shifted pilots are resampled across refits, since only $80$ shifted pilot boxes exist. The paired
intervals resample the common simulation draws, each keeping the rejection outcomes of both methods together;
they are conditional on the fitted pilots, so they do not include this variability, and each is an individual
comparison, not part of a simultaneous statement about all the differences claimed. The final procedure
was not rerun on fresh draws after the revision below. The
tables below use the earlier design, with pilots of the pure alternative and bootstrap-calibrated
tests, which is optimistic for data-driven placements.

\Cref{tab:power,tab:powerorb} give the rejection rate of the band. The observed null rates are generally
near or below the nominal $0.05$, with several configurations conservative (between $\NlevelMin$ and $\NlevelMax$, and between $\NlevelSmallMin$ and
$\NlevelSmallMax$ with $20$ per group, the size of the power estimates; \cref{tab:null20}). With $100$ draws the standard
error of a power estimate is at most $0.05$, and with $200$ draws that of a null rate near $0.05$ is
$0.015$. Comparisons between methods use paired intervals over the common draws, since the uncertainty of a
power difference depends on how often the methods disagree. On the halo diagrams, changing the
placement of the default within farthest-point sampling does not help (\cref{app:tables}); removing
the cap gives the highest power, at the price of what the cap gives (\cref{sec:prelim}): an
uncapped hat does not vanish at the diagonal, is not continuous in any Wasserstein distance, and its
window is no longer a ball. The ladders, which keep the cap, recover much of it: at half prevalence
$\NpowLadOneLC$, $\NpowLadOneOm$ and $\NpowLadOneSe$ for the three contrasts with $s=1$, against
$\NpowPalLC$, $\NpowPalOm$, $\NpowPalSe$ for the default. Pruning changes little there for $\fnl$
and $\sigma_8$, since few windows of a ladder are empty in a diagram with $10^4$ points or more;
for $\Omega_m$ the pruned ladder is lower ($\NpowPrunOm$ against $\NpowLadOneOm$). On the orbit diagrams it
changes everything: the extent of a fixed ladder is set by quantiles and wastes landmarks, and the
pruned ladder reaches power \NorbPrunFull{} at full prevalence against \NorbLadOneFull{} for the fixed
ladder with the same spacing and \NorbPalFull{} for the default. A larger budget does not help the
band: with $K\approx400$ the power falls. The full pyramid, every window that meets a pilot point, makes the bootstrap band badly
conservative on the halo diagrams (null rates $0.00$ to $0.01$), since nearly empty windows have a
pilot scale near zero; calibrated by permutation it holds its level, and with pure pilots it is the
strongest band on $4.3$ and $3.5$ ($\NpurePyrB$, $\NpurePyrC$ at half prevalence; on $4.1$ $\NpurePyrA$, behind the pruned ladder,
\cref{tab:permfull}), and with mixture pilots the strongest landmark band on the three orbit contrasts
(\cref{tab:permmix}). Restricted to
occupied windows the pyramid holds the bootstrap level. On the halo diagrams it is then among the most
powerful capped configurations at $K\approx99$ ($\NpowPyrLC$, $\NpowPyrOm$ and $\NpowPyrSe$ at half
prevalence), but its finest radius at that budget is several times the lowest height of a ladder: it
leaves more of the difference unread (the tail of \cref{tab:hyp}) and locates the near disk of \cref{sec:local} less sharply than the
ladder does.

The last row of both tables is a reference that reads no window of the plane: the counts of births
and of deaths in eight equal-count bins each, a coarse version, matched to our budget of coordinates,
of the summary of~\cite{BiagettiColeShiu2021,YipEtAl2024}, which uses many more bins. On the halo diagrams it has higher power than every
capped configuration ($\NpowHistLC$, $\NpowHistOm$ and $\NpowHistSe$ at half prevalence): the
difference there is a smooth redistribution in the bulk, which sixteen marginal counts capture with
little noise. On the orbit diagrams, with pure pilots, the pruned ladder is ahead of them on the
first two contrasts ($\NorbPrunHalfA$ and $\NorbPrunHalfB$ against $\NorbHistHalfA$ and
$\NorbHistHalfB$); with mixture pilots it is behind on $4.1$ and, not significantly, ahead on $4.3$ ($\NmixPrunA$ and $\NmixPrunB$ against
$\NmixHistA$ and $\NmixHistB$, \cref{tab:permmix}).
The histograms cannot say where in the plane two populations differ.
A second reference is the persistence image~\cite{Adams2017}, the closest linear competitor:
$10\times10$ pixels in birth and persistence over the central part of the pilot points, bandwidth one
pixel, weight linear in persistence. Its coordinates are not windows, since every point contributes
to every pixel. With the band it is below the ladders for $\fnl$ and $\sigma_8$ ($\NpowPimgLC$ and
$\NpowPimgSe$ at half prevalence), at their level or above for $\Omega_m$ ($\NpowPimgOm$), and below
the pruned ladder on the orbit diagrams ($\NorbPimgHalfA$ and $\NorbPimgHalfB$ for the first two
contrasts). The band is conservative for it (null rates $\NpimgLevelMin$ to $\NpimgLevelMax$).

The quadratic test (\cref{app:tables}) is at least as powerful as the band for the capped
configurations on the halo diagrams, and weaker for the pruned ladder on the first two orbit contrasts.

Two further references use the same draws (\cref{tab:permmix}). Persistence
landscapes~\cite{Bubenik15}, five layers at $20$ points each over the pilot range, are weak on the
halo diagrams ($\NmixLandLC$/$\NmixLandLCQuad$ for $\fnl$) and strong on the orbit diagrams: with the
quadratic test they lead on $4.3$ and $3.5$ ($\NmixLandBQuad$, $\NmixLandCQuad$). A permutation test on $\OT$ between the two
group mean measures, binned on a $16\times20$ grid, exact partial transport with the diagonal as sink
and $200$ permutations, matches the sliced $W_1$ test:
the paired differences cover $0$ on every contrast but $4.1$, where the sliced test is ahead by
$0.04$ ($[0.01,0.08]$).

\paragraph*{TEMPLE as a test.} The row ``TEMPLE, $\ell_1$ test'' of \cref{tab:perm,tab:permmix} is the permutation
test of the radius-weighted $\ell_1$ distance between the group means of $\Psi_w$,
$T=\sum_{\text{types}}\sum_\varphi w_{i(\varphi)}\,\bigl|\overline{\int\varphi}^{(2)}-\overline{\int\varphi}^{(1)}\bigr|$, over the hats of the family
$\cH$ of \cref{def:temple} whose windows hold about five pilot points per box ($1.1\times10^4$ to $3.8\times10^4$ per
diagram type on the halos), with $w_i\propto1/(1+(i-i_c)^2)$, $i$ the base-$2$ logarithm of the radius and $i_c$ that of
the pilots' median half-persistence, normalized within each type; no group labels were used to fit the
windows or choose the weights (they enter $T$ only through the group comparison), and the draws and permutation streams are those of the other rows. Paired differences at prevalence
$\frac12$ ($95\%$ bootstrap intervals over the common draws), the $\ell_1$ test minus the sliced $W_1$ test:
$-0.05$ $[-0.11,0.00]$, $-0.04$ $[-0.11,0.03]$, $-0.01$ $[-0.03,0.00]$ on $\fnl$, $\Omega_m$, $\sigma_8$; minus the $\OT$
test: $-0.05$ $[-0.12,0.01]$, $-0.02$ $[-0.07,0.03]$, $-0.01$ $[-0.03,0.00]$; minus the full pyramid with the quadratic
test: $+0.12$ $[+0.05,+0.20]$, $+0.21$ $[+0.13,+0.30]$, $-0.01$ $[-0.03,0.00]$. On the
orbit contrasts $4.1$, $4.3$ and $3.5$ it trails the sliced test by $0.35$ $[0.26,0.45]$, $0.30$ $[0.22,0.39]$ and $0.03$
$[0.00,0.06]$. The weights, centered at the bulk, suit the halo differences and not the orbit ones, which lie
in persistent structure: raising $i_c$ by one or two levels lifts the power on $4.1$ to $0.47$, $0.57$ and on $4.3$ to
$0.52$, $0.48$, still short of the sliced test; we do not select the center on these draws. On the halos the test is
insensitive to both of its choices: shifts of $i_c$ by $-2$ to $+2$ give $0.75$ to $0.79$, $0.67$ to $0.77$ and $0.99$
to $1.00$ on $\fnl$, $\Omega_m$, $\sigma_8$, and occupancies of $2$, $10$, $20$ pilot points per box in place of five give
$0.75$ to $0.78$, $0.76$ to $0.77$ and $0.99$. Null rates of all these variants lie in $[0.020,0.085]$, the
highest on $\sigma_8$, where the sliced test has $0.080$ ($200$ null draws). With $200$ null draws the Monte Carlo
standard error near $0.05$ is about $0.015$; the largest estimate, $17/200$, has the exact $95\%$ binomial interval
$[0.050,0.133]$, slightly elevated for a single comparison, though less surprising as the maximum over many
configurations; more draws would be needed to assess its calibration. On the same coordinates the
permutation band and quadratic test (the tests of the other rows) are weaker on the halos: quadratic $0.65$,
$0.44$, $1.00$, band $0.14$, $0.06$, $0.38$; the $\ell_1$ test exceeds the quadratic one by $+0.12$ $[+0.05,+0.19]$ and
$+0.33$ $[+0.23,+0.43]$ on $\fnl$ and $\Omega_m$. On the orbits the quadratic test is as powerful or more ($0.35$,
$0.55$, $0.06$ on $4.1$, $4.3$, $3.5$, against $0.35$, $0.35$, $0.04$; on $4.3$ $+0.20$ $[+0.12,+0.29]$), and the band
less ($0.11$, $0.18$, $0.07$). All intervals here are generated (\texttt{code/tw\_pairs.py}, bootstrap
seed $1$, $2{,}000$ resamples). The intervals against the sliced test do not establish a noninferiority margin of
five points on $\fnl$ and $\Omega_m$: they allow a power eleven points lower. The strongest of these results
combines $1.1\times10^4$ to $3.8\times10^4$ windows with an $\ell_1$ statistic, against $K\le99$ for the truncations.

\paragraph*{$\fnl=-100$.} Against the fiducial population the shift to $\fnl=-100$ is detected as
the shift to $+100$ is: at half prevalence the band has power $0.24$ for the default, $0.40$ for the
pruned ladder and $0.65$ for the histograms, and the sliced $W_1$ test $0.80$. Between $+100$ and $-100$
every row is stronger (band $0.63$ to $0.94$, quadratic test at least $0.91$, sliced $W_1$ test
$0.99$). Null rates of the $-100$ contrast reach $0.090$ to $0.095$ for three cells (the quadratic test
of the histograms and of the log-scaled image, and the sliced $W_1$ test), out of $200$ draws from one
pool of $500$ boxes; those of the band are at most $0.075$. These estimates, $18$ and $19$ of $200$ (exact $95\%$
intervals from $0.054$), are elevated relative to the nominal level and warrant further calibration checks,
although they arise among multiple comparisons on common draws.

\begin{table}[t]
\centering\footnotesize\setlength{\tabcolsep}{2.8pt}
\begin{tabular}{lcccccccccc}
\toprule
 & & \multicolumn{3}{c}{$f_{\rm NL}$} & \multicolumn{3}{c}{$\Omega_m$} & \multicolumn{3}{c}{$\sigma_8$} \\
\cmidrule(lr){3-5}\cmidrule(lr){6-8}\cmidrule(lr){9-11}
configuration & $K\le$ & null & $q=1$ & $q=0.5$ & null & $q=1$ & $q=0.5$ & null & $q=1$ & $q=0.5$ \\
\midrule
default & $99$ & $0.035$ & $0.90$ & $0.28$ & $0.055$ & $0.34$ & $0.03$ & $0.035$ & $1.00$ & $0.78$ \\
default, no cap & $99$ & $0.040$ & $1.00$ & $0.66$ & $0.025$ & $1.00$ & $0.39$ & $0.025$ & $1.00$ & $1.00$ \\
ladder, $s{=}1.5$ & $99$ & $0.040$ & $1.00$ & $0.49$ & $0.030$ & $0.90$ & $0.12$ & $0.045$ & $1.00$ & $0.97$ \\
ladder, $s{=}1$ & $99$ & $0.040$ & $1.00$ & $0.52$ & $0.025$ & $0.97$ & $0.22$ & $0.035$ & $1.00$ & $0.97$ \\
pruned ladder & $99$ & $0.030$ & $1.00$ & $0.47$ & $0.050$ & $0.97$ & $0.09$ & $0.035$ & $1.00$ & $0.97$ \\
pyramid & $99$ & $0.030$ & $1.00$ & $0.59$ & $0.040$ & $0.96$ & $0.20$ & $0.035$ & $1.00$ & $0.99$ \\
\midrule
ladder, $s{=}1.5$ & $400$ & $0.025$ & $0.99$ & $0.17$ & $0.020$ & $0.68$ & $0.14$ & $0.025$ & $1.00$ & $0.89$ \\
pruned ladder & $400$ & $0.025$ & $1.00$ & $0.26$ & $0.045$ & $0.74$ & $0.06$ & $0.040$ & $1.00$ & $0.97$ \\
pyramid & $400$ & $0.035$ & $1.00$ & $0.42$ & $0.030$ & $0.83$ & $0.08$ & $0.030$ & $1.00$ & $0.97$ \\
\midrule
histograms (no windows) & $16$ & $0.045$ & $1.00$ & $0.84$ & $0.060$ & $1.00$ & $0.61$ & $0.055$ & $1.00$ & $1.00$ \\
\midrule
persistence image & $100$ & $0.015$ & $0.78$ & $0.37$ & $0.010$ & $0.81$ & $0.27$ & $0.015$ & $0.99$ & $0.77$ \\
\bottomrule
\end{tabular}

\caption{Earlier design (pilots of the pure alternative, bootstrap band). Halo diagrams: rejection rate of the simultaneous band at nominal level $0.05$, under the
null ($40$ boxes per group, $200$ draws) and against the shifted population at prevalence $1$ and
$0.5$ ($20$ boxes per group, $100$ draws). Last two rows, not landmark configurations: births and
deaths in eight bins each, and a $10\times10$ persistence image.}\label{tab:power}
\end{table}

\begin{table}[t]
\centering\footnotesize\setlength{\tabcolsep}{2.8pt}
\begin{tabular}{lcccccccccc}
\toprule
 & & \multicolumn{3}{c}{$4.0$ / $4.1$} & \multicolumn{3}{c}{$4.0$ / $4.3$} & \multicolumn{3}{c}{$4.0$ / $3.5$} \\
\cmidrule(lr){3-5}\cmidrule(lr){6-8}\cmidrule(lr){9-11}
configuration & $K\le$ & null & $q=1$ & $q=0.5$ & null & $q=1$ & $q=0.5$ & null & $q=1$ & $q=0.5$ \\
\midrule
default & $99$ & $0.010$ & $0.25$ & $0.09$ & $0.025$ & $0.39$ & $0.05$ & $0.025$ & $0.08$ & $0.05$ \\
default, no cap & $99$ & $0.035$ & $0.77$ & $0.15$ & $0.030$ & $0.52$ & $0.11$ & $0.060$ & $0.05$ & $0.10$ \\
ladder, $s{=}1.5$ & $99$ & $0.010$ & $0.51$ & $0.12$ & $0.005$ & $0.86$ & $0.18$ & $0.025$ & $0.06$ & $0.00$ \\
ladder, $s{=}1$ & $99$ & $0.005$ & $0.30$ & $0.06$ & $0.015$ & $0.65$ & $0.08$ & $0.035$ & $0.04$ & $0.03$ \\
pruned ladder & $99$ & $0.020$ & $1.00$ & $0.73$ & $0.010$ & $0.95$ & $0.53$ & $0.015$ & $0.28$ & $0.06$ \\
pyramid & $99$ & $0.040$ & $0.90$ & $0.23$ & $0.060$ & $0.92$ & $0.15$ & $0.035$ & $0.17$ & $0.05$ \\
\midrule
ladder, $s{=}1.5$ & $400$ & $0.000$ & $0.47$ & $0.04$ & $0.005$ & $0.69$ & $0.07$ & $0.025$ & $0.02$ & $0.02$ \\
pruned ladder & $400$ & $0.005$ & $0.98$ & $0.56$ & $0.005$ & $0.90$ & $0.19$ & $0.010$ & $0.08$ & $0.00$ \\
pyramid & $400$ & $0.005$ & $0.61$ & $0.15$ & $0.010$ & $0.72$ & $0.08$ & $0.040$ & $0.10$ & $0.04$ \\
\midrule
histograms (no windows) & $16$ & $0.060$ & $1.00$ & $0.41$ & $0.050$ & $0.97$ & $0.38$ & $0.035$ & $0.16$ & $0.11$ \\
\midrule
persistence image & $100$ & $0.015$ & $0.65$ & $0.16$ & $0.025$ & $0.61$ & $0.19$ & $0.010$ & $0.05$ & $0.01$ \\
\bottomrule
\end{tabular}

\caption{Earlier design. Orbit diagrams: as \cref{tab:power}, for the reference class $\rho=4.0$ against three
others.}\label{tab:powerorb}
\end{table}

\begin{table}[t]
\centering\scriptsize\setlength{\tabcolsep}{2.4pt}
\begin{tabular}{llcccccc}
\toprule
 & & \multicolumn{3}{c}{halos} & \multicolumn{3}{c}{orbits, $4.0$ against} \\
\cmidrule(lr){3-5}\cmidrule(lr){6-8}
configuration & & $\fnl$ & $\Omega_m$ & $\sigma_8$ & $4.1$ & $4.3$ & $3.5$ \\
\midrule
default (PALACE) & null & 11/10 & 11/8 & 13/9 & 10/11 & 9/9 & 13/14 \\
 & $q=1$ & 0.87/1.00 & 0.39/0.72 & 1.00/1.00 & 0.80/0.28 & 0.71/0.45 & 0.06/0.11 \\
 & $q=\frac12$ & 0.17/0.48 & 0.14/0.17 & 0.66/0.98 & 0.16/0.09 & 0.21/0.14 & 0.05/0.05 \\
default, both groups & null & 5/7 & 5/12 & 7/8 & 6/10 & 7/9 & 12/15 \\
 & $q=1$ & 0.78/1.00 & 0.30/0.79 & 1.00/1.00 & 0.86/0.28 & 0.74/0.45 & 0.07/0.08 \\
 & $q=\frac12$ & 0.22/0.51 & 0.09/0.16 & 0.74/1.00 & 0.20/0.11 & 0.21/0.14 & 0.03/0.06 \\
default, no cap & null & 7/11 & 12/6 & 13/7 & 7/9 & 12/9 & 12/13 \\
 & $q=1$ & 1.00/1.00 & 1.00/1.00 & 1.00/1.00 & 0.73/0.25 & 0.72/0.50 & 0.07/0.19 \\
 & $q=\frac12$ & 0.35/0.80 & 0.30/0.86 & 0.76/1.00 & 0.14/0.13 & 0.19/0.16 & 0.04/0.07 \\
ladder & null & 14/8 & 9/10 & 11/10 & 7/13 & 9/11 & 15/8 \\
 & $q=1$ & 1.00/1.00 & 0.97/0.99 & 1.00/1.00 & 0.89/0.73 & 0.93/1.00 & 0.13/0.24 \\
 & $q=\frac12$ & 0.35/0.63 & 0.28/0.48 & 0.87/1.00 & 0.16/0.27 & 0.14/0.46 & 0.09/0.05 \\
pruned ladder & null & 13/11 & 11/9 & 7/7 & 10/11 & 9/10 & 10/14 \\
 & $q=1$ & 1.00/1.00 & 0.97/0.99 & 1.00/1.00 & 1.00/0.92 & 1.00/0.93 & 0.46/0.15 \\
 & $q=\frac12$ & 0.37/0.66 & 0.28/0.43 & 0.87/0.99 & 0.31/0.42 & 0.36/0.25 & 0.11/0.07 \\
pruned, $\beta=0$ & null & 11/5 & 9/10 & 9/10 & 10/9 & 9/16 & 8/11 \\
 & $q=1$ & 1.00/1.00 & 1.00/1.00 & 1.00/1.00 & 0.92/0.35 & 0.95/0.83 & 0.21/0.14 \\
 & $q=\frac12$ & 0.38/0.66 & 0.30/0.80 & 0.93/1.00 & 0.20/0.17 & 0.24/0.30 & 0.04/0.05 \\
pruned, $\beta=2$ & null & 14/13 & 9/10 & 11/6 & 11/15 & 8/8 & 10/17 \\
 & $q=1$ & 0.99/1.00 & 0.81/0.48 & 1.00/1.00 & 1.00/1.00 & 0.99/0.96 & 0.97/0.67 \\
 & $q=\frac12$ & 0.26/0.48 & 0.15/0.14 & 0.80/0.96 & 0.38/0.78 & 0.27/0.41 & 0.22/0.16 \\
pyramid, occupied & null & 11/9 & 8/10 & 12/9 & 11/12 & 11/10 & 8/11 \\
 & $q=1$ & 1.00/1.00 & 0.98/1.00 & 1.00/1.00 & 0.89/0.96 & 0.99/0.97 & 0.12/0.19 \\
 & $q=\frac12$ & 0.31/0.71 & 0.23/0.63 & 0.89/0.99 & 0.21/0.41 & 0.28/0.37 & 0.05/0.05 \\
pyramid, full & null & 9/12 & 13/7 & 11/9 & 9/11 & 14/11 & 14/11 \\
 & $q=1$ & 1.00/1.00 & 0.99/1.00 & 1.00/1.00 & 1.00/1.00 & 1.00/1.00 & 1.00/0.23 \\
 & $q=\frac12$ & 0.46/0.65 & 0.30/0.56 & 0.86/1.00 & 0.51/0.58 & 0.46/0.53 & 0.32/0.09 \\
\midrule
histograms & null & 6/6 & 7/9 & 9/12 & 6/11 & 6/14 & 11/10 \\
 & $q=1$ & 1.00/1.00 & 1.00/1.00 & 1.00/1.00 & 1.00/0.69 & 0.99/0.96 & 0.07/0.13 \\
 & $q=\frac12$ & 0.61/0.81 & 0.62/0.82 & 0.98/1.00 & 0.40/0.29 & 0.30/0.35 & 0.04/0.05 \\
pers.\ image, log & null & 9/11 & 16/13 & 9/14 & 12/8 & 10/17 & 14/11 \\
 & $q=1$ & 1.00/1.00 & 1.00/1.00 & 1.00/1.00 & 0.96/0.47 & 0.97/0.93 & 0.16/0.12 \\
 & $q=\frac12$ & 0.63/0.76 & 0.56/0.91 & 0.96/1.00 & 0.30/0.23 & 0.39/0.29 & 0.05/0.09 \\
pers.\ image, linear & null & 11/5 & 10/7 & 8/14 & 17/13 & 12/11 & 10/8 \\
 & $q=1$ & 1.00/1.00 & 1.00/1.00 & 1.00/1.00 & 0.97/0.87 & 0.99/0.99 & 0.20/0.26 \\
 & $q=\frac12$ & 0.62/0.68 & 0.45/0.90 & 0.93/1.00 & 0.25/0.28 & 0.31/0.38 & 0.06/0.05 \\
ATOL & null & 6/7 & 7/10 & 5/9 & 7/12 & 10/14 & 15/10 \\
 & $q=1$ & 1.00/1.00 & 0.90/1.00 & 1.00/1.00 & 0.86/0.36 & 0.85/0.54 & 0.33/0.13 \\
 & $q=\frac12$ & 0.26/0.73 & 0.23/0.78 & 0.87/1.00 & 0.17/0.17 & 0.12/0.23 & 0.05/0.05 \\
dyadic cells & null & 13/4 & 9/8 & 10/6 & 10/11 & 15/8 & 12/10 \\
 & $q=1$ & 0.97/1.00 & 0.85/0.99 & 1.00/1.00 & 0.65/0.90 & 0.46/0.99 & 0.04/0.13 \\
 & $q=\frac12$ & 0.25/0.63 & 0.17/0.51 & 0.78/0.98 & 0.10/0.16 & 0.09/0.39 & 0.06/0.06 \\
landscapes & null & 11/9 & 10/10 & 8/4 & 12/16 & 10/4 & 12/11 \\
 & $q=1$ & 0.86/0.70 & 0.23/0.28 & 1.00/1.00 & 1.00/1.00 & 1.00/1.00 & 1.00/1.00 \\
 & $q=\frac12$ & 0.18/0.22 & 0.05/0.08 & 0.51/0.63 & 0.39/0.66 & 0.66/0.66 & 0.46/0.71 \\
\midrule
TEMPLE, $\ell_1$ test & null & 11 & 5 & 17 & 12 & 9 & 14 \\
 & $q=1$ & 1.00 & 1.00 & 1.00 & 0.81 & 0.93 & 0.12 \\
 & $q=\frac12$ & 0.77 & 0.77 & 0.99 & 0.35 & 0.35 & 0.04 \\
sliced $W_1$ test & null & 8 & 11 & 16 & 12 & 13 & 11 \\
 & $q=1$ & 1.00 & 1.00 & 1.00 & 1.00 & 1.00 & 0.49 \\
 & $q=\frac12$ & 0.82 & 0.81 & 1.00 & 0.70 & 0.65 & 0.07 \\
$\OT$ test & null & 5 & 14 & 13 & 9 & 13 & 13 \\
 & $q=1$ & 1.00 & 1.00 & 1.00 & 1.00 & 1.00 & 0.40 \\
 & $q=\frac12$ & 0.82 & 0.79 & 1.00 & 0.66 & 0.65 & 0.07 \\
\bottomrule
\end{tabular}

\caption{The main design of \cref{tab:perm}, mixture pilots and common draws,
permutation-calibrated band/quadratic test: rejections under the null as counts out of $200$ draws (expected $10$), and
rejection rate at prevalence $q=1$ and $\frac12$ ($100$ draws), $20$ diagrams per group; sliced $W_1$ and $\OT$ tests: band column only; the $\OT$ test compares the two mean measures binned on a $16\times20$ grid; $\beta$: coordinates
$\int\varphi_k^\beta\,d\mu$ (elsewhere $\beta=1$).}\label{tab:permmix}
\end{table}

\begin{table}[t]
\centering\scriptsize\setlength{\tabcolsep}{1.6pt}
\begin{tabular}{llcccccc}
\toprule
 & & \multicolumn{3}{c}{halos} & \multicolumn{3}{c}{orbits, $4.0$ against} \\
\cmidrule(lr){3-5}\cmidrule(lr){6-8}
configuration & & $\fnl$ & $\Omega_m$ & $\sigma_8$ & $4.1$ & $4.3$ & $3.5$ \\
\midrule
default (PALACE) & null & 9/9 & 11/13 & 12/7 & 10/4 & 9/14 & 9/16 \\
 & $q=1$ & 0.91/1.00 & 0.41/0.66 & 1.00/1.00 & 0.83/0.17 & 0.68/0.55 & 0.17/0.18 \\
 & $q=\frac12$ & 0.13/0.47 & 0.07/0.17 & 0.69/0.95 & 0.22/0.06 & 0.19/0.22 & 0.06/0.06 \\
default, no cap & null & 10/9 & 9/15 & 10/8 & 6/7 & 11/6 & 9/17 \\
 & $q=1$ & 1.00/1.00 & 1.00/1.00 & 1.00/1.00 & 0.74/0.28 & 0.70/0.43 & 0.10/0.15 \\
 & $q=\frac12$ & 0.30/0.85 & 0.25/0.89 & 0.80/0.99 & 0.21/0.10 & 0.18/0.19 & 0.05/0.09 \\
ladder & null & 10/14 & 11/14 & 5/10 & 10/8 & 7/9 & 16/8 \\
 & $q=1$ & 1.00/1.00 & 0.97/1.00 & 1.00/1.00 & 0.87/0.53 & 0.92/0.99 & 0.20/0.22 \\
 & $q=\frac12$ & 0.38/0.79 & 0.18/0.48 & 0.91/0.99 & 0.18/0.20 & 0.19/0.46 & 0.08/0.05 \\
pruned ladder & null & 12/9 & 9/14 & 19/12 & 10/9 & 12/16 & 7/17 \\
 & $q=1$ & 1.00/1.00 & 0.98/0.99 & 1.00/1.00 & 1.00/0.99 & 1.00/0.94 & 0.75/0.10 \\
 & $q=\frac12$ & 0.37/0.74 & 0.26/0.43 & 0.89/1.00 & 0.60/0.37 & 0.39/0.38 & 0.09/0.04 \\
pruned, $\beta=0$ & null & 4/12 & 10/9 & 11/8 & 15/4 & 11/12 & 10/7 \\
 & $q=1$ & 1.00/1.00 & 1.00/1.00 & 1.00/1.00 & 1.00/0.27 & 1.00/0.89 & 0.14/0.18 \\
 & $q=\frac12$ & 0.39/0.62 & 0.28/0.67 & 0.84/0.98 & 0.34/0.15 & 0.30/0.31 & 0.11/0.08 \\
pruned, $\beta=2$ & null & 11/18 & 9/9 & 9/6 & 9/7 & 9/9 & 12/8 \\
 & $q=1$ & 1.00/1.00 & 0.88/0.62 & 1.00/1.00 & 1.00/1.00 & 1.00/1.00 & 1.00/0.90 \\
 & $q=\frac12$ & 0.27/0.36 & 0.17/0.13 & 0.85/0.98 & 0.50/0.96 & 0.38/0.70 & 0.20/0.19 \\
pyramid, occupied & null & 11/11 & 16/9 & 14/7 & 12/12 & 6/9 & 12/5 \\
 & $q=1$ & 1.00/1.00 & 0.97/1.00 & 1.00/1.00 & 0.88/0.96 & 0.99/0.98 & 0.17/0.17 \\
 & $q=\frac12$ & 0.40/0.71 & 0.20/0.55 & 0.93/1.00 & 0.20/0.31 & 0.35/0.43 & 0.08/0.08 \\
pyramid, full & null & 9/16 & 15/8 & 5/5 & 8/8 & 10/10 & 6/19 \\
 & $q=1$ & 1.00/1.00 & 0.99/1.00 & 1.00/1.00 & 1.00/1.00 & 1.00/1.00 & 1.00/0.29 \\
 & $q=\frac12$ & 0.34/0.70 & 0.19/0.51 & 0.87/0.98 & 0.56/0.54 & 0.46/0.66 & 0.27/0.08 \\
\midrule
histograms & null & 16/9 & 11/10 & 6/6 & 13/11 & 11/14 & 6/9 \\
 & $q=1$ & 1.00/1.00 & 1.00/1.00 & 1.00/1.00 & 1.00/0.65 & 0.98/0.97 & 0.20/0.14 \\
 & $q=\frac12$ & 0.64/0.82 & 0.60/0.77 & 0.94/0.98 & 0.39/0.36 & 0.34/0.43 & 0.06/0.07 \\
pers.\ image, log & null & 4/12 & 12/7 & 15/13 & 9/7 & 4/5 & 6/9 \\
 & $q=1$ & 1.00/1.00 & 1.00/1.00 & 1.00/1.00 & 0.97/0.48 & 1.00/0.94 & 0.17/0.18 \\
 & $q=\frac12$ & 0.59/0.71 & 0.48/0.88 & 0.96/1.00 & 0.32/0.17 & 0.35/0.42 & 0.08/0.13 \\
pers.\ image, linear & null & 16/12 & 17/11 & 9/10 & 8/7 & 6/10 & 12/11 \\
 & $q=1$ & 1.00/1.00 & 1.00/1.00 & 1.00/1.00 & 0.96/0.87 & 0.99/1.00 & 0.22/0.27 \\
 & $q=\frac12$ & 0.55/0.65 & 0.36/0.74 & 0.93/0.99 & 0.23/0.28 & 0.38/0.53 & 0.04/0.08 \\
ATOL & null & 11/10 & 13/14 & 11/8 & 7/10 & 14/9 & 11/8 \\
 & $q=1$ & 1.00/1.00 & 0.97/1.00 & 1.00/1.00 & 0.89/0.35 & 0.73/0.67 & 0.13/0.09 \\
 & $q=\frac12$ & 0.35/0.67 & 0.21/0.72 & 0.91/1.00 & 0.15/0.09 & 0.15/0.26 & 0.04/0.08 \\
sliced $W_1$ test & null & -- & -- & -- & 10 & 10 & 14 \\
 & $q=1$ & -- & -- & -- & 1.00 & 1.00 & 0.51 \\
 & $q=\frac12$ & -- & -- & -- & 0.64 & 0.68 & 0.07 \\
\bottomrule
\end{tabular}

\caption{Pure pilots, which know the alternative: permutation-calibrated band/quadratic test ($500$
permutations), rejections under the null as counts out of $200$ draws (expected $10$), and rejection rate at
prevalence $q=1$ and $\frac12$ ($100$ draws), $20$ diagrams per group. The
sliced $W_1$ test compares the two mean diagrams with $8$ directions and $200$ permutations, on the
orbit diagrams only.}\label{tab:permfull}
\end{table}

\subsection{A heuristic for the exponent}\label{sec:choosep}

The coordinates $\int\varphi_k^\beta\,d\mu$, $\beta\ge0$, form one family: $\beta=0$ counts the points in a window,
$\beta=1$ is the embedding of \cref{sec:prelim}, larger $\beta$ weights the points deep in a window. Only
$0<\beta\le1$ is covered by a bound (\cref{prop:snowflake}, with $\Pers_\beta<\infty$); window counts
and $\beta>1$ are not. For a
two-sample test the best weight on a window is, to first order, the relative difference
$d\xi/d\mu$, so the useful exponent depends on how that difference grows with the distance to the
diagonal. As a heuristic, for each $\beta$ in $\{0,\frac12,1,2\}$, the exponents we ran, we predict the
power of the band and of the quadratic test from the pilot diagrams only, given the evaluation design (prevalence $\frac12$, $20$ diagrams per group), and use
the $\hat\beta$ with the larger prediction. The evaluation diagrams never see the choice, so the level
is that of the test at a fixed exponent. The prediction (\cref{app:choosep}) uses cross-fitted
standardized effects, the variance of the mixed group, and the weighted chi-square law of the
unstudentized quadratic test.

\begin{figure}[h]
\centering
\includegraphics[width=\textwidth]{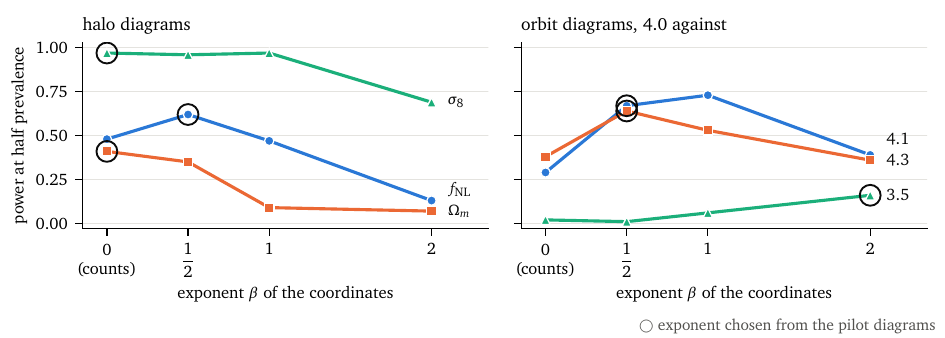}
\caption{Power of the band at prevalence $\frac12$ against the exponent $\beta$ of the coordinates, pruned
ladder with $K\le99$, on the halo and the orbit diagrams (three contrasts each); circled, the
exponent picked by the pilot heuristic. On the halo diagrams power favors
$\beta\le\frac12$, window counts included; on the orbit diagrams $\beta\ge\frac12$.}\label{fig:powerp}
\end{figure}

\Cref{fig:powerp} shows the effect of the exponent and \cref{tab:phat} compares $\hat\beta$ with $\beta=1$
on the same landmarks; all four exponents are in \cref{tab:pfull}. On the halo diagrams $\hat\beta<1$ in
almost every case: window counts for $\Omega_m$ and $\sigma_8$ (for $\sigma_8$ every prediction is
$1.00$, so the choice is a tie-break), and $\beta=\frac12$ for $\fnl$ with the band. For the pruned ladder
this raises the power for $\Omega_m$ from $\NphatPrunOmBandOne$ to $\NphatPrunOmBandHat$ with the band,
at an exponent outside our bounds; the histograms reach $\NpowHistOm$. On the orbit diagrams larger
exponents appear: $\hat\beta=2$ for the quadratic test with the pruned ladder on the first contrast,
which reaches $\NphatPrunAQuadHat$ against $\NphatPrunAQuadOne$ at $\beta=1$. Over the cases where the
exponent matters, which we defined after the fact as powers differing by more than $0.2$, $\hat\beta$ is
within $0.07$ of the best exponent in $\NphatBandHit$ of $\NphatBandN$ cases with the band and
$\NphatQuadHit$ of $\NphatQuadN$ with the quadratic test. Null rates at the chosen exponents are
$\NphatNullHaloBandMin$ to $\NphatNullHaloBandMax$ (band) and $\NphatNullHaloQuadMin$ to $\NphatNullHaloQuadMax$
(quadratic) on the halo diagrams, and $\NphatNullOrbitBandMin$ to $\NphatNullOrbitBandMax$ and
$\NphatNullOrbitQuadMin$ to $\NphatNullOrbitQuadMax$ on the orbit diagrams.

The heuristic is not reliable. Frozen, without the prevalence (it assumes $q=1$), with unlabeled
pilots and common draws, it is within $0.07$ of the best fixed exponent in $7$ of $12$ cells
(six contrasts, two tests) for the pruned ladder, against $6$ of $12$ for always taking
$\beta=\frac12$; it misses $\beta=2$ for the quadratic test on the orbit diagrams. Its earlier evaluation
was not clean either. We revised the predictor twice
after comparing its predictions with evaluation results (cross-fitting against the winner's curse,
then the spread of the mixed group); it is given the true prevalence and pilots of the shifted
population; and restricted to the exponents run, its choice differs in $14$ of $36$ cases from the
maximum over its own grid. Against fixed rules it does well with the quadratic test only: run on its
own grid (the pruned ladder, with $\beta\in\{\frac14,\frac34,\frac52,3\}$ added) it is within $0.07$ of the
best in $5$ of $6$ quadratic-test cases, where no fixed exponent does better than $3$ of $6$; with the
band, always taking $\beta=\frac12$ does as well as the heuristic ($7$ of $8$ cases against $8$ of $8$
restricted, $4$ of $6$ on its grid). The predicted powers are far from the observed ones (for $\fnl$ with
the ladder, $0.98$ against $0.52$ at $\beta=1$), choices often turn on differences of a few thousandths,
and on one orbit contrast with the ladder the predicted order of the exponents is the reverse of the
observed one. On the slice stacks of \cref{sec:boss} it falls well short of the best fixed exponent
for the quadratic test, and on a synthetic family where windows hold single features it fails for
the pyramid (\cref{tab:synth}). The quadratic test with $\beta=\frac12$ on the small orbit diagrams has
null rates up to $\NorbQuadHalfNullMax$, with the asymptotic chi-square-mixture calibration; calibrated by permutation it holds the level.

\begin{table}[t]
\centering\scriptsize\setlength{\tabcolsep}{2.2pt}
\begin{tabular}{llcccccc}
\toprule
 & & \multicolumn{3}{c}{halos} & \multicolumn{3}{c}{orbits, $4.0$ against} \\
\cmidrule(lr){3-5}\cmidrule(lr){6-8}
landmarks & exponent & $f_{\rm NL}$ & $\Omega_m$ & $\sigma_8$ & $4.1$ & $4.3$ & $3.5$ \\
\midrule
ladder, $s{=}1$ & $\beta=1$ & $0.52$ ($0.53$) & $0.22$ ($0.38$) & $0.97$ ($1.00$) & $0.06$ ($0.07$) & $0.08$ ($0.35$) & $0.03$ ($0.12$) \\
 & $\hat\beta$ & $0.55$ ($0.60$) & $0.26$ ($0.66$) & $0.99$ ($1.00$) & $0.11$ ($0.09$) & $0.04$ ($0.26$) & $0.00$ ($0.11$) \\
 & {\tiny $\hat\beta$} & {\tiny $\frac12$ ($\frac12$)} & {\tiny $0$ ($0$)} & {\tiny $0$ ($0$)} & {\tiny $0$ ($\frac12$)} & {\tiny $2$ ($\frac12$)} & {\tiny $2$ ($0$)} \\
\midrule
pruned ladder & $\beta=1$ & $0.47$ ($0.58$) & $0.09$ ($0.33$) & $0.97$ ($1.00$) & $0.73$ ($0.25$) & $0.53$ ($0.16$) & $0.06$ ($0.14$) \\
 & $\hat\beta$ & $0.62$ ($0.58$) & $0.41$ ($0.68$) & $0.97$ ($1.00$) & $0.67$ ($0.86$) & $0.64$ ($0.24$) & $0.16$ ($0.14$) \\
 & {\tiny $\hat\beta$} & {\tiny $\frac12$ ($1$)} & {\tiny $0$ ($0$)} & {\tiny $0$ ($0$)} & {\tiny $\frac12$ ($2$)} & {\tiny $\frac12$ ($\frac12$)} & {\tiny $2$ ($2$)} \\
\midrule
pyramid & $\beta=1$ & $0.59$ ($0.65$) & $0.20$ ($0.49$) & $0.99$ ($1.00$) & $0.23$ ($0.23$) & $0.15$ ($0.23$) & $0.05$ ($0.12$) \\
 & $\hat\beta$ & $0.66$ ($0.82$) & $0.34$ ($0.67$) & $0.99$ ($0.99$) & $0.25$ ($0.23$) & $0.25$ ($0.23$) & $0.05$ ($0.06$) \\
 & {\tiny $\hat\beta$} & {\tiny $\frac12$ ($2$)} & {\tiny $0$ ($0$)} & {\tiny $0$ ($0$)} & {\tiny $\frac12$ ($1$)} & {\tiny $0$ ($1$)} & {\tiny $2$ ($0$)} \\
\bottomrule
\end{tabular}

\caption{Power at half prevalence with $\beta=1$ and with the exponent $\hat\beta$ chosen from the pilot
diagrams, $K\le99$: band, and quadratic test in parentheses (each with its own $\hat\beta$, small
print); designs of \cref{tab:power,tab:powerorb}.}\label{tab:phat}
\end{table}

\subsection{Localization}\label{sec:local}

We plant known differences in the degree-$1$ halo diagrams of the $\fnl$ contrast. \emph{Disks}:
every diagram of the second group receives a Poisson number of points, mean $\lambda$ among
\NnHone, uniform on a disk. \emph{Far}: center $(28,36)$, radius $\rho=3$, half-persistence $4$,
above $99\%$ of the points. \emph{Near}: a disk at the median of $m$ and the $75\%$ quantile of
half-persistence ($0.82$), radius $\rho=0.41$. \emph{Bulk shift}: in a region $R$ fixed from pilot
diagrams, a band of $m$ around its median and $\delta$ between its $20\%$ and $50\%$ quantiles (low)
or its $75\%$ and $90\%$ quantiles (high), the points of the second group have $\delta$ multiplied by
$1+\eta$, with $\eta$ such that $\nxi$, computed on $40$ logarithmic bins of $\delta$, is a given share of
the persistence of $R$ ($\eta=0.04$ for $10\%$ in the low region; $\OT$ is then at most $\eta$ times
the persistence of $R$); a reported window is false if it misses $R$ with its
heights widened by $1+\eta$. \emph{Main design}: placement and scale pilots without planted points, $160$ diagrams per group, $500$
draws, and the step-down permutation band of Westfall and Young (maxT, $500$ permutations,
$p=(1+\#)/(1+B)$).

\paragraph*{The full family and refinement.} The row ``TEMPLE, all radii'' of \cref{tab:locperm} uses the
windows of the TEMPLE test above ($K=10{,}967$ on this diagram type). To isolate \cref{prop:refine} we also
ran the Whitney layer of $\cH$ above the lowest height giving $400$ hats at depth $0$ ($h_0=0.375$; $K=312$
hats on the pilots) and its refinements of depth $1$ and $2$ at the same height ($K=1{,}556$ and $6{,}333$), in
the same design and draws. All three report the disks in $0.94$ to $1.00$ of the draws, with false rates
$0.03$ to $0.06$; the Hausdorff distance of the finest report to the near disk falls from $1.07$ to $0.66$ and
$0.64$ disk radii, and to the far disk from $1.55$ to $1.00$, as refinement restores resolution inside the
layer. The bulk shift lies below $h_0$, which the refined windows do not reach: they report it in $0.32$,
$0.18$ and $0.13$ of the draws, the added coordinates only adding multiplicity. The full family, which
reaches the diagonal at every radius, reports it in every draw, its finest windows within $0.81$ heights.

Fitted on the pilots of both groups, the default behaves the same (near disk $0.06$, bulk shift
$0.05$, every report false); a full pyramid with $K\approx400$ reports the near disk in every draw, its
finest windows $3.8$ radii away, but the bulk shift only at the null rate. In this design the default never reports the near disk (rate $0.05$ at $\lambda$ from $5$ to $160$,
every report false), the pyramids need $\lambda\ge40$ and their finest windows lie $8$ to $13$
radii from it, and the ladders report it from $\lambda\approx10$ to $20$, the ladder with $s=1.5$
and $K\approx400$ at $0.84$ already for $\lambda=10$. In the low region the $4\%$ shift ($\nxi$ $10\%$ of the persistence of $R$) is
reported by the ladder with $s=1.5$ in $95\%$ of the draws at $K\approx99$ and in all at
$K\approx400$, by the ladder with $s=1$ and the pruned ladder in $33$ and $23\%$, and by the default and both
pyramids at the null rate, nearly every report false. In the high region every configuration, the default
included, reports a shift of $10\%$ in $40$ to $96\%$ of the draws and one of $15\%$ in $97$ to
$100\%$: the default fails where its windows do not reach, not elsewhere. Over all these settings,
$\lambda$ from $5$ to $160$ and shares from $6$ to $15\%$, some reported window is false in $2$ to $7\%$ of
the draws.

\emph{Earlier design} (pilots of the pure alternative, bootstrap step-down band, $\lambda=160$,
\cref{tab:local}): the default localizes the far disk to within half its radius and does not see the
near disk, its report rate there at most $\NlocNearPalRep$, the level, even with $640$ planted points
per diagram (\cref{tab:locallam}).
The ladders see both. Their balls are nested across rungs, so a strong difference is
reported by coarse windows as well, and the union of all reported balls is large. The
\emph{finest-scale report} drops a reported ball that contains the center of a smaller reported
ball; it is a subset of the reported balls, so it keeps the guarantee of \cref{prop:where}. With it
the ladder with $K\approx400$ locates the far disk to $\NlocFarLadFin\rho$ and the near disk to
$\NlocNearLadFin\rho$. The resolution of a ladder is relative: a window has the size of its height.
Error control for the windows needs the band to control the familywise error under partial nulls.
In the planted designs, conditional on the independent pilot sample, the coordinates of the windows disjoint
from the perturbation region are jointly exchangeable between groups (the same law for each window separately
would not suffice). The permutation step-down procedure therefore controls, at level $0.05$, the probability of
reporting any window disjoint from that region; for the bulk shift the region contains both the original and
the displaced locations (the heights widened by $1+\eta$). The bootstrap step-down band gives $5$ to $9\%$.
A rejected window indicates a difference somewhere within it, not throughout it; its sign is that of the
weighted contrast, and the union of reported windows is not a confidence region for the support of the difference.
The pilots here contain no planted perturbation, but the regions of the bulk shift are chosen from pilot
quantiles; in the detection experiments, by contrast, the mixture pilots contain shifted diagrams.

\begin{figure}[t]
\centering\includegraphics[width=\linewidth]{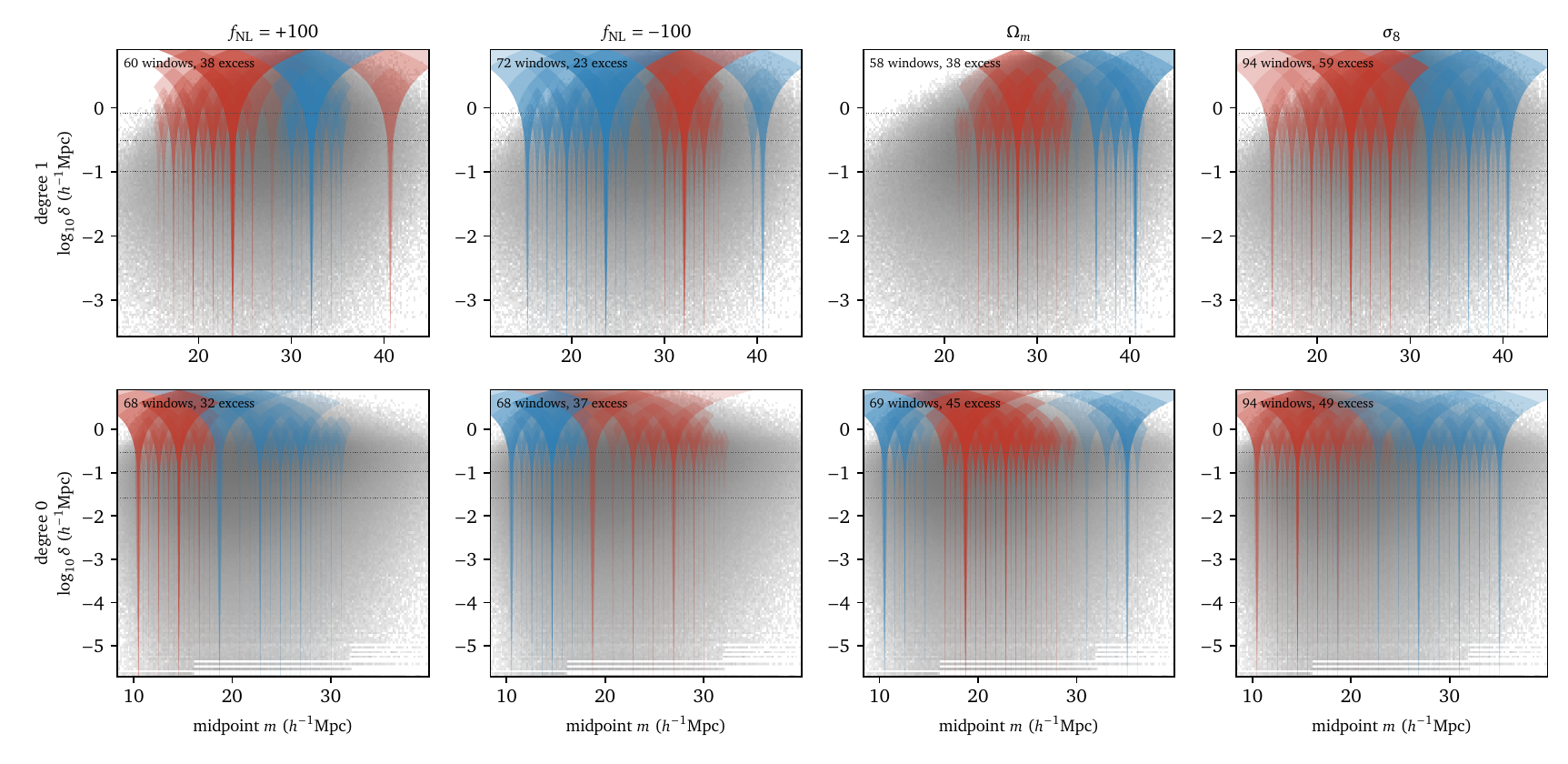}
\caption{Rejected windows of the ladder with $s=1$ on the real contrasts, degree $1$ (top) and $0$
(bottom), coloured by the sign of the mean difference over the fiducial point density; $500$ fiducial
against $400$ shifted boxes, Westfall--Young step-down.}\label{fig:windowsreal}
\end{figure}

\paragraph*{The real contrasts.} Fiducial boxes $500$ to $999$ against boxes $0$ to $399$ of
$\fnl=+100$, and against the same range of $\fnl=-100$, all six diagram types, placements
from mixture pilots, one Westfall--Young family over all windows of all types ($B=1000$), with each
window studentized by the variances of the two groups separately (Welch), since the groups have
unequal sizes; the pooled band gives the same counts within three windows. The ladder
with $s=1$ rejects $404$ of its $590$ windows for $+100$ and $442$ for $-100$, the full pyramid $197$
and $217$ (counts from a step-down whose familywise error reaches $0.18$ for it under unequal variances, below,
so these two counts are not error-controlled), in every degree and at both mass thresholds. We split the rejected windows by the birth
quantile $F_b$ of their center among the points of their diagram type. For $+100$ the summed
$z$-statistics of the ladder with $s=1$ over windows with $F_b<\frac13$ are $+738$, $+762$, $+532$ in
degrees $0$, $1$, $2$, and over the others $-568$, $-333$, $-177$; for $-100$ they are $-821$, $-876$,
$-605$ and $+590$, $+339$, $+158$. The ladder with $s=1.5$, the pruned ladder and both pyramids show
the same pattern and the same flip in every degree, except the later-born windows of degree $2$
of the full pyramid, few and near zero in sum for both signs. A ladder's windows all touch the diagonal by construction; of the
pyramids' rejected windows, which need not, $34$ to $78\%$ do, so the difference lies along the
diagonal without being confined to it. With $900$ boxes nearly every window of the bulk is
significant: the windows give the sign of the difference across the diagram rather than isolate a
small region. The same design for $\Omega_m$ and $\sigma_8$ (\cref{fig:windowsreal}): the ladder rejects
$243$ and $563$ windows. Summarizing each contrast by the signed $z$ on a $3\times3$ grid of birth third
and window height, $\sigma_8$ correlates with $\fnl=+100$ at $+0.90$ to $+0.95$ in every degree, $\fnl=-100$
at $-1.00$, and $\Omega_m$ at $-0.74$ in degree $0$, $+0.2$ in degree $1$ and $+0.4$ in degree $2$: the windows separate
$\Omega_m$ from $\fnl$, not $\fnl$ from $\sigma_8$. To check the studentized step-down, we compared $250$
against $200$ fiducial boxes ($200$ draws) with equal laws and with the standard deviation of the second
group doubled at equal mean: its familywise error is $0.03$ to $0.085$ and $0.025$ to $0.04$ for the ladders,
the pruned ladder and the occupied pyramid, where the pooled band reaches $0.06$ to $0.10$ under
unequal variances. Under equal laws the full pyramid's familywise error is $0.040$ (pooled) and $0.035$ (Welch),
as exchangeability guarantees; with the second group's spread doubled both reach $0.18$: the studentized
permutation test is only asymptotically valid under unequal variances, and the full pyramid's nearly empty
windows are too far from that regime (the Welch variances are recomputed under every permutation). Both $\fnl$ contrasts share the fiducial boxes, and the boxes $0$ to $399$ of $\fnl=+100$ and
$-100$ share their initial conditions box by box, so the flip is not an independent replication. The
split at $F_b=\frac13$ is a summary of the windows chosen after they were computed.

\begin{table}[t]
\centering\footnotesize\setlength{\tabcolsep}{4pt}
\begin{tabular}{lclcccccc}
\toprule
 & & & \multicolumn{3}{c}{far disk} & \multicolumn{3}{c}{near disk} \\
\cmidrule(lr){4-6}\cmidrule(lr){7-9}
configuration & $K\le$ & reported & report & within & $d_H/\rho$ & report & within & $d_H/\rho$ \\
\midrule
default & $99$ & all & $1.00$ & $1.00$ & $0.50$ & $0.04$ & -- & -- \\
 &  & finest & $1.00$ & $1.00$ & $0.50$ & $0.04$ & -- & -- \\
ladder, $s{=}1.5$ & $400$ & all & $1.00$ & $0.40$ & $3.77$ & $1.00$ & $0.74$ & $1.25$ \\
 &  & finest & $1.00$ & $1.00$ & $0.63$ & $1.00$ & $0.72$ & $1.25$ \\
pruned ladder & $400$ & all & $1.00$ & $0.42$ & $3.77$ & $1.00$ & $0.34$ & $2.50$ \\
 &  & finest & $1.00$ & $0.65$ & $1.43$ & $1.00$ & $0.58$ & $2.12$ \\
pyramid & $400$ & all & $1.00$ & $0.52$ & $1.87$ & $1.00$ & $0.04$ & $14.00$ \\
 &  & finest & $1.00$ & $1.00$ & $0.37$ & $1.00$ & $0.29$ & $2.38$ \\
\bottomrule
\end{tabular}

\caption{Earlier design (pilots of the pure alternative, bootstrap step-down band). Localization of a planted disk of radius $\rho$ in the halo diagrams, $100$ draws. Report:
fraction of draws with a reported difference. Within: share of the reported region within $2\rho/3$
of the disk. $d_H/\rho$: median Hausdorff distance. ``Finest'': the finest-scale
report.}\label{tab:local}
\end{table}

\subsection{Slice stacks of point clouds}\label{sec:boss}

The slice-stack embedding of~\cite{Majhi2026-complex} restricts a two-parameter module to a net of
lines and stacks a landmark embedding of each slice (\cref{sec:slices}). We take its Orbit5k setting:
the alpha complex weighted by the distance to measure with $10$ neighbors, its net of eight lines,
and its classes, $\rho=4.0$ against $4.1$, $4.3$ and $3.5$. COMPLEX keeps the $50$ longest bars of each
slice; the full slice diagrams have medians from $98$ to $1{,}803$ points, so it discards from half
to $97\%$ of them, mostly short-lived. We compare, with about $99$ landmarks per slice, unlabeled
pilots, common draws and permutation-calibrated tests, COMPLEX's own configuration (PALACE placement,
uncapped, $\alpha=4$, on its truncated diagrams) and its placement on the full diagrams, the pruned
ladder on the full diagrams with $\beta\in\{\frac12,1,2\}$ and with the pilot heuristic of
\cref{sec:choosep}, histograms of births and deaths per slice, and the sliced Wasserstein test on the
slice diagrams (\cref{tab:complex}). For classification we use the classifier
of~\cite{Majhi2026-complex} (a tuned radial-basis SVM, ten folds, $200$ landmarks per slice): COMPLEX
reaches $\NcpxAccComplex\%$, the pruned ladder $\NcpxAccTempleOne\%$ with $\beta=1$ and
$\NcpxAccTemplePhat\%$ with the heuristic exponent, which predicts test power, not accuracy.
The pruned ladder with $\beta=1$, fixed in advance, matches COMPLEX's own configuration on $4.1$
($\NcpxTOneBandA$ against $\NcpxRecipeBandA$, band) and trails it on $4.3$ ($\NcpxTOneBandB$ against
$\NcpxRecipeBandB$) and $3.5$; the sliced Wasserstein test leads on $4.1$ and $4.3$.

\begin{table}[t]
\centering\scriptsize\setlength{\tabcolsep}{2.2pt}
\begin{tabular}{lcccccc}
\toprule
 & \multicolumn{2}{c}{$4.0$ against $4.1$} & \multicolumn{2}{c}{$4.0$ against $4.3$} & \multicolumn{2}{c}{$4.0$ against $3.5$} \\
\cmidrule(lr){2-3}\cmidrule(lr){4-5}\cmidrule(lr){6-7}
configuration & null & $q=\frac12$ & null & $q=\frac12$ & null & $q=\frac12$ \\
\midrule
COMPLEX recipe & 10/12 & 0.49/0.35 & 7/6 & 0.49/0.64 & 10/13 & 0.32/0.18 \\
COMPLEX placement, all bars & 6/11 & 0.26/0.15 & 7/12 & 0.26/0.18 & 9/18 & 0.09/0.07 \\
TEMPLE, $\beta=\frac12$ & 9/10 & 0.39/0.38 & 11/13 & 0.36/0.58 & 10/13 & 0.12/0.10 \\
TEMPLE, $\beta=1$ & 8/12 & 0.49/0.66 & 12/13 & 0.30/0.58 & 11/18 & 0.22/0.25 \\
TEMPLE, $\beta=2$ & 12/15 & 0.50/0.61 & 9/10 & 0.22/0.68 & 7/14 & 0.24/0.62 \\
TEMPLE, $\hat\beta$ (band) & 8/14 & 0.54/0.22 & 9/12 & 0.37/0.59 & 8/11 & 0.24/0.31 \\
TEMPLE, $\hat\beta$ (quadratic) & 9/14 & 0.54/0.22 & 9/12 & 0.33/0.65 & 6/13 & 0.20/0.62 \\
histograms & 11/7 & 0.30/0.46 & 7/12 & 0.52/0.75 & 11/19 & 0.05/0.06 \\
sliced $W_1$ test & 14 & 0.70 & 13 & 0.85 & 13 & 0.15 \\
\bottomrule
\end{tabular}

\caption{Slice stacks of Orbit5k point clouds, eight slices, about $99$ landmarks per slice:
mixture pilots, common draws, permutation-calibrated band/quadratic test, rejections under the
null as counts out of $200$ draws (expected $10$), and rejection rate at prevalence $q=\frac12$ ($100$ draws), $20$ diagrams per group.}\label{tab:complex}
\end{table}

\section{Additional tables}\label{app:tables}

\Cref{tab:audit} is the audit of \cref{sec:audit}. \Cref{tab:hypall} gives the quantities of
\cref{thm:two} for the six halo diagram types and the three contrasts, for the ladder with $s=1.5$
and $K\approx99$. \Cref{tab:powerall} gives the power of the configurations not shown in
\cref{tab:power}, \cref{tab:powerquad,tab:powerquadorb} the rejection rates of the quadratic test,
and \cref{tab:null20} the null rates at the group size of the power estimates.
\Cref{tab:localvar} gives the localization of the planted disks by the other configurations, and
\cref{tab:locallam} the effect of the number of planted points.

The quadratic test pools the coordinates and reports no window, and it behaves differently from the
band (null rates between $\NquadLevelMin$ and $\NquadLevelMax$ over the configurations of the two
tables). On the halo diagrams it is at least as powerful as the band for every capped configuration,
and a larger budget does not cost it power: at half prevalence the pyramid with $K\approx400$
reaches $\NquadPyrBigLC$, $\NquadPyrBigOm$ and $\NquadPyrBigSe$, against $\NquadHistLC$,
$\NquadHistOm$ and $\NquadHistSe$ for the histograms. The persistence image gains the most from it
($\NquadPimgLC$, $\NquadPimgOm$ and $\NquadPimgSe$, against $\NpowPimgLC$, $\NpowPimgOm$ and
$\NpowPimgSe$ with the band). On the orbit diagrams the order is reversed for
the pruned ladder: $\NquadOrbPrunHalfA$ against $\NorbPrunHalfA$ for the band on the first contrast.

\begin{table}[h]
\centering\footnotesize\setlength{\tabcolsep}{2.2pt}
\begin{tabular}{lcccccc}
\toprule
 & points & admis- & \multicolumn{2}{c}{median $\|\Phi(A)-\Phi(B)\|/c_\tau$ (coherent)} & points & persistence \\
\cmidrule(lr){4-5}
configuration & below $\tau/2$ & sible & two populations & one population & uncovered & read \\
\midrule
default, $K=98$ & $0.36$ & no & $190$ ($1.00$) & $197$ ($1.00$) & $0.99$ & $0.003$ \\
ladder, $K=98$ & $0.62$ & no & $2120$ ($1.00$) & $2000$ ($1.00$) & $0.01$ & $0.50$ \\
ladder, $K=399$ & $0.32$ & no & $8650$ ($1.00$) & $8230$ ($1.00$) & $0.01$ & $0.54$ \\
\bottomrule
\end{tabular}
\caption{The bottleneck certificate on the degree-$0$ diagram of all halos ($6.4\times10^4$ points
per box), fiducial against $\fnl=+100$. Persistence read:
$\sum_x\max_k\varphi_k(x)/\sum_x\delta(x)$.}\label{tab:audit}
\end{table}

\begin{table}[h]
\centering\scriptsize\setlength{\tabcolsep}{2.2pt}
\begin{tabular}{llccccccc}
\toprule
contrast & diagram & $\|\xi\|_\delta$ (\%) & tail & $\kappa$ & $o$ & $\theta$ & distortion & guaranteed \\
\midrule
$f_{\rm NL}$ & $\geq50$, $H_0$ & $2.6$--$3.0$ & $0.040$--$0.23$ & $0.47$--$0.55$ & $1.3$--$1.7$ & $0.82$--$0.96$ & $16$--$19$ & $3.0$ \\
 & $\geq50$, $H_1$ & $2.8$--$3.2$ & $0$--$0.16$ & $0.51$--$0.59$ & $1.8$--$2.2$ & $0.80$--$0.89$ & $27$--$31$ & $3.5$ \\
 & $\geq50$, $H_2$ & $1.7$--$2.5$ & $0$--$0.36$ & $0.41$--$0.65$ & $1.3$--$2.4$ & $0.83$--$1.0$ & $16$--$23$ & $2.2$ \\
 & $\geq202$, $H_0$ & $9.1$--$9.8$ & $0.057$--$0.15$ & $0.51$--$0.54$ & $1.6$--$1.8$ & $0.77$--$0.83$ & $13$--$14$ & $3.4$ \\
 & $\geq202$, $H_1$ & $10$--$11$ & $0$--$0.10$ & $0.55$--$0.60$ & $1.9$--$2.2$ & $0.86$--$0.90$ & $31$--$34$ & $4.3$ \\
 & $\geq202$, $H_2$ & $5.5$--$7.2$ & $0$--$0.30$ & $0.45$--$0.65$ & $1.4$--$2.3$ & $0.80$--$1.0$ & $14$--$19$ & $2.5$ \\
\midrule
$\Omega_m$ & $\geq50$, $H_0$ & $1.8$--$2.2$ & $0.068$--$0.34$ & $0.47$--$0.62$ & $1.5$--$2.1$ & $0.89$--$1.0$ & $19$--$23$ & $2.8$ \\
 & $\geq50$, $H_1$ & $3.4$--$3.8$ & $0$--$0.13$ & $0.54$--$0.59$ & $1.6$--$1.9$ & $0.70$--$0.76$ & $19$--$21$ & $3.3$ \\
 & $\geq50$, $H_2$ & $4.0$--$4.4$ & $0.036$--$0.18$ & $0.51$--$0.56$ & $1.7$--$1.9$ & $0.93$--$1.0$ & $21$--$24$ & $3.9$ \\
 & $\geq202$, $H_0$ & $2.8$--$4.0$ & $0$--$0.33$ & $0.42$--$0.66$ & $1.2$--$2.3$ & $0.68$--$1.0$ & $11$--$16$ & $1.9$ \\
 & $\geq202$, $H_1$ & $1.5$--$3.3$ & $0$--$0.56$ & $0.25$--$1.0$ & $1.0$--$4.6$ & $0.62$--$1.0$ & $18$--$42$ & $0.69$ \\
 & $\geq202$, $H_2$ & $0.72$--$3.5$ & $0$--$0.82$ & $0.17$--$1.0$ & $1.0$--$6.7$ & $0.46$--$1.0$ & $12$--$62$ & $0.14$ \\
\midrule
$\sigma_8$ & $\geq50$, $H_0$ & $7.4$--$7.6$ & $0.16$--$0.18$ & $0.47$ & $1.6$ & $0.74$--$0.75$ & $10$ & $2.9$ \\
 & $\geq50$, $H_1$ & $10$--$11$ & $0.049$--$0.070$ & $0.57$--$0.58$ & $1.9$ & $0.81$--$0.82$ & $25$ & $4.4$ \\
 & $\geq50$, $H_2$ & $7.9$--$8.1$ & $0.11$--$0.15$ & $0.54$--$0.55$ & $1.7$--$1.8$ & $0.96$--$0.99$ & $18$--$19$ & $4.5$ \\
 & $\geq202$, $H_0$ & $17$ & $0.11$--$0.13$ & $0.52$ & $1.8$ & $0.86$--$0.87$ & $15$ & $3.9$ \\
 & $\geq202$, $H_1$ & $24$ & $0.038$--$0.057$ & $0.57$--$0.58$ & $1.9$ & $0.84$--$0.85$ & $26$ & $4.6$ \\
 & $\geq202$, $H_2$ & $20$--$21$ & $0.074$--$0.11$ & $0.55$--$0.57$ & $1.6$--$1.7$ & $0.96$--$0.98$ & $19$--$20$ & $4.8$ \\
\bottomrule
\end{tabular}

\caption{As \cref{tab:hyp}, ladder with $K\approx99$, all diagram types (mass threshold in
particles, homological degree) and contrasts. $\nxi$: as a share of the total persistence
[cross-fitted, plug-in], in percent; distortion and guaranteed in units of $10^{-3}$.}\label{tab:hypall}
\end{table}

\begin{table}[h]
\centering\footnotesize\setlength{\tabcolsep}{2.8pt}
\begin{tabular}{lcccccccccc}
\toprule
 & & \multicolumn{3}{c}{$f_{\rm NL}$} & \multicolumn{3}{c}{$\Omega_m$} & \multicolumn{3}{c}{$\sigma_8$} \\
\cmidrule(lr){3-5}\cmidrule(lr){6-8}\cmidrule(lr){9-11}
configuration & $K\le$ & null & $q=1$ & $q=0.5$ & null & $q=1$ & $q=0.5$ & null & $q=1$ & $q=0.5$ \\
\midrule
default, class-aware & $99$ & $0.030$ & $0.87$ & $0.13$ & $0.070$ & $0.31$ & $0.09$ & $0.020$ & $1.00$ & $0.66$ \\
default, on the bulk & $99$ & $0.045$ & $0.86$ & $0.21$ & $0.055$ & $0.29$ & $0.03$ & $0.055$ & $1.00$ & $0.72$ \\
default, on the bulk, small $\tau$ & $99$ & $0.015$ & $0.05$ & $0.01$ & $0.075$ & $0.05$ & $0.03$ & $0.055$ & $0.12$ & $0.07$ \\
ladder, half radius & $99$ & $0.045$ & $0.94$ & $0.17$ & $0.010$ & $0.26$ & $0.06$ & $0.060$ & $1.00$ & $0.81$ \\
\midrule
default, on the bulk & $400$ & $0.030$ & $0.41$ & $0.04$ & $0.050$ & $0.18$ & $0.07$ & $0.030$ & $1.00$ & $0.65$ \\
ladder, $s{=}1$ & $400$ & $0.030$ & $1.00$ & $0.29$ & $0.035$ & $0.84$ & $0.08$ & $0.040$ & $1.00$ & $0.93$ \\
ladder, half radius & $400$ & $0.030$ & $0.84$ & $0.10$ & $0.035$ & $0.15$ & $0.01$ & $0.050$ & $1.00$ & $0.65$ \\
\bottomrule
\end{tabular}

\caption{As \cref{tab:power}, for the other placements of the default (class-aware; restricted to
the central $98\%$ of births and deaths; with $\tau$ at the $10\%$ quantile of half-persistence) and
for ladders with radius half the height.}\label{tab:powerall}
\end{table}

\begin{table}[h]
\centering\footnotesize\setlength{\tabcolsep}{4pt}
\begin{tabular}{lclcccccc}
\toprule
 & & & \multicolumn{3}{c}{far disk} & \multicolumn{3}{c}{near disk} \\
\cmidrule(lr){4-6}\cmidrule(lr){7-9}
configuration & $K\le$ & reported & report & within & $d_H/\rho$ & report & within & $d_H/\rho$ \\
\midrule
ladder, $s{=}1.5$ & $99$ & all & $1.00$ & $0.41$ & $3.77$ & $1.00$ & $0.04$ & $12.38$ \\
 &  & finest & $1.00$ & $0.99$ & $0.70$ & $1.00$ & $0.31$ & $2.88$ \\
ladder, $s{=}1$ & $99$ & all & $1.00$ & $0.36$ & $3.27$ & $1.00$ & $0.28$ & $2.50$ \\
 &  & finest & $1.00$ & $0.47$ & $2.07$ & $1.00$ & $0.42$ & $2.00$ \\
ladder, $s{=}1$ & $400$ & all & $1.00$ & $0.39$ & $3.27$ & $1.00$ & $0.21$ & $4.25$ \\
 &  & finest & $1.00$ & $0.55$ & $1.77$ & $1.00$ & $0.26$ & $4.25$ \\
pruned ladder & $99$ & all & $1.00$ & $0.39$ & $3.77$ & $1.00$ & $0.02$ & $17.50$ \\
 &  & finest & $1.00$ & $0.57$ & $1.77$ & $1.00$ & $0.20$ & $4.00$ \\
pyramid & $99$ & all & $1.00$ & $0.32$ & $3.77$ & $1.00$ & $0.01$ & $34.12$ \\
 &  & finest & $1.00$ & $0.97$ & $0.87$ & $1.00$ & $0.12$ & $6.25$ \\
ladder, half radius & $99$ & all & $1.00$ & $0.99$ & $0.80$ & $1.00$ & $0.42$ & $2.50$ \\
 &  & finest & $1.00$ & $0.99$ & $0.80$ & $1.00$ & $0.42$ & $2.50$ \\
ladder, half radius & $400$ & all & $1.00$ & $1.00$ & $0.73$ & $1.00$ & $0.44$ & $2.50$ \\
 &  & finest & $1.00$ & $1.00$ & $0.73$ & $1.00$ & $0.44$ & $2.50$ \\
\bottomrule
\end{tabular}

\caption{As \cref{tab:local}, for the other configurations.}\label{tab:localvar}
\end{table}

\begin{table}[h]
\centering\footnotesize\setlength{\tabcolsep}{2.8pt}
\begin{tabular}{lcccccccccc}
\toprule
 & & \multicolumn{3}{c}{$f_{\rm NL}$} & \multicolumn{3}{c}{$\Omega_m$} & \multicolumn{3}{c}{$\sigma_8$} \\
\cmidrule(lr){3-5}\cmidrule(lr){6-8}\cmidrule(lr){9-11}
configuration & $K\le$ & null & $q=1$ & $q=0.5$ & null & $q=1$ & $q=0.5$ & null & $q=1$ & $q=0.5$ \\
\midrule
default & $99$ & $0.040$ & $1.00$ & $0.35$ & $0.020$ & $0.52$ & $0.06$ & $0.035$ & $1.00$ & $0.99$ \\
default, no cap & $99$ & $0.045$ & $1.00$ & $0.86$ & $0.045$ & $1.00$ & $0.85$ & $0.055$ & $1.00$ & $0.99$ \\
ladder, $s{=}1.5$ & $99$ & $0.050$ & $1.00$ & $0.51$ & $0.065$ & $1.00$ & $0.36$ & $0.035$ & $1.00$ & $0.99$ \\
ladder, $s{=}1$ & $99$ & $0.040$ & $1.00$ & $0.53$ & $0.055$ & $1.00$ & $0.38$ & $0.040$ & $1.00$ & $1.00$ \\
pruned ladder & $99$ & $0.040$ & $1.00$ & $0.58$ & $0.040$ & $1.00$ & $0.33$ & $0.025$ & $1.00$ & $1.00$ \\
pyramid & $99$ & $0.065$ & $1.00$ & $0.65$ & $0.040$ & $1.00$ & $0.49$ & $0.040$ & $1.00$ & $1.00$ \\
\midrule
ladder, $s{=}1.5$ & $400$ & $0.070$ & $1.00$ & $0.60$ & $0.045$ & $0.98$ & $0.29$ & $0.025$ & $1.00$ & $0.94$ \\
pruned ladder & $400$ & $0.045$ & $1.00$ & $0.59$ & $0.055$ & $1.00$ & $0.61$ & $0.020$ & $1.00$ & $1.00$ \\
pyramid & $400$ & $0.045$ & $1.00$ & $0.80$ & $0.035$ & $1.00$ & $0.54$ & $0.015$ & $1.00$ & $1.00$ \\
\midrule
histograms (no windows) & $16$ & $0.035$ & $1.00$ & $0.78$ & $0.045$ & $1.00$ & $0.69$ & $0.040$ & $1.00$ & $1.00$ \\
\midrule
persistence image & $100$ & $0.035$ & $1.00$ & $0.54$ & $0.025$ & $1.00$ & $0.88$ & $0.055$ & $1.00$ & $1.00$ \\
\bottomrule
\end{tabular}

\caption{Halo diagrams: rejection rate of the quadratic test at nominal level $0.05$, in the designs
of \cref{tab:power}.}\label{tab:powerquad}
\end{table}

\begin{table}[h]
\centering\footnotesize\setlength{\tabcolsep}{2.8pt}
\begin{tabular}{lcccccccccc}
\toprule
 & & \multicolumn{3}{c}{$4.0$ / $4.1$} & \multicolumn{3}{c}{$4.0$ / $4.3$} & \multicolumn{3}{c}{$4.0$ / $3.5$} \\
\cmidrule(lr){3-5}\cmidrule(lr){6-8}\cmidrule(lr){9-11}
configuration & $K\le$ & null & $q=1$ & $q=0.5$ & null & $q=1$ & $q=0.5$ & null & $q=1$ & $q=0.5$ \\
\midrule
default & $99$ & $0.070$ & $0.29$ & $0.18$ & $0.060$ & $0.40$ & $0.13$ & $0.030$ & $0.12$ & $0.10$ \\
default, no cap & $99$ & $0.040$ & $0.16$ & $0.11$ & $0.045$ & $0.33$ & $0.14$ & $0.070$ & $0.20$ & $0.15$ \\
ladder, $s{=}1.5$ & $99$ & $0.050$ & $0.50$ & $0.30$ & $0.055$ & $0.89$ & $0.30$ & $0.050$ & $0.37$ & $0.15$ \\
ladder, $s{=}1$ & $99$ & $0.040$ & $0.31$ & $0.07$ & $0.045$ & $0.84$ & $0.35$ & $0.050$ & $0.29$ & $0.12$ \\
pruned ladder & $99$ & $0.055$ & $0.38$ & $0.25$ & $0.040$ & $0.61$ & $0.16$ & $0.060$ & $0.20$ & $0.14$ \\
pyramid & $99$ & $0.040$ & $0.39$ & $0.23$ & $0.040$ & $0.80$ & $0.23$ & $0.060$ & $0.26$ & $0.12$ \\
\midrule
ladder, $s{=}1.5$ & $400$ & $0.045$ & $0.59$ & $0.35$ & $0.040$ & $0.92$ & $0.39$ & $0.085$ & $0.36$ & $0.12$ \\
pruned ladder & $400$ & $0.040$ & $0.35$ & $0.25$ & $0.055$ & $0.57$ & $0.17$ & $0.085$ & $0.14$ & $0.12$ \\
pyramid & $400$ & $0.045$ & $0.36$ & $0.30$ & $0.055$ & $0.88$ & $0.25$ & $0.055$ & $0.22$ & $0.12$ \\
\midrule
histograms (no windows) & $16$ & $0.075$ & $0.33$ & $0.19$ & $0.035$ & $0.53$ & $0.24$ & $0.040$ & $0.20$ & $0.10$ \\
\midrule
persistence image & $100$ & $0.040$ & $0.65$ & $0.19$ & $0.050$ & $1.00$ & $0.40$ & $0.055$ & $0.32$ & $0.06$ \\
\bottomrule
\end{tabular}

\caption{Orbit diagrams: rejection rate of the quadratic test, in the designs of
\cref{tab:powerorb}.}\label{tab:powerquadorb}
\end{table}

\begin{table}[h]
\centering\scriptsize\setlength{\tabcolsep}{1.2pt}
\begin{tabular}{lccccccc}
\toprule
 & & \multicolumn{3}{c}{halos} & \multicolumn{3}{c}{orbits} \\
\cmidrule(lr){3-5}\cmidrule(lr){6-8}
configuration & $K\le$ & $f_{\rm NL}$ & $\Omega_m$ & $\sigma_8$ & $4.0$ / $4.1$ & $4.0$ / $4.3$ & $4.0$ / $3.5$ \\
\midrule
default & $99$ & $4$ ($5$) & $8$ ($5$) & $8$ ($3$) & $7$ ($10$) & $10$ ($5$) & $5$ ($13$) \\
default, no cap & $99$ & $5$ ($11$) & $6$ ($8$) & $6$ ($8$) & $9$ ($8$) & $6$ ($11$) & $6$ ($12$) \\
ladder, $s{=}1.5$ & $99$ & $7$ ($9$) & $5$ ($12$) & $8$ ($6$) & $3$ ($13$) & $8$ ($13$) & $3$ ($11$) \\
ladder, $s{=}1$ & $99$ & $11$ ($8$) & $5$ ($8$) & $7$ ($9$) & $5$ ($14$) & $3$ ($13$) & $4$ ($17$) \\
pruned ladder & $99$ & $9$ ($4$) & $8$ ($7$) & $4$ ($2$) & $6$ ($8$) & $11$ ($10$) & $2$ ($12$) \\
pyramid & $99$ & $4$ ($7$) & $2$ ($7$) & $8$ ($9$) & $11$ ($11$) & $10$ ($12$) & $5$ ($12$) \\
ladder, $s{=}1.5$ & $400$ & $6$ ($10$) & $5$ ($11$) & $5$ ($9$) & $2$ ($12$) & $5$ ($11$) & $5$ ($10$) \\
pruned ladder & $400$ & $6$ ($10$) & $4$ ($4$) & $6$ ($5$) & $4$ ($14$) & $8$ ($15$) & $1$ ($11$) \\
pyramid & $400$ & $8$ ($6$) & $12$ ($10$) & $4$ ($8$) & $5$ ($11$) & $4$ ($9$) & $6$ ($15$) \\
histograms (no windows) & $16$ & $9$ ($6$) & $8$ ($3$) & $13$ ($8$) & $13$ ($6$) & $11$ ($10$) & $11$ ($9$) \\
persistence image & $100$ & $1$ ($6$) & $4$ ($10$) & $4$ ($9$) & $8$ ($5$) & $4$ ($4$) & $6$ ($6$) \\
\bottomrule
\end{tabular}

\caption{Null rejections at nominal level $0.05$ with $20$ reference diagrams per group, the group size of
the power estimates: counts out of $200$ draws (expected $10$), band, and quadratic test in parentheses.}\label{tab:null20}
\end{table}

\begin{table}[h]
\centering\scriptsize\setlength{\tabcolsep}{1.8pt}
\begin{tabular}{lccccccccccccc}
\toprule
 & & \multicolumn{6}{c}{far disk} & \multicolumn{6}{c}{near disk} \\
\cmidrule(lr){3-8}\cmidrule(lr){9-14}
 &  & \multicolumn{2}{c}{$\lambda=40$} & \multicolumn{2}{c}{$\lambda=160$} & \multicolumn{2}{c}{$\lambda=640$} & \multicolumn{2}{c}{$\lambda=40$} & \multicolumn{2}{c}{$\lambda=160$} & \multicolumn{2}{c}{$\lambda=640$} \\
configuration & $K\le$ & rep. & $d_H/\rho$ & rep. & $d_H/\rho$ & rep. & $d_H/\rho$ & rep. & $d_H/\rho$ & rep. & $d_H/\rho$ & rep. & $d_H/\rho$ \\
\midrule
default & $99$ & $1.00$ & $0.47$ & $1.00$ & $0.50$ & $1.00$ & $0.67$ & $0.03$ & -- & $0.04$ & -- & $0.05$ & -- \\
ladder, $s{=}1.5$ & $400$ & $1.00$ & $0.63$ & $1.00$ & $0.63$ & $1.00$ & $1.40$ & $1.00$ & $1.25$ & $1.00$ & $1.25$ & $1.00$ & $1.38$ \\
pruned ladder & $400$ & $1.00$ & $1.43$ & $1.00$ & $1.43$ & $1.00$ & $1.07$ & $1.00$ & $1.25$ & $1.00$ & $2.12$ & $1.00$ & $4.62$ \\
pyramid & $400$ & $1.00$ & $0.63$ & $1.00$ & $0.37$ & $1.00$ & $0.43$ & $1.00$ & $2.38$ & $1.00$ & $2.38$ & $1.00$ & $2.38$ \\
\bottomrule
\end{tabular}

\caption{The planted disks of \cref{sec:local} with a mean of $\lambda=40$, $160$ and $640$ planted
points per diagram, $100$ draws: fraction of draws with a reported difference (rep.), and median Hausdorff
distance of the finest-scale report (not shown when the report rate is at the level).}\label{tab:locallam}
\end{table}

\end{document}